\documentclass[pdflatex,sn-mathphys-num]{sn-jnl}

\usepackage{amsmath,amssymb,amsfonts,mathtools,amsthm}
\usepackage{array}
\usepackage{booktabs}
\usepackage{graphicx}
\usepackage{algorithm}
\usepackage{algpseudocode}
\algrenewcommand\algorithmicrequire{\textbf{Input:}}
\usepackage{xcolor}
\usepackage{orcidlink}
\newtheorem{theorem}{Theorem}[section]
\newtheorem{lemma}[theorem]{Lemma}
\newtheorem{corollary}[theorem]{Corollary}
\theoremstyle{definition}
\newtheorem{definition}[theorem]{Definition}
\theoremstyle{remark}
\newtheorem{remark}[theorem]{Remark}
\theoremstyle{plain}

\DeclareMathOperator{\expmone}{expm1}
\DeclareMathOperator{\exprel}{exprel}
\newcommand{\figrowlabel}[1]{\rotatebox[origin=c]{90}{\large #1}}

\title{Fast and accurate numerical evaluation of Meijer \texorpdfstring{$G$}{G}-functions at near and exact confluence via log-ratio jets}

\author*[1]{\fnm{Timon S.} \sur{Gutleb}\,\orcidlink{0000-0002-8239-2372}}\email{T.S.Gutleb@leeds.ac.uk}

\affil*[1]{\orgdiv{School of Computer Science}, \orgname{University of Leeds}, \orgaddress{\city{Leeds}, \country{UK}}}

\abstract{%
\mathversion{normal}%
Slater residue expansions provide a fast route to numerical Meijer \(G\)-function evaluation, but become singular or severely ill-conditioned when active pole families coincide or nearly coincide, even though the underlying function remains finite.  We introduce coefficient-level log-ratio jets, which pair the nearly cancelling residue terms and evaluate their combined contribution without the \(1/|\varepsilon|\) cancellation amplification of the separated expansion.  The resulting method has a continuous exact-confluence limit matching the corresponding Laurent residue and extends to isolated pole clusters of arbitrary multiplicity.  We prove first-order convergence to the confluent limit and preservation of the Slater tail rate, and show that, under a standard accuracy model for the underlying primitives, the pole-spacing-dependent error amplification is removed in the supported unbalanced lower and upper regimes.  Away from the convergent regime of a residue series, cancellation between the summed terms causes a second loss of accuracy that can persist at exact confluence.  We certify it a posteriori through a series-level condition number and, where it is large, re-evaluate the residue series in double-double arithmetic, which restores near-machine precision at a small multiple of the Float64 cost and without arbitrary-precision arithmetic.  Float64 experiments across both expansions, integer pole shifts, and multiplicities \(r=2,3,4\) attain near-machine precision where raw Slater loses accuracy or becomes nonfinite.  For pairs, the wall times are comparable to the ordinary Slater fast path and far below arbitrary-precision evaluation.  The method is implemented in the open-source Julia package \texttt{MeijerG.jl}.}


\begin{document}
\maketitle

\section{Introduction}

The Meijer \(G\)-function compactly represents much of the classical special-function hierarchy.  It contains many elementary, Bessel, hypergeometric, and integral-transform kernels as special or limiting cases, and through hypergeometric representations of classical orthogonal polynomials it also places many polynomial families in a common Meijer-\(G\) framework.  This web of reductions and identities is recorded in standard formula collections, including the Bateman Manuscript Project volumes, Luke's compendium, Gradshteyn and Ryzhik, Prudnikov--Brychkov--Marichev, the DLMF, and the Wolfram Functions site \citetext{\citealp{Erdelyi1953HigherTranscendentalVol1,Luke1969SpecialFunctionsVol1,GradshteynRyzhik2015,PrudnikovBrychkovMarichev1990Vol3,WolframFunctionsMeijerG}, \citealp[Chapter~16]{DLMF}}.  The same expressive power is also the main obstacle to numerical evaluation: no single representation is uniformly efficient or stable over all parameters and arguments.  To our knowledge, the open-source, MIT-licensed Julia package MeijerG.jl~\citep{MeijerGJL}, developed in tandem with the present work, is the only publicly available implementation designed primarily for fast Float64 numerical evaluation of general Meijer \(G\)-functions.  Existing systems instead emphasize broader symbolic, arbitrary-precision, or formula-database coverage. That breadth leads to different design choices and does not target this specialized Float64 workload \citep{mpmath,SymPyHyperexpand,WolframMeijerG,MapleMeijerG,Johansson2019}.

The above-mentioned generality also means that the Meijer \(G\)-function has appeared as a native object in many applications, beyond its use as a general notation for simpler functions.  In fractional Laplacian analysis and numerics, Meijer \(G\)-functions of \(|x|^2\), multiplied by solid harmonics, are mapped by the fractional Laplace operator into the same class and give explicit systems for eigenvalue computations on the ball \citep{DydaKuznetsovKwasnicki2015FractionalMeijerG,DydaKuznetsovKwasnicki2015EigenvaluesBall}.  These systems can then be used to solve fractional ODEs and PDEs~\citep{PapadopoulosGutlebCarrilloOlver2025Frame,GutlebPapadopoulos2023ExplicitFractional}, with applications in medical ultrasound~\citep{TreebyCox2013ElasticWave,TreebyCox2014ViscoelasticSplitField,Holm2019Dispersion,KingGutlebTreebyCox2025PowerLaw}.  In probability and statistics, products of gamma, beta, generalized-gamma, variance-gamma, and normal random variables lead to densities, characteristic functions, and distributional formulae in terms of Meijer \(G\)-functions \citep{MathaiSaxena1973,Gaunt2015Products,GauntLi2024VarianceGammaProducts}.  Products of Ginibre and related random matrices give determinantal point processes whose hard-edge limits involve Meijer-\(G\) kernels \citep{KuijlaarsZhang2013MeijerGKernel}.  In wireless communications, fading-channel performance measures such as effective capacity, outage probability, and secrecy metrics are often reduced to univariate or multivariate Meijer \(G\)-forms \citep{ZhangDaiGerstackerWang2015KappaMu,ZhangLiaoShiYangDouMa2022HARQV2V}.  Mellin--Barnes methods in perturbative quantum field theory likewise produce Meijer-\(G\)-based representations for multi-loop Feynman integrals \citep{WangYang2024MeijerFeynman}.  These examples motivate numerical methods for the Meijer \(G\)-function itself, including regimes where reduction to a named lower-level function is unavailable or undesirable.

Because no single representation is efficient and stable across all parameters and arguments, practical special-function implementations are usually polyalgorithmic.  They combine reductions, power series, asymptotic expansions, recurrences, contour integrals, numerical ODE methods, perturbation strategies, and arbitrary-precision fallback.  This is well established for \({}_1F_1\) and \({}_2F_1\) \citep{PearsonOlverPorter2017,Johansson2019}, and the same principle is unavoidable for Meijer \(G\).  Existing software reflects this diversity: Mathematica and Maple provide broad symbolic and numerical support; mpmath evaluates Meijer \(G\) through hypergeometric-series choices and analytic continuation; SymPy's \texttt{hyperexpand} contains a symbolic account of finite confluence; and Arb/FLINT-style interval methods provide rigorous high-precision paths for many hypergeometric instances \citep{mpmath,Meurer2017SymPy,SymPyHyperexpand,Johansson2017Arb,Hart2020FLINT,Johansson2019,WolframMeijerG,MapleMeijerG}.

Confluence, in particular, is to our knowledge handled by these systems through two routes, neither designed as a fast Float64 method.  The \emph{symbolic} route forms a confluent, logarithmic closed form in exact arithmetic before numerical evaluation: SymPy's \texttt{hyperexpand} gives an explicit symbolic account of finite confluence \citep{SymPyHyperexpand,Meurer2017SymPy}, and Mathematica likewise provides symbolic expansions in the logarithmic case \citep{WolframMeijerG}.  The symbolic route has a well-developed counterpart in perturbative quantum field theory, where dimensional regularization requires expanding hypergeometric functions in a small parameter \(\varepsilon\) around integer parameter values: the packages HypExp \citep{HuberMaitre2006HypExp} and XSummer \citep{MochUwer2006XSummer}, and the all-order expansions of \citet{KalmykovWardYost2007Gauss,KalmykovWardYost2007Generalized}, resolve the same \(\Gamma(\pm\varepsilon)\) cancellations algebraically in exact arithmetic, producing polylogarithmic coefficients rather than floating-point values.  The logarithmic cases themselves are classical, appearing for integer parameter differences in N{\o}rlund's fundamental solutions of the generalized hypergeometric equation and for integer parameter excess in B\"uhring's continuation formulas at unit argument \citep{Norlund1955Hypergeometric,Buhring1992UnitArgument}.  The \emph{high-precision} route keeps the separated representation but absorbs the \(1/\varepsilon\) cancellation by increasing precision: mpmath evaluates Meijer \(G\) through branch-selected hypergeometric series in arbitrary-precision arithmetic \citep{mpmath}, and Arb/FLINT provide rigorous ball-arithmetic hypergeometric evaluation \citep{Johansson2017Arb,Hart2020FLINT,Johansson2019}.  At exactly integer parameter differences, Arb instead computes the limits of the \({}_2F_1\) and confluent connection formulas by truncated power-series arithmetic in a perturbation \(\varepsilon\) \citep[\S\S2.3 and~7.2]{Johansson2019}, which is the existing approach closest to the exact limit of the jets introduced here.  It applies when the difference is an exact integer, not to near confluence, and is not formulated for the Meijer \(G\)-function.  Both routes are general and effective, but the symbolic route needs exact parameter recognition and a separate closed form, while the high-precision route trades performance for accuracy.  We are not aware of a dedicated fast Float64 evaluator that remains accurate through near confluence without precision escalation.  This is the gap targeted here.

This paper studies one failure mode of the Slater residue expansion and a stable replacement for exact and near confluence.  Slater's theorem evaluates the Mellin--Barnes integral by summing residues of active pole families.  When these families are separated, the result is a finite linear combination of generalized hypergeometric functions.  Modern generalized-hypergeometric algorithms, including the rational transformations of \citet{Slevinsky2025}, make this path fast and accurate where its assumptions hold.  In Julia, \texttt{HypergeometricFunctions.jl} implements generalized \({}_pF_q\) evaluation \citetext{\citealp{Slevinsky2025,HypergeometricFunctionsJL}, \citealp[\S16.2]{DLMF}}.  We therefore view ``Slater plus a strong \(pFq\) evaluator'' as a natural high-performance regime.

The difficulty is that Slater's separated-pole representation becomes ill-conditioned when active pole families collide or nearly collide.  At exact confluence, individual Slater terms may contain gamma factors such as \(\Gamma(0)\), although the combined Mellin--Barnes residue is finite and logarithmic.  Near confluence, the terms are finite but can scale like \(1/\varepsilon\), cancelling only after separate hypergeometric series are combined.  Raw floating-point Slater then loses digits as the pole separation \(\varepsilon\) shrinks.

Our contribution is a Meijer--\(G\)-specific desingularization of these Slater
series.  We pair residue coefficients by pole location, evaluate their
divided log-ratio through stable log-gamma and log-Pochhammer divided
differences, and reconstruct the grouped coefficient without subtractive
cancellation (Section~\ref{sec:jets}).  Informally, our main result
(Theorem~\ref{thm:main}) is that, in the
supported confluent and near-confluent regime, this log-ratio jet computes the
Meijer \(G\)-value at the same Slater convergence rate as the separated
expansion but without its explicit \(1/|\varepsilon|\) cancellation
amplification.  It reproduces the Laurent value in the confluent limit and
approaches it to first order in \(\varepsilon\).  Any remaining loss of relative
accuracy within a grouped coefficient is due to intrinsic cancellation in that
coefficient, shared in the limit with the exact Laurent representation.

The method directly targets structure specific to the Meijer \(G\)-function: the active lower and upper pole geometry, the Slater orientation, and the Mellin--Barnes gamma-product structure.  An arbitrary linear combination of generalized hypergeometric functions does not carry this structure, so the method is not a generic \({}_pF_q\) algorithm.

We develop double confluence first because it is the most common and simplest case.  The same divided-difference viewpoint extends to isolated clusters of multiplicity \(r>2\), treated generically in Section~\ref{subsec:higher-confluence}: the cluster contribution is an \((r-1)\)-st divided difference of a smooth pole-regularized coefficient.  We validate this higher-order log-ratio jet numerically for \(r=3\) and \(r=4\) (the construction and Theorem~\ref{thm:main} are not limited to these, though reliable multiplicity detection may become an issue at high \(r\)).  Overlapping clusters and finite balanced \(p=q\) connection behavior are outside the scope of this paper.

A second source of error is cancellation between the summed terms, which can persist at exact confluence.  Off the convergent regime of a branch, at large \(|z|\) for the lower and at small \(|z|\) for the upper expansion, the terms of any residue series grow far beyond the value they sum to, and floating-point summation loses digits in proportion to the resulting cancellation.  Raw Slater, the Laurent residue and the log-ratio jet share this effect.  Section~\ref{subsec:summation-conditioning} quantifies it by a series-level analogue of the Slater conditioning proxy, accumulated during summation at negligible cost, and thereby makes precise how far pure Float64 summation can be pushed.  Where this certificate reports strong cancellation, MeijerG.jl by default re-evaluates the residue series, grouped or separated, in double-double arithmetic.  This keeps the evaluation in fixed hardware precision, without arbitrary-precision arithmetic, at about five times the cost of the Float64 series for the exact-pair expansion, more for the finite-separation and higher-order jets, and well below arbitrary-precision evaluation (Section~\ref{subsec:summation-experiment} and Appendix~\ref{app:doubled-precision}).

Extensive numerical experiments verify these results in accuracy and wall time against raw Slater and mpmath.  The paper is organized as follows.  Section~\ref{sec:background} recalls the Mellin--Barnes definition and the Slater expansions.  Section~\ref{sec:methods} constructs the log-ratio jets for pairs and for higher-order clusters.  Section~\ref{sec:error-convergence} gives the error and convergence analysis, including the summation conditioning.  Section~\ref{sec:algorithm} compares the cost with Slater and states the role of the jet in the polyalgorithm of \texttt{MeijerG.jl}, and Section~\ref{sec:experiments} the numerical experiments.

\section{Mathematical background}
\label{sec:background}

\subsection{Definition and pole geometry}

We use the Mellin--Barnes convention~\citep[Eq.~16.17.1]{DLMF}
\begin{equation}
G^{m,n}_{p,q}\!\left(z\,\middle|\begin{matrix}a_1,\ldots,a_p\\ b_1,\ldots,b_q\end{matrix}\right)
= \frac{1}{2\pi i}\int_{\mathcal{C}} \Phi(s) z^s\,ds,
\label{eq:meijer-def}
\end{equation}
where
\begin{equation}
\Phi(s) =
\frac{\prod_{j=1}^{m}\Gamma(b_j-s)\prod_{j=1}^{n}\Gamma(1-a_j+s)}
     {\prod_{j=m+1}^{q}\Gamma(1-b_j+s)\prod_{j=n+1}^{p}\Gamma(a_j-s)}.
\label{eq:phi}
\end{equation}
The contour \(\mathcal{C}\) separates the poles of the active lower factors \(\Gamma(b_j-s)\) from the active upper factors \(\Gamma(1-a_j+s)\), which requires that no
\(a_k-b_j\) with \(1\le k\le n\), \(1\le j\le m\) be a positive integer.  DLMF gives the usual vertical and loop choices, including a lower loop enclosing the poles of \(\Gamma(b_j-s)\) with negative orientation and an upper loop enclosing the poles of \(\Gamma(1-a_j+s)\) with positive orientation \citep[\S16.17]{DLMF}.

The active lower pole families are
\begin{equation}
  s=b_j+\ell,\qquad j=1,\ldots,m,\qquad \ell=0,1,2,\ldots,
\label{eq:lower-poles}
\end{equation}
while the active upper pole families are
\begin{equation}
  s=a_j-1-\ell,\qquad j=1,\ldots,n,\qquad \ell=0,1,2,\ldots.
\label{eq:upper-poles}
\end{equation}

\subsection{Confluence of active pole families}

The phenomenon the rest of the paper addresses is already encoded in the pole
geometry \eqref{eq:lower-poles}--\eqref{eq:upper-poles}.  For \emph{generic}
parameters the poles of \(\Phi\) in \eqref{eq:phi} are simple and mutually
distinct, and the value of \(G\) is the sum of the oriented simple-pole residues on
the side of \(\mathcal{C}\) to which the contour can be closed. Each such residue, at a pole \(s=s_0\), contributes a pure power
\(z^{s_0}\) times a ratio of gamma values, and the closed contour collapses to
the residue series that underlies Slater's expansion.  \emph{Confluence} is the
non-generic situation in which two active pole families on the same side of
\(\mathcal{C}\) coincide.  On the lower side this happens exactly when two lower
parameters differ by an integer, \(b_i-b_j\in\mathbb{Z}\): the families
\(s=b_i+\ell\) and \(s=b_j+\ell'\) then share infinitely many locations.  Writing
\begin{equation}
  b_2 = b_1 + L + \varepsilon,
  \qquad L\in\mathbb{Z}_{\ge 0},
  \qquad |\varepsilon|\ll 1,
\label{eq:near-lower-confluent}
\end{equation}
the two families overlap for every
\(\ell\ge L\), and at \(\varepsilon=0\) the simple poles at \(s=b_1+L+n\),
\(n\ge0\), merge pairwise into double poles. A coincidence of \(r\) families
raises the local pole order to \(r\).  The upper side is identical under
\(a_i-a_j\in\mathbb{Z}\).

Two features make this more than a bookkeeping nuisance.  First, confluence
changes the \emph{analytic character} of the answer: a simple pole contributes
the pure power \(z^{s_0}\), whereas a pole of order \(r\) contributes a
log-polynomial in \(\log z\) of degree \(r-1\)
(Lemma~\ref{lem:laurent-residue} in Section~\ref{sec:exact}).  Logarithms of \(z\) enter the local expansion
precisely at confluence and are absent for generic parameters.  The logarithmic
form is the analytic parameter limit of the grouped separated series (proved
in Lemma~\ref{lem:logratio-limit} and Corollary~\ref{cor:higher-order-limit} of
Section~\ref{sec:error-convergence}), but at coincident parameters it is no longer representable by the generic collection
of residue series in pure powers of \(z\).  Second, although exact confluence occupies only a set of measure zero in
parameter space, a general-purpose evaluator cannot dismiss it by genericity.
Parameters at integer separation are common in practice, and the numerical
difficulty extends to a whole neighborhood of that set.  The evaluator must
therefore detect the integer relation \(b_i-b_j\in\mathbb{Z}\) and change
representation near it.  The distance \(|\varepsilon|\) to the nearest such
relation is the natural coordinate for the difficulty, and it separates three
regimes that demand different treatments.  For \(|\varepsilon|=O(1)\) the
families are separated and the simple-pole Slater sum is well conditioned.  For
\(0<|\varepsilon|\ll1\) they are near-confluent, and that sum is finite but
obtained as a near-cancellation.  At \(\varepsilon=0\) the confluence is exact,
the sum is undefined, and the value is a higher-order residue.  The near regime is the
delicate one: the answer is finite and analytic in \(\varepsilon\), yet neither
the separated simple-pole sum (which loses digits, Section~\ref{sec:slater}) nor
the exact-confluence residue (which differs from it by \(O(\varepsilon)\),
Corollary~\ref{cor:finite-eps-rate}) evaluates it accurately.

We develop the \emph{double} case (two coincident active families,
\(r=2\)) first and throughout the paper.  It is by far the most common
confluence encountered in practice and the simplest to follow conceptually, and
it is the case the optimized implementation treats as its specialized path.  The same
construction extends to an isolated cluster of arbitrary multiplicity, which we
treat generically in Section~\ref{subsec:higher-confluence}.

\subsection{Slater expansions and their conditioning}
\label{sec:slater}

When the active lower poles are simple and separated, closing the contour around
the lower pole families gives the standard Slater expansion
\citep[Eqns.~16.17.2--16.17.3]{DLMF}.  In the convention
\eqref{eq:meijer-def}--\eqref{eq:phi}, including the negative orientation of the
lower loop, it is
\begin{equation}
G^{m,n}_{p,q}\!\left(z\,\middle|\begin{matrix}\boldsymbol a\\
\boldsymbol b\end{matrix}\right)
=\sum_{k=1}^{m} C_k^{(0)}z^{b_k}\,
{}_pF_{q-1}\!\left(\boldsymbol\alpha_k^{(0)};
\boldsymbol\beta_k^{(0)};(-1)^{p-m-n}z\right),
\label{eq:lower-slater-form}
\end{equation}
where
\begin{equation}
\boldsymbol\alpha_k^{(0)}=(1+b_k-a_j)_{j=1}^{p},
\qquad
\boldsymbol\beta_k^{(0)}=(1+b_k-b_j)_{\substack{1\le j\le q\\j\ne k}},
\label{eq:lower-slater-parameters}
\end{equation}
and
\begin{equation}
C_k^{(0)}=
\frac{
\displaystyle\prod_{\substack{j=1\\j\ne k}}^{m}\Gamma(b_j-b_k)
\displaystyle\prod_{j=1}^{n}\Gamma(1+b_k-a_j)
}{
\displaystyle\prod_{j=m+1}^{q}\Gamma(1+b_k-b_j)
\displaystyle\prod_{j=n+1}^{p}\Gamma(a_j-b_k)
}.
\label{eq:lower-slater-coeff}
\end{equation}
This is the lower, or zero-side, expansion used when \(p<q\) in the present
paper.  The powers \(z^{b_k}\) and the hypergeometric argument use the same fixed
branch as \(z^s\) in \eqref{eq:meijer-def}.

The upper expansion follows from the reciprocal-argument identity
\citep[Eq.~16.19.1]{DLMF} and the same lower Slater formula applied to
the transformed Meijer \(G\)-function.  In the present convention, including the
positive orientation of the upper loop, it is
\begin{equation}
G^{m,n}_{p,q}\!\left(z\,\middle|\begin{matrix}\boldsymbol a\\
\boldsymbol b\end{matrix}\right)
=\sum_{h=1}^{n} C_h^{(\infty)}z^{a_h-1}\,
{}_qF_{p-1}\!\left(\boldsymbol\alpha_h^{(\infty)};
\boldsymbol\beta_h^{(\infty)};\frac{(-1)^{q-m-n}}{z}\right),
\label{eq:upper-slater-form}
\end{equation}
where
\begin{equation}
\boldsymbol\alpha_h^{(\infty)}=(1-a_h+b_j)_{j=1}^{q},
\qquad
\boldsymbol\beta_h^{(\infty)}=(1-a_h+a_j)_{\substack{1\le j\le p\\j\ne h}},
\label{eq:upper-slater-parameters}
\end{equation}
and
\begin{equation}
C_h^{(\infty)}=
\frac{
\displaystyle\prod_{\substack{j=1\\j\ne h}}^{n}\Gamma(a_h-a_j)
\displaystyle\prod_{j=1}^{m}\Gamma(1-a_h+b_j)
}{
\displaystyle\prod_{j=n+1}^{p}\Gamma(1-a_h+a_j)
\displaystyle\prod_{j=m+1}^{q}\Gamma(a_h-b_j)
}.
\label{eq:upper-slater-coeff}
\end{equation}
This is the upper, or infinity-side, expansion used when \(p>q\).  Equations
\eqref{eq:lower-slater-form}--\eqref{eq:upper-slater-coeff} are the completed
hypergeometric forms. The log-ratio construction below instead pairs
the terms of the two nearly singular series before either is summed.

In the separated regime, the Slater expansion \eqref{eq:lower-slater-form} is an attractive representation: it reduces the problem to a finite number of generalized hypergeometric evaluations for which several highly competitive approaches are available~\citep{PearsonOlverPorter2017,Johansson2019,Slevinsky2025,HypergeometricFunctionsJL}.  The same representation becomes ill-conditioned when two active pole families nearly coincide.  In the lower near-confluent case \eqref{eq:near-lower-confluent}, the associated series contain gamma prefactors behaving like
\(\Gamma(\varepsilon)\) and \(\Gamma(-\varepsilon)\).  Individual series are
therefore of size \(O(1/\varepsilon)\), while their combined value is \(O(1)\).
A natural conditioning proxy is
\begin{equation}
  \kappa_{\rm Slater}=\frac{\sum_j |T_j|}{\left|\sum_j T_j\right|},
\label{eq:slater-kappa}
\end{equation}
where \(T_j\) are the completed Slater family terms.  Thus
\(\kappa_{\rm Slater}\) can grow like \(|\varepsilon|^{-1}\). The corresponding
floating-point amplification is quantified in
Section~\ref{subsec:fp-cancellation}.

\section{Confluence-adapted residue methods}
\label{sec:methods}

\subsection{Exact confluence by Laurent residues}
\label{sec:exact}

The Laurent residue of the collided pole is the canonical exact-confluence
representation.  We develop it first as the independent characterization against
which the exact (\(\varepsilon=0\)) limit of the log-ratio jet is verified
(Lemma~\ref{lem:logratio-limit}).  The two agree in value, and their
floating-point behavior is compared in Section~\ref{subsec:performance-tests}.

At exact confluence the separated-pole Slater expansion is undefined, since it
evaluates gamma factors at their poles.
The Mellin--Barnes integrand itself has a higher-order pole.

\begin{lemma}[Laurent residue at a pole of order \(r\)]
\label{lem:laurent-residue}
Fix a branch of \(\log z\).  Let \(s_0\) be a pole of order \(r\ge2\)
of \(\Phi\), defined in \eqref{eq:phi}.  With \(t=s-s_0\), write the local Laurent expansion as
\[
  \Phi(s_0+t)=\sum_{k=-r}^{\infty} c_k t^k,
  \qquad c_{-r}\ne0.
\]
Then
\begin{equation}
  \operatorname*{Res}_{s=s_0}\!\bigl(\Phi(s)z^s\bigr)
  = z^{s_0}\sum_{j=0}^{r-1}c_{-1-j}\frac{(\log z)^j}{j!}.
\label{eq:laurent-residue-logpoly}
\end{equation}
For a double pole this reduces to
\begin{equation}
  z^{s_0}(c_{-1}+c_{-2}\log z).
\label{eq:double-pole}
\end{equation}
\end{lemma}

\begin{proof}
Using the fixed branch,
\[
  z^{s_0+t}=z^{s_0}e^{t\log z}
  =z^{s_0}\sum_{j=0}^{\infty}\frac{t^j(\log z)^j}{j!}.
\]
Multiplication by the Laurent expansion of \(\Phi\) shows that the coefficient
of \(t^{-1}\) is the right-hand side of
\eqref{eq:laurent-residue-logpoly}.  Setting \(r=2\) gives
\eqref{eq:double-pole}.
\end{proof}

In what follows, we write \(\sigma=-1\) for the negatively oriented lower
contour around poles of \(\Gamma(b_j-s)\), and \(\sigma=+1\) for the positively
oriented upper contour around poles of \(\Gamma(1-a_j+s)\).  Equation
\eqref{eq:laurent-residue-logpoly} is the algebraic residue, and its
contribution to the Mellin--Barnes integral is \(\sigma\) times that residue.

Concretely, Lemma~\ref{lem:laurent-residue} leads to the following
exact-confluence algorithm.  At double confluence the active poles of \(\Phi\)
form a family of double poles, located at \(s_n=b_1+L+n\) for \(n\ge0\) in the
lower regime (and the analogous family in the upper regime).  The contribution
of the confluent cluster is the sum of their oriented residues. Any remaining
separated active residue series are accumulated as ordinary Slater terms.  For each
\(n\) in the confluent family, the evaluator expands the gamma product \(\Phi\)
to second order about \(s_n\), reads off the Laurent
coefficients \(c_{-2,n}\) and \(c_{-1,n}\), forms the oriented log-polynomial term
\(\sigma z^{s_n}\bigl(c_{-1,n}+c_{-2,n}\log z\bigr)\) from
\eqref{eq:double-pole}, and accumulates over \(n\).  The terms inherit the
hypergeometric Slater tail rate (Lemma~\ref{lem:slater-tail-ratio}), and the
partial sums admit the cancellation-free geometric remainder certificate of
Lemma~\ref{lem:logratio-tail-certificate}, so at \(\varepsilon=0\) the only error is series
truncation together with the floating-point evaluation of the coefficients.

\subsection{Near confluence by coefficient-level log-ratio jets}
\label{sec:jets}

Exact confluence resolves the endpoint \(\varepsilon=0\).  For \(0<|\varepsilon|\ll1\), replacing the value by its exact limit is only a first-order approximation, with error \(O(\varepsilon)\) (proved in Corollary~\ref{cor:finite-eps-rate} of Section~\ref{sec:error-convergence}).  At finite separation, this approximation is in general not sufficiently accurate.  We develop the lower expansion (\(p<q\)) in full and then state the changes for the upper expansion (\(p>q\)).

Assume the lower near confluence \eqref{eq:near-lower-confluent}, and write the Mellin--Barnes gamma product \eqref{eq:phi} as
\begin{equation}
  \Phi(s)=\Gamma(b_1-s)\Gamma(b_2-s)H(s),
\end{equation}
where \(H\) collects the remaining gamma factors and is regular and nonzero at the poles considered here (Definition~\ref{def:admissible-parameters}).  Since \(b_2=b_1+L+\varepsilon\), for each \(n\ge0\) the pole
\begin{equation}
  s_n=b_1+K,\qquad K=L+n,
\end{equation}
of \(\Gamma(b_1-s)\) lies at distance \(|\varepsilon|\) from the pole \(s_n+\varepsilon=b_2+n\) of \(\Gamma(b_2-s)\).  Including the negative orientation of the lower closure, the Slater terms of these two poles are
\begin{align}
T_{1,n}
  &=\frac{(-1)^K}{K!}\Gamma(\varepsilon-n)H(s_n)z^{s_n},
\label{eq:lower-aligned-residue-1}\\
T_{2,n}
  &=\frac{(-1)^n}{n!}\Gamma(-K-\varepsilon)
    H(s_n+\varepsilon)z^{s_n+\varepsilon}.
\label{eq:lower-aligned-residue-2}
\end{align}
The gamma recurrence gives
\begin{equation}
\Gamma(\varepsilon-n)
 =\frac{(-1)^n\Gamma(1+\varepsilon)}
        {\varepsilon(1-\varepsilon)_n},
\qquad
\Gamma(-K-\varepsilon)
 =-\frac{(-1)^K\Gamma(1-\varepsilon)}
         {\varepsilon(1+\varepsilon)_K},
\label{eq:lower-pair-gamma-shifts}
\end{equation}
where the Pochhammer symbols have their standard shifted-factorial meaning
\citep[\S5.2(iii)]{DLMF}.  Since \(K=L+n\), the sum of the pair is therefore
\begin{equation}
  P_n(\varepsilon)=T_{1,n}+T_{2,n}
  =(-1)^L z^{s_n}\frac{X_n(\varepsilon)-Y_n(\varepsilon)}{\varepsilon},
\label{eq:pn-x-y}
\end{equation}
where
\begin{align}
X_n(\varepsilon)
&=\Gamma(1+\varepsilon)
  \frac{H(s_n)}{K!\,(1-\varepsilon)_n},
\label{eq:Xn-lower}\\
Y_n(\varepsilon)
&=\Gamma(1-\varepsilon)
  \frac{H(s_n+\varepsilon)z^\varepsilon}{n!\,(1+\varepsilon)_K}.
\label{eq:Yn-lower}
\end{align}
The two factors agree at \(\varepsilon=0\), where \(X_n(0)=Y_n(0)=H(s_n)/(K!\,n!)\).  The grouped coefficient \(P_n\) is thus finite, but \eqref{eq:pn-x-y} computes it as a difference of two nearly equal numbers divided by \(\varepsilon\), which amplifies the rounding errors of \(X_n\) and \(Y_n\) by a factor of order \(1/|\varepsilon|\) (Section~\ref{subsec:fp-cancellation}).

To avoid the subtraction, define
\begin{equation}
  \Delta_n=\log Y_n-\log X_n,
  \qquad D_n=\frac{\Delta_n}{\varepsilon},
\end{equation}
so that \(Y_n=X_ne^{\Delta_n}\) and
\begin{equation}
  \frac{X_n-Y_n}{\varepsilon}
  = -X_n\frac{\operatorname{expm1}(\Delta_n)}{\varepsilon}
  = -X_n D_n\operatorname{exprel}(\varepsilon D_n).
\label{eq:logratio-jet-core}
\end{equation}
Here \(\operatorname{expm1}(x)=e^x-1\) and \(\operatorname{exprel}(w)=(e^w-1)/w\)
(with \(\operatorname{exprel}(0)=1\)).

\begin{remark}[On the names \(\expmone\), \(\exprel\) and \(\log1p\)]
\label{rem:expm-exprel}
We use these names, rather than writing \(e^x-1\), \((e^w-1)/w\) and
\(\log(1+x)\), to make the numerical requirements of the implementation
explicit, and we keep them throughout the paper: all three denote established
library primitives (e.g.\ \texttt{expm1} and \texttt{log1p} in C99/C++11 and
Julia, and \texttt{exprel} in SciPy or implementable through \texttt{expm1}
\citep{ISO9899C99,ISO14882CXX11,SciPyExprel}) that evaluate stably when the
argument is close to zero.  Naive computation of \(e^x-1\) or \(\log(1+x)\) for
small \(x\) loses its significant digits to cancellation, whereas the primitive
does not.  Since near confluence is the regime in which \(\varepsilon D_n\) and
the arguments of \(\log1p\) are small, these primitives avoid the cancellation
in the corresponding algebraic forms.
\end{remark}

The right-hand side of \eqref{eq:logratio-jet-core} contains no difference of nearly equal quantities, provided that \(D_n\) itself is computed without one.  This is possible because the logarithm turns the products \(X_n\) and \(Y_n\) into sums in which every factor of \(Y_n\) other than \(z^\varepsilon\) is matched with a factor of \(X_n\).  Equations \eqref{eq:Xn-lower} and \eqref{eq:Yn-lower} give
\begin{equation}
\begin{aligned}
  D_n={}&\log z
  +\frac{\log\Gamma(1-\varepsilon)-\log\Gamma(1+\varepsilon)}{\varepsilon}
  +\frac{\log H(s_n+\varepsilon)-\log H(s_n)}{\varepsilon}\\
  &-\frac{\log(1+\varepsilon)_K-\log K!}{\varepsilon}
  +\frac{\log(1-\varepsilon)_n-\log n!}{\varepsilon}.
\end{aligned}
\label{eq:Dn-lower}
\end{equation}
The term \(\log z\) comes from \(z^\varepsilon\).  Each remaining term is a difference quotient whose numerator is continuous in \(\varepsilon\) and vanishes at \(\varepsilon=0\), and \(\log H\) splits further into one such term for each remaining gamma factor of \eqref{eq:phi}.  They are evaluated using \(\log1p\), digamma/polygamma expansions
\citep[\S\S5.2(i) and~5.15]{DLMF}, or stable log-gamma difference routines
according to the working numeric type.  For example, since \(K!=(1)_K\), a Pochhammer term is a sum of \(\log1p\) values,
\begin{equation}
  \frac{\log(1+\varepsilon)_K-\log K!}{\varepsilon}
  =\frac{1}{\varepsilon}\sum_{k=1}^{K}\log1p\!\left(\frac{\varepsilon}{k}\right),
\label{eq:divided-diff}
\end{equation}
where \(\log1p(x)=\log(1+x)\), and passing from \(n\) to \(n+1\) changes every other \(n\)-dependent term of \(D_n\) by one such increment as well.  The grouped coefficient \(P_n\), evaluated through \eqref{eq:logratio-jet-core} and \eqref{eq:Dn-lower}, is the coefficient-level log-ratio jet.  The series \(\sum_nP_n\) is the grouped series.

\begin{remark}[On the name log-ratio jet]
\label{rem:logratio-jet-name}
The method name has three elements.  \emph{Coefficient-level} means that the
grouping is applied to each pair of residue terms, before the series is summed.
\emph{Log-ratio} refers to \(\Delta_n=\log(Y_n/X_n)\), the logarithm of the ratio
of the two paired factors, which is used in place of their difference.
\emph{Jet} is a standard term for a truncated Taylor expansion.  Here the function is the logarithm of the coefficient as a
function of the pole location.  For a cluster of \(r\) poles the method will use its
Taylor polynomial of degree at least \(r-1\)
(Section~\ref{subsec:higher-confluence}).  For a pair it uses the difference
quotient \(D_n\), which tends to the first derivative as \(\varepsilon\to0\).
\end{remark}

Two details complete the construction.  The first is the branch of the logarithm.  Here \(\Delta_n\) is the local analytic branch of \(\log(Y_n/X_n)\) normalized by
\(\Delta_n(0)=0\), which is the branch given by \eqref{eq:Dn-lower}.  It may differ from the difference of the two principal
logarithms by a multiple of \(2\pi\mathrm{i}\).  The value
\((e^{\Delta_n}-1)/\varepsilon\) does not depend on this choice, and the normalized
branch keeps \(D_n\) bounded as \(\varepsilon\to0\).

The second concerns the residues that have no partner.  The pairing uses the poles \(s=b_1+\ell\) of \(\Gamma(b_1-s)\) with \(\ell\ge L\) and all poles of \(\Gamma(b_2-s)\).  For \(L\ge1\), the first \(L\) residues of \(\Gamma(b_1-s)\), at
\(s=b_1+\ell\) with \(\ell=0,\ldots,L-1\), remain unpaired.  They lie at distance
at least \(1-|\varepsilon|\) from the nearest pole of \(\Gamma(b_2-s)\), so they are
ordinary well-separated simple residues, and the implementation accumulates
them as ordinary Slater terms, like the residue series of every other active gamma factor.  We call these first \(L\) terms the unpaired head.

The behavior of the jet is established in Section~\ref{sec:error-convergence}: the exact (\(\varepsilon=0\)) limit recovers the oriented double-pole Laurent contribution of Lemma~\ref{lem:laurent-residue} (Lemma~\ref{lem:logratio-limit}), the finite-\(\varepsilon\) value converges to that limit at first order in \(\varepsilon\) (Corollary~\ref{cor:finite-eps-rate}), and the grouped series inherits the same hypergeometric tail envelope as the Laurent series together with the all-complex truncation certificate of Lemmas~\ref{lem:slater-tail-ratio} and~\ref{lem:logratio-tail-certificate}.

For the upper expansion (\(p>q\)), the active poles are \(s=a_j-1-\ell\), and near confluence is parameterized by
\begin{equation}
  a_2=a_1-L+\varepsilon.
\end{equation}
Write
\(\Phi(s)=\Gamma(1-a_1+s)\Gamma(1-a_2+s)\widetilde H(s)\) with \(\widetilde H\)
regular at the poles considered here, and keep \(K=L+n\) and set \(s_n=a_1-1-K\).  The pole \(s_n\) of \(\Gamma(1-a_1+s)\) is paired with the pole
\(s_n+\varepsilon=a_2-1-n\) of \(\Gamma(1-a_2+s)\).  The same steps, with the positive orientation of the upper closure, give
\begin{equation}
  P_n(\varepsilon)
  =-(-1)^L z^{s_n}
    \frac{X_n(\varepsilon)-Y_n(\varepsilon)}{\varepsilon},
\label{eq:pn-x-y-upper}
\end{equation}
where now
\begin{align}
X_n(\varepsilon)
&=\Gamma(1-\varepsilon)
  \frac{\widetilde H(s_n)}{K!\,(1+\varepsilon)_n},
\label{eq:Xn-upper}\\
Y_n(\varepsilon)
&=\Gamma(1+\varepsilon)
  \frac{\widetilde H(s_n+\varepsilon)z^\varepsilon}{n!\,(1-\varepsilon)_K}.
\label{eq:Yn-upper}
\end{align}
Relative to the lower pair \eqref{eq:Xn-lower}--\eqref{eq:Yn-lower}, the sign of \(\varepsilon\) is reversed in \(\Gamma(1\pm\varepsilon)\) and in the two Pochhammer symbols, which also reverses the overall sign of \(P_n\).  The grouped coefficient again takes the form \eqref{eq:logratio-jet-core}, and \(D_n\) is \eqref{eq:Dn-lower} with \(\widetilde H\) in place of \(H\) and with \(\varepsilon\) replaced by \(-\varepsilon\) in \(\Gamma(1\pm\varepsilon)\) and in the two Pochhammer symbols.  The unpaired head for \(L\ge1\) consists of the
poles of \(\Gamma(1-a_1+s)\) with \(\ell<L\), exactly as in the lower case.

\subsection{Higher-order confluence}
\label{subsec:higher-confluence}

The double-confluence construction is the most important practical case, and
our MeijerG.jl implementation keeps a specialized \(r=2\) path for it.  Nevertheless, the
mathematics is not limited to double poles.  An isolated cluster of \(r\) active
families can be treated either as a genuine \(r\)-fold Laurent residue at exact
confluence or as an \((r-1)\)-st divided difference of a smooth
pole-regularized coefficient in a punctured neighborhood.

At exact confluence the first description applies: the cluster is an order-\(r\)
pole of \(\Phi\), and the multiplicity-\(r\) case of
Lemma~\ref{lem:laurent-residue} gives its Mellin--Barnes residue as the
logarithmic polynomial \eqref{eq:laurent-residue-logpoly}, evaluated with the
same fixed branch of \(\log z\).

For example, setting \(r=3\) in Lemma~\ref{lem:laurent-residue} gives the
algebraic residue
\[
  z^{s_0}\left(c_{-1}+c_{-2}\log z
    +\frac{c_{-3}}{2}(\log z)^2\right).
\]
Its contribution to the Mellin--Barnes integral is \(\sigma\) times this
expression, as for every multiplicity.

In this sense, exact higher-order confluence is a natural extension of the
Laurent method.  It serves as the mathematical reference for the exact limit of
the higher-order log-ratio construction.

For near confluence, a simultaneous \(r\)-fold cluster is a single divided
difference of the regularized cluster coefficient.  Let
\[
  s_1,\ldots,s_r
\]
be the active pole locations, simple when separated, in one lower or upper Slater
expansion, all lying in a small neighborhood of their mean \(s_0=(s_1+\cdots+s_r)/r\), and assume that this cluster is
isolated from all other poles of \(\Phi\).  Define
\[
  \Phi_{\rm reg}(s)=\Phi(s)\prod_{k=1}^{r}(s-s_k),
  \qquad
  g(s)=\Phi_{\rm reg}(s)z^s .
\]
Then \(\Phi_{\rm reg}\) and \(g\) are analytic in a disc of fixed radius about \(s_0\),
uniformly as the nodes coalesce.

\begin{definition}[Higher-order grouped cluster]
\label{def:higher-cluster-dd}
Let \(g[s_1,\ldots,s_r]\) denote the \((r-1)\)-st divided difference of
\(g\) at the cluster nodes, and let \(\sigma=-1\) for lower active poles
\(\Gamma(b_j-s)\) and \(\sigma=+1\) for upper active poles
\(\Gamma(1-a_j+s)\).  We define the \emph{higher-order grouped cluster} of the
isolated \(r\)-fold active cluster by
\[
  C_r(s_1,\ldots,s_r;z)
  =
  \sigma\, g[s_1,\ldots,s_r].
\]
Let the active families be those of \(b_{j_1},\ldots,b_{j_r}\), with
\(b_{j_k}=b_{j_1}+L_k+\varepsilon_k\), integers \(0=L_1\le\cdots\le L_r\) and small
\(\varepsilon_k\).  For \(n\ge0\), the poles \(b_{j_k}+L_r-L_k+n\), \(k=1,\ldots,r\), form
an \(r\)-fold cluster near \(b_{j_1}+L_r+n\).  We call \(n\) its \emph{residue index}
and write \(C_{r,n}\) for \(C_r\) at these nodes.  In the upper case,
\(b_{j_k}=b_{j_1}+L_k+\varepsilon_k\) and the poles \(b_{j_k}+\ell\) are replaced by
\(a_{j_k}=a_{j_1}-L_k+\varepsilon_k\) and \(a_{j_k}-1-\ell\).
\end{definition}

\begin{lemma}[Higher-order divided-difference cluster]
\label{lem:higher-logratio-dd}
Let \(\mathcal C_0\) be a positively oriented circle that encloses the cluster nodes
\(s_1,\ldots,s_r\), separated or coincident, such that no other pole of \(\Phi\) lies
inside or on it.  Then the higher-order grouped cluster of
Definition~\ref{def:higher-cluster-dd} satisfies
\begin{equation}
  C_r(s_1,\ldots,s_r;z)
  =\frac{\sigma}{2\pi i}\oint_{\mathcal C_0}\Phi(s)z^s\,ds .
\label{eq:cluster-contour}
\end{equation}
For separated nodes, this is the oriented sum of the \(r\) simple Mellin--Barnes
residues in the cluster,
\[
  C_r(s_1,\ldots,s_r;z)
  =
  \sigma
  \sum_{k=1}^{r}
  \operatorname*{Res}_{s=s_k}\!\bigl(\Phi(s)z^s\bigr).
\]
For \(s_1=\cdots=s_r=s_0\), it is the oriented higher-order Laurent contribution
of the collided cluster,
\[
  C_r(s_0,\ldots,s_0;z)
  =
  \sigma\,\frac{g^{(r-1)}(s_0)}{(r-1)!}.
\]
If the parameters \(a_j\) and \(b_j\), and hence the nodes and the kernel
\(\Phi(s;\varepsilon)\), depend
analytically on \(\varepsilon\) in a disc, and one circle \(\mathcal C_0\) serves for all
such \(\varepsilon\), then
\(C_r(\varepsilon)=C_r(s_1(\varepsilon),\ldots,s_r(\varepsilon);z)\), which depends on
\(\varepsilon\) through the nodes and through \(g\), is analytic in \(\varepsilon\),
including at coincident nodes.
\end{lemma}

\begin{proof}
Inside and on \(\mathcal C_0\), we have
\(\Phi(s)z^s=g(s)/\prod_{k=1}^{r}(s-s_k)\) with \(g\) analytic.  Hence
\eqref{eq:cluster-contour} is the contour-integral form of the divided difference
\citep[Eq.~(51)]{DeBoor2005DividedDifferences}, which holds for separated and
coincident nodes.  For separated nodes, the residue theorem gives the stated sum.
For \(s_1=\cdots=s_r=s_0\), the integrand is \(g(s)/(s-s_0)^r\), and its residue at
\(s_0\) is \(g^{(r-1)}(s_0)/(r-1)!\), i.e. the algebraic Laurent residue from
Lemma~\ref{lem:laurent-residue}.  Multiplication by \(\sigma\) gives its contour
contribution.  Finally, since no pole lies on \(\mathcal C_0\), the integrand of
\eqref{eq:cluster-contour} is jointly continuous in \((s,\varepsilon)\) for
\(s\in\mathcal C_0\), and analytic in \(\varepsilon\), so the integral is analytic in
\(\varepsilon\).
\end{proof}

For separated nodes, the sum of residues is, up to the orientation \(\sigma\), the
explicit Lagrange form
\[
  g[s_1,\ldots,s_r]
  =
  \sum_{k=1}^{r}
  \frac{g(s_k)}{\prod_{j\ne k}(s_k-s_j)}
\]
of the divided difference \citep{DeBoor2005DividedDifferences}.  This form is
numerically unstable near confluence, because its terms contain products of
inverse node separations (Section~\ref{subsec:fp-cancellation}).  The stable
representation uses Opitz' divided difference formula.

\begin{definition}[Opitz node matrix]
For nodes \(\xi_1,\ldots,\xi_r\), define the upper-bidiagonal node matrix
\[
  Z(\xi_1,\ldots,\xi_r)
  =
  \begin{pmatrix}
    \xi_1 & 1      &        & 0\\
          & \xi_2 & \ddots &  \\
          &       & \ddots & 1\\
    0     &       &        & \xi_r
  \end{pmatrix}.
\]
\end{definition}

Opitz' formula states that, for an analytic function \(\varphi\),
\[
  \varphi[\xi_1,\ldots,\xi_r]
  =
  \bigl(\varphi(Z(\xi_1,\ldots,\xi_r))\bigr)_{1r}.
\]
This is a standard matrix form of divided differences, going back to Opitz and
summarized for example in de Boor's survey
\citetext{\citealp{Opitz1964,DeBoor2005DividedDifferences}; \citealp[Theorem~10.22]{Higham2008FunctionsOfMatrices}}.
When nodes coincide, the same identity is interpreted through confluent
divided differences.

To use Opitz' formula in floating point, we make two changes.  We write
\(\delta_k=s_k-s_0\) for the offsets of the nodes from their mean \(s_0\), which are small near
confluence, and evaluate matrix functions of \(Z(s_1,\ldots,s_r)\) by Taylor expansion
about \(s_0\), in powers of
\(Z(s_1,\ldots,s_r)-s_0I=Z(\delta_1,\ldots,\delta_r)\), which carries the offsets on
its diagonal.  We also
work with a logarithm of \(g\), after splitting off a factor that may vanish near the
cluster.  The logarithm can be built from log-gamma and log-Pochhammer divided
differences.

\begin{definition}[Higher-order log-ratio jet]
\label{def:higher-logratio-jet}
Let \(f\) be the product of the reciprocal-gamma factors of \(\Phi_{\rm reg}\) whose
zeros lie near the cluster, with \(f=1\) if there are none, and suppose that
\(\Phi_{\rm reg}/f\) is zero-free in a neighborhood of the cluster.  Let
\[
  \Lambda(s) = \log\bigl(\Phi_{\rm reg}(s)/f(s)\bigr)+s\log z,
\]
with the branch of \(\log z\) used in the
Mellin--Barnes integrand and any fixed analytic branch of \(\log(\Phi_{\rm reg}/f)\) near
the cluster.  With \(\sigma\) as in
Definition~\ref{def:higher-cluster-dd}, we define the \emph{higher-order
log-ratio jet} of the cluster as
\[
  \sigma\Bigl(\exp\bigl(\Lambda(Z(s_1,\ldots,s_r))\bigr)\,f(Z(s_1,\ldots,s_r))\Bigr)_{1r}.
\]
\end{definition}

Taking the logarithm only of \(\Phi_{\rm reg}/f\) keeps the radius of analyticity of
\(\Lambda\) large: a zero of a reciprocal-gamma factor near the cluster would make the
logarithm singular there although \(g\) itself is analytic, whereas \(f\) is entire
and is expanded directly.

By Opitz' formula, the higher-order log-ratio jet equals the grouped cluster of
Definition~\ref{def:higher-cluster-dd},
\begin{equation}
  C_r(s_1,\ldots,s_r;z)
  =
  \sigma\Bigl(\exp\bigl(\Lambda(Z(s_1,\ldots,s_r))\bigr)\,f(Z(s_1,\ldots,s_r))\Bigr)_{1r},
\label{eq:higher-cluster-opitz}
\end{equation}
because \(g=e^{\Lambda}f\) and \(\varphi\mapsto\varphi(Z(s_1,\ldots,s_r))\) is
multiplicative and compatible with composition
\citep{Higham2008FunctionsOfMatrices}.  For \(r=2\) and \(f=1\) the
matrix formula reduces to the scalar
\(D_n\operatorname{exprel}(\varepsilon D_n)\) construction of
Section~\ref{sec:jets}.  For \(r=3\) and \(r=4\) it gives the second and third
divided differences without forming the separated residue terms with their
inverse node-separation factors.

Sequentially grouping pairs can be appropriate for hierarchically separated
subclusters, but it is not symmetric and it does not represent a genuine
simultaneous collision.  The higher-order log-ratio jet therefore regularizes
the whole cluster at once.  When the members of the cluster are shifted by
integers relative to one another, the levels below the first full cluster
contain clusters of lower multiplicity.  These are evaluated by the
corresponding lower-order jet or as simple residues, like the unpaired head of
Section~\ref{sec:jets}.

The method represents \(\Lambda\) and \(f\) by their Taylor
polynomials \(T\) and \(T_f\) about \(s_0\) of a degree
\(d_{\mathrm{jet}}\ge r-1\).  At full confluence this is exact, because the
matrix \(Z(\delta_1,\ldots,\delta_r)\) is then nilpotent of index
\(r\).  For distinct nodes, it replaces \(\Lambda(Z(s_1,\ldots,s_r))\) and
\(f(Z(s_1,\ldots,s_r))\) by \(T(Z(s_1,\ldots,s_r))\) and \(T_f(Z(s_1,\ldots,s_r))\).
By Opitz' formula, the \((i,j)\) entries of the two error matrices are the divided
differences of \(\Lambda-T\) and \(f-T_f\) over \(s_i,\ldots,s_j\).  Let
\(\rho=\max_k|\delta_k|\), and let \(R_\Lambda>\rho\) be a radius of analyticity of
\(\Lambda\) about \(s_0\).  For every \(R'\) with \(\rho<R'<R_\Lambda\)
and every \(d_{\mathrm{jet}}\ge r-1\), Cauchy's estimate then gives
\begin{align*}
  &\big\|\Lambda(Z(s_1,\ldots,s_r))-T(Z(s_1,\ldots,s_r))\big\|\\
  &\qquad=O\!\left(d_{\mathrm{jet}}^{\,r-1}\Bigl(\frac{\rho}{R'}\Bigr)^{d_{\mathrm{jet}}-r+2}
    \max_{|s-s_0|=R'}|\Lambda(s)-\Lambda(s_0)|\right),\\
  &\big\|f(Z(s_1,\ldots,s_r))-T_f(Z(s_1,\ldots,s_r))\big\|\\
  &\qquad=O\!\left(d_{\mathrm{jet}}^{\,r-1}\Bigl(\frac{\rho}{R'}\Bigr)^{d_{\mathrm{jet}}-r+2}
    \max_{|s-s_0|=R'}|f(s)|\right),
\end{align*}
with constants that depend only on \(r\), \(R'\) and an upper bound
for \(\rho/R'\) that is less than \(1\).  Both errors
therefore decay geometrically in \(d_{\mathrm{jet}}\), and we choose \(d_{\mathrm{jet}}\)
such that both are \(O(u)\) relative to the maxima in these bounds, with \(u\) the unit roundoff
(Remark~\ref{rem:higher-conditioning-fp}).

\section{Error and convergence analysis}
\label{sec:error-convergence}

We analyze the confluent residue representations used in this work: the
Laurent residue formula at exact confluence, the optimized log-ratio jet formula
for near-confluent pole pairs, and its higher-order divided-difference
extension for isolated clusters.  Throughout this section, the branch of
\(\log z\) is fixed.  The method as described applies to the lower expansion for
\(p<q\) and to the upper expansion for \(p>q\).  The balanced case \(p=q\) is
left for future work.

\begin{remark}[Balanced case]
The jets resolve a local residue-cancellation
problem inside a chosen Slater expansion.  In the balanced finite-radius case
one must also handle the global connection problem: the valid continuation and
branch convention can depend on the position of \(z\) relative to the connection
circle, and a local stabilization of active residues does not by itself choose
or combine the correct connected representation.  An extension of the present
local confluence machinery to a full \(p=q\) connection algorithm may well
exist, but it requires additional branch and connection machinery beyond the
Slater-side residue methods studied here.
\end{remark}

\begin{definition}[Admissible parameter set]
\label{def:admissible-parameters}
A compact parameter set is \emph{admissible} for an isolated active cluster of
fixed multiplicity \(r\) if there is a radius \(R>0\), uniform in the parameters,
node separation, and residue index, such that: (i) the open discs of radius
\(R\) about the \(r\) active poles of each residue index contain no singularity
of the integrand other than those poles; (ii) after those pole factors are removed, the remainder
to which the logarithm is applied is jointly analytic and zero-free there; and
(iii) \(z\) remains in a compact subset of the supported lower or upper region
with a fixed branch of \(\log z\).  For a pair, the remainder in (ii) is the
factor \(H\) (or \(\widetilde H\)) of Section~\ref{sec:jets}.  In the
higher-order construction, it is \(\Phi_{\rm reg}/f\), with \(f\) as in
Definition~\ref{def:higher-logratio-jet}.  A cluster whose actual pole order is
lowered by a cancellation is classified by that lower order rather than as an
\(r\)-fold cluster.  A pair or cluster is called admissible when its parameters range
over such a set.
\end{definition}

For a pair, condition (ii) implies that no zero of a reciprocal-gamma factor lies
within distance \(R\) of the pair.  Admissibility thus excludes parameter sets on which a pole or, for a pair, a
zero of a further gamma factor of \eqref{eq:phi} approaches the cluster.  This
happens only when another parameter approaches a cluster parameter up to an
integer.

We treat a pair of active poles that coalesce at \(\varepsilon=0\) first, and an
isolated cluster of \(r\) poles in Section~\ref{subsec:higher-convergence}.
Throughout, the pair or cluster is admissible in the sense of
Definition~\ref{def:admissible-parameters}.  The following definition collects the
quantities of Section~\ref{sec:jets} that the analysis uses.

\begin{definition}[Grouped near-confluent coefficient]
\label{def:grouped-coeff}
Let \(X_n(\varepsilon)\) and \(Y_n(\varepsilon)\) be the paired coefficient
factors of the active near-confluent pole pair, given for the lower expansion by
\eqref{eq:Xn-lower}--\eqref{eq:Yn-lower} and for the upper expansion by
\eqref{eq:Xn-upper}--\eqref{eq:Yn-upper}.  The \emph{log-ratio} and \emph{divided
log-ratio} are
\[
  \Delta_n(\varepsilon)=\log Y_n(\varepsilon)-\log X_n(\varepsilon),
  \qquad
  D_n(\varepsilon)=\frac{\Delta_n(\varepsilon)}{\varepsilon},
\]
where \(\Delta_n\) denotes the analytic branch of \(\log(Y_n/X_n)\) on
\(|\varepsilon|<\min(1,R)\), with \(R\) as in Definition~\ref{def:admissible-parameters},
normalized by \(\Delta_n(0)=0\), and \(D_n(0)=\Delta_n'(0)\).  We
also set
\[
  A_n(\varepsilon)=\sigma\,(-1)^L z^{s_n}X_n(\varepsilon),
\]
where \(\sigma\) is the contour orientation of
Definition~\ref{def:higher-cluster-dd}.  The \emph{grouped coefficient}
\(P_n(\varepsilon)\) is, for \(\varepsilon\ne0\), the paired contribution
\eqref{eq:pn-x-y} in the lower case or \eqref{eq:pn-x-y-upper} in the upper case, and
\(P_n(0)=A_n(0)D_n(0)\).
\end{definition}

The branch \(\Delta_n\) exists and is unique on this disc, since
\(X_n(0)=Y_n(0)\) and both factors are analytic and non-vanishing there
for an admissible pair (proof of
Lemma~\ref{lem:logratio-limit}).  Since \(A_n\) carries the contour
orientation, \eqref{eq:pn-x-y} and \eqref{eq:pn-x-y-upper} give
\begin{equation}
  P_n(\varepsilon)
  =
  A_n(\varepsilon)\,\frac{\expmone(\Delta_n(\varepsilon))}{\varepsilon}
  =
  A_n(\varepsilon)\,D_n(\varepsilon)\,
  \exprel\!\left(\varepsilon D_n(\varepsilon)\right),
\label{eq:pn-jet}
\end{equation}
with \(\expmone\) and \(\exprel\) as in Remark~\ref{rem:expm-exprel}.  We call
\(A_n\) the \emph{prefactor} of \(P_n\).  The first form
holds for \(\varepsilon\ne0\), and the second also at \(\varepsilon=0\).  For
\(\varepsilon\ne0\), \eqref{eq:pn-jet} holds with any branch of the logarithm, since
\(e^{\Delta_n}=Y_n/X_n\).

The log-ratio jet evaluates \(D_n(\varepsilon)\) directly by divided differences
of log-gamma and log-Pochhammer terms, as in \eqref{eq:Dn-lower}, so
the near-cancelling difference \(X_n-Y_n\) is never formed.  Each divided
difference is taken on the branch that stays bounded as \(\varepsilon\to0\).  The
assembled \(D_n\) therefore belongs to the normalized branch of \(\Delta_n\), without an
additional multiple of \(2\pi\mathrm{i}/\varepsilon\) from another choice of branch.

\subsection{Convergence rate and tail bounds}

We first record the convergence rate of the confluent Slater series.

\begin{lemma}[Slater tail envelope and ratio]
\label{lem:slater-tail-ratio}
Let \(P_n\) be the grouped coefficient of Definition~\ref{def:grouped-coeff} for an
exactly or nearly confluent active pole pair in a lower Slater expansion with
\(p<q\), where the separation \(\varepsilon\) may be complex.  For \(\varepsilon\) and the
remaining parameters in an admissible set, there
are constants \(C\) and \(M\), depending only on that set, such that
\(|P_n|\le E_n\) with
\[
  E_n=C\,\frac{|z|^n}{(n!)^{q-p}}(n+1)^M,
  \qquad
  \frac{E_{n+1}}{E_n}
  =
  |z|\, n^{-(q-p)}
  \left(1+O\!\left(\frac{1}{n}\right)\right),
  \qquad n\to\infty.
\]
Similarly, for an upper Slater expansion with \(p>q\),
\[
  E_n=C\,\frac{|z|^{-n}}{(n!)^{p-q}}(n+1)^M,
  \qquad
  \frac{E_{n+1}}{E_n}
  =
  \frac{1}{|z|}\, n^{-(p-q)}
  \left(1+O\!\left(\frac{1}{n}\right)\right).
\]
For any fixed \(0<\rho_0<\min(R,1)/2\), with \(R\) as in
Definition~\ref{def:admissible-parameters}, the constants, now also depending on
\(\rho_0\), can be chosen such that, for parameters in the set with
\(|\varepsilon|<\rho_0\), the bound \(|P_n|\le E_n\) also holds for the analytic
continuation of \(P_n\) in \(\varepsilon\), with the remaining parameters fixed, to
\(|\varepsilon|\le\rho_0\).  The grouped series converges absolutely, and uniformly on
admissible sets.  At exact confluence the same ratio formulas hold with
\(E_{n+1}/E_n\) replaced by \(|P_{n+1}/P_n|\).
The bound \(|P_n|\le E_n\) on the set and the absolute convergence also hold for an
isolated cluster of any fixed multiplicity \(r\), with the higher-order grouped cluster
\(C_{r,n}\) of residue index \(n\) in place of \(P_n\).
\end{lemma}

\begin{proof}
For \(\varepsilon\ne0\), \(P_n\) is
\((-1)^Lz^{s_n}(X_n-Y_n)/\varepsilon\) by \eqref{eq:pn-x-y}, and similarly in
the upper case by \eqref{eq:pn-x-y-upper}.  By Stirling's series
with its explicit remainder bound \citep[Eq.~5.11.1 and \S5.11(ii)]{DLMF},
\(\Gamma(n+a)/\Gamma(n+b)=n^{a-b}(1+O(1/n))\) uniformly for \(a\) and \(b\) in
compact sets.  Applied after the reflection
formula \citep[Eq.~5.5.3]{DLMF} to the gamma factors whose
argument tends to \(-\infty\), where the radius \(R\) keeps the sine factors of
the reflection bounded away from zero, this bounds each of \(z^{s_n}X_n\)
and \(z^{s_n}Y_n\) by
\[
 C\,\frac{|z|^n}{(n!)^{q-p}}(n+1)^M
 \quad\hbox{in the lower case},
 \qquad
 C\,\frac{|z|^{-n}}{(n!)^{p-q}}(n+1)^M
 \quad\hbox{in the upper case},
\]
for constants \(C,M\) independent of \(n\) and of the parameters.  The quotient by
\(\varepsilon\) has a removable singularity at \(\varepsilon=0\), with value \(P_n(0)\) by
\eqref{eq:pn-jet}.  Fix
\(0<\rho_0<\min(R,1)/2\).  The factor \(H\) (or
\(\widetilde H\)) does not depend on \(\varepsilon\), so for parameters in the
set with \(|\varepsilon|<\rho_0\) the factors \(X_n\) and \(Y_n\) continue
analytically in \(\varepsilon\) to the closed disc \(|\varepsilon|\le\rho_0\), and
the displayed bound holds on that disc with the same uniformity and possibly larger
\(C\) and \(M\).  For \(|\varepsilon|\ge\rho_0\) the grouped coefficient is
bounded by \(2/\rho_0\) times the displayed bound.  For \(|\varepsilon|<\rho_0\),
its continuation to \(|\varepsilon|\le\rho_0\) is analytic in \(\varepsilon\), so by the maximum principle it is bounded by
its maximum on \(|\varepsilon|=\rho_0\), hence by the same quantity.  Thus,
after enlarging \(C\), the envelope \(E_n\) of the statement holds.  Its successive
ratios have the asserted form, and the ratio test proves absolute
convergence, uniform on admissible sets.

At exact confluence \(P_n=A_n(0)D_n(0)\).  By the gamma recurrences, the ratio
\(|A_{n+1}/A_n|\) is \(|z|\) times a quotient of \(p\) factors \(|n+x|\) by \(q\)
factors \(|n+y|\) in the lower case, and \(1/|z|\) times a quotient of \(q\) by
\(p\) such factors in the upper case, with fixed shifts \(x,y\).  Expanding
\((n+x)/n=1+x/n\) gives the asserted ratio for \(A_n\).  The
factor \(D_n(0)\) consists, after reflection of the digamma functions whose argument
tends to \(-\infty\), of \(\log z\), constants, and signed digamma values
\(\psi(n+a)\), harmonic numbers included.  Since \(\psi(n+a)=\log n+O(1/n)\)~\citep[Eq.~5.11.2 and
\S5.11(ii)]{DLMF}, the same factor count gives
\(D_n(0)=(p-q)\log n+\lambda+O(1/n)\) with a constant \(\lambda\).  As
\(p\ne q\), \(D_n(0)\) has successive ratio \(1+O(1/n)\), which gives the asserted
ratio for \(P_n\).  At fixed \(\varepsilon\ne0\) the same recurrences give this ratio
for each of the two paired terms separately.

For an isolated cluster of fixed multiplicity \(r\), the residue theorem gives
\(C_{r,n}\) as \(\sigma/(2\pi i)\) times the integral of \(\Phi(s)z^s\) over
the positively oriented boundary of the union of the discs of radius \(R/2\) about
the \(r\) poles of residue index \(n\).  By Definition~\ref{def:admissible-parameters}(i) this boundary
stays at distance at least \(R/2\) from every singularity of the integrand, and its
length is at most \(\pi rR\).  On it the same gamma-ratio asymptotics bound the
integrand by the displayed form with a possibly larger \(M\), which gives the
envelope.
\end{proof}

\begin{remark}[Why Lemma~\ref{lem:slater-tail-ratio} uses an envelope]
\label{rem:complex-tail-envelope}
For \(\varepsilon\ne0\), Lemma~\ref{lem:slater-tail-ratio} gives the ratio formula for
the envelope \(E_n\), but not for \(P_n\) itself.  The following example shows why.
For the elementary lower pair with \(p=0\), \(q=m=2\), \(L=0\),
\(b_1=0\), and \(b_2=\varepsilon\), the factors in
\eqref{eq:Xn-lower}--\eqref{eq:Yn-lower} satisfy
\[
 \frac{Y_n}{X_n}
 =
 \frac{\Gamma(1-\varepsilon)}{\Gamma(1+\varepsilon)}
 z^\varepsilon\frac{(1-\varepsilon)_n}{(1+\varepsilon)_n}.
\]
If \(\varepsilon=i\tau\) with \(\tau\in\mathbb R\setminus\{0\}\) and
\(z>0\), this ratio has modulus one, while
\[
 \frac{Y_{n+1}/X_{n+1}}{Y_n/X_n}
 =\frac{n+1-i\tau}{n+1+i\tau}
 =\exp\!\left(-\frac{2i\tau}{n}+O(n^{-2})\right).
\]
Its phase therefore winds logarithmically with steps tending to zero, so
\(1-Y_n/X_n\), and hence the grouped coefficient relative to \(X_n\), passes
arbitrarily close to zero along a subsequence.  In the last step before the phase
passes a multiple of \(2\pi\), the factor
\(|1-Y_{n+1}/X_{n+1}|/|1-Y_n/X_n|\) is at most \(1/2+o(1)\), so it does not tend
to one.  The adjacent-term ratio formula of
Lemma~\ref{lem:slater-tail-ratio} therefore does not extend to the grouped
coefficient for general complex \(\varepsilon\), although the envelope \(E_n\) and
absolute convergence are unaffected.
\end{remark}

\begin{lemma}[Cancellation-free tail certificate]
\label{lem:logratio-tail-certificate}
Write the grouped coefficient, as in \eqref{eq:pn-jet}, as
\[
  P_n=A_nD_n\exprel(\varepsilon D_n),
\]
with \(A_n\) and \(D_n\) as in Definition~\ref{def:grouped-coeff}.  Set
\(\varrho=|z|\) in the lower branch or \(\varrho=|z|^{-1}\) in the upper branch.
For the transition from index \(k-1\) to \(k\), define the following multisets
of fixed shifts:
\[
\begin{array}{lll}
\text{lower:}&
\mathcal U=\{L+b_1-a_j\}_{j=1}^{p},&
\mathcal V=\{L,-\varepsilon\}
 \mathbin{\cup}\{L+b_1-b_j\}_{j=3}^{q},\\
&
\mathcal W=\{0,L\}\mathbin{\cup}\mathcal U
 \mathbin{\cup}\{L+b_1-b_j\}_{j=3}^{q},&\\[1ex]
\text{upper:}&
\mathcal U=\{L+b_j-a_1\}_{j=1}^{q},&
\mathcal V=\{L,\varepsilon\}
 \mathbin{\cup}\{L+a_j-a_1\}_{j=3}^{p},\\
&
\mathcal W=\{0,L\}\mathbin{\cup}\mathcal U
 \mathbin{\cup}\{L+a_j-a_1\}_{j=3}^{p}.&
\end{array}
\]
Define
\begin{align}
\vartheta_N
&=
\frac{\varrho}{(N+1)^{|p-q|}}
\frac{\displaystyle\prod_{x\in\mathcal U}(1+|x|/(N+1))}
     {\displaystyle\prod_{y\in\mathcal V}
       \left(1+\frac{\min(\operatorname{Re}y,0)}{N+1}\right)},
\label{eq:tail-qR}\\
c_N
&=
\sum_{w\in\mathcal W}
\frac{1}
     {\displaystyle
       1+\frac{\min(\operatorname{Re}w,0)-|\varepsilon|}{N+1}},
\label{eq:tail-cR}\\
h(\mu)
&=\mu\,\exprel(|\varepsilon|\mu),\qquad \mu_N=1+|D_N|,\qquad
\Theta_N=\vartheta_N\exp\!\left((|\varepsilon|+1)\frac{c_N}{N+1}\right).
\label{eq:tail-thetaR}
\end{align}
For all sufficiently large \(N\), one has
\begin{equation}
N+1+\operatorname{Re}w>|\varepsilon|\quad\text{for all }w\in\mathcal W,
\qquad\text{and}\qquad
\Theta_N<1,
\label{eq:tail-conditions}
\end{equation}
and for every \(N\) satisfying \eqref{eq:tail-conditions}, the remaining tail of the
grouped series satisfies
\begin{equation}
\left|\sum_{n=N+1}^{\infty}P_n\right|
\le
\frac{
 |A_N|\vartheta_N h(\mu_N+c_N/(N+1))
}{
 1-\Theta_N
}.
\label{eq:logratio-certified-tail}
\end{equation}
This bound holds for real or complex \(\varepsilon\), including the resonant
purely imaginary case of Remark~\ref{rem:complex-tail-envelope}, and extends
continuously to \(\varepsilon=0\).  It contains no
\(1/|\varepsilon|\) factor.
\end{lemma}

\begin{proof}
The gamma and Pochhammer recurrences in
\eqref{eq:Xn-lower}--\eqref{eq:Yn-upper} give exactly
\[
  \left|\frac{A_k}{A_{k-1}}\right|
  =
  \varrho\,
  \frac{\prod_{x\in\mathcal U}|k+x|}
       {\prod_{y\in\mathcal V}|k+y|}.
\]
For \(k\ge N+1\),
\[
 |k+x|\le k(1+|x|/(N+1)),\qquad
 |k+y|\ge
 k\left(1+\frac{\min(\operatorname{Re}y,0)}{N+1}\right).
\]
The lower bound on \(|k+y|\) is positive by the first condition in \eqref{eq:tail-conditions},
since every \(y\in\mathcal V\) satisfies \(N+1+\operatorname{Re}y>0\).  There are \(|p-q|\) more
denominator than numerator factors, hence
\[
  |A_k/A_{k-1}|\le \vartheta_N,\qquad k\ge N+1.
\]

The same recurrences write \(D_k-D_{k-1}\) as a sum of terms, each of which is, up to
sign, either \(\log(1\pm\varepsilon/(k+w))/\varepsilon\) or its
\(\varepsilon=0\) limit \(1/(k+w)\), with one term for each shift
\(w\in\mathcal W\).  For \(\varepsilon\ne0\), the logarithms are principal, which
continues \(\Delta_k\) from any branch of \(\Delta_N\) and does not change \(P_k\).
For \(|x|<1\),
\[
 |\log(1+x)|
 \le\sum_{j\ge1}\frac{|x|^j}{j}
 \le\frac{|x|}{1-|x|}.
\]
The first condition in \eqref{eq:tail-conditions} therefore gives
\[
 |D_k-D_{k-1}|\le\frac{c_N}{k},\qquad k\ge N+1.
\]
Starting from \(\mu_N=1+|D_N|\), define the scalar majorant recursively by
\(\mu_k=\mu_{k-1}+c_N/k\).  The power series for \(\exprel\) gives
\[
 |D_k\exprel(\varepsilon D_k)|
 \le h(\mu_k).
\]
For \(\mu\ge1\),
\[
 \frac{d}{d\mu}\log h(\mu)
 =
 \frac{|\varepsilon|}{1-e^{-|\varepsilon|\mu}}
 \le |\varepsilon|+\frac1\mu
 \le |\varepsilon|+1,
\]
with the \(\varepsilon=0\) case understood by continuity.  Hence
\[
 \frac{h(\mu_k)}{h(\mu_{k-1})}
 \le
 \exp\!\left((|\varepsilon|+1)\frac{c_N}{k}\right)
 \le
 \exp\!\left((|\varepsilon|+1)\frac{c_N}{N+1}\right).
\]
The positive envelope
\[
 \mathcal E_k=|A_N|\vartheta_N^{k-N}h(\mu_k),\qquad k\ge N+1,
\]
thus satisfies \(|P_k|\le\mathcal E_k\) and \(\mathcal E_{k+1}/\mathcal E_k\le\Theta_N<1\),
and \(\mathcal E_{N+1}\) is the numerator in \eqref{eq:logratio-certified-tail}.  Summing
its geometric majorant proves \eqref{eq:logratio-certified-tail}.  The bound contains no
division by \(\varepsilon\), so it remains finite at confluence.

The first condition in \eqref{eq:tail-conditions} holds for all sufficiently large
\(N\).  As \(N\to\infty\), the
products in \eqref{eq:tail-qR} are \(1+O(1/N)\) and \(c_N\) is bounded, so
\[
 \Theta_N=\frac{\varrho}{(N+1)^{|p-q|}}\bigl(1+O(1/N)\bigr)\to0,
\]
because \(|p-q|\ge1\).
\end{proof}

Thus the exact Laurent series and the complex-separation log-ratio jet series
have the same hypergeometric tail envelope \(E_n\) of Lemma~\ref{lem:slater-tail-ratio}.  The confluent transformation
changes the coefficient representation, but not the leading Slater convergence
rate.  For complex separations the envelope formulation is essential: the two
paired terms may have nearly equal magnitudes and a slowly rotating relative
phase, so the grouped coefficient can pass near zero even though both terms
retain the stated tail rate.  Such secondary cancellation can spoil a
pointwise adjacent-term ratio without affecting absolute convergence.
Lemma~\ref{lem:logratio-tail-certificate} bypasses that obstruction by
majorizing the non-cancelling prefactor and divided log-ratio separately.

\subsection{The log-ratio jet and its confluent limit}

We now show that the grouped coefficient of
Definition~\ref{def:grouped-coeff} has the Laurent residue as its
\(\varepsilon\to0\) limit.

\begin{lemma}[Exact limit of the log-ratio jet]
\label{lem:logratio-limit}
Let \(P_n\) be the grouped coefficient of Definition~\ref{def:grouped-coeff}, and let
\(\varepsilon_0=\min(1,R)\) with \(R\) as in
Definition~\ref{def:admissible-parameters}.  The functions \(A_n\), \(\Delta_n\) and
\(P_n\) are analytic for \(|\varepsilon|<\varepsilon_0\), and
\[
  P_n(0)=\sigma z^{s_n}\bigl(c_{-1,n}+c_{-2,n}\log z\bigr),
\]
the corresponding oriented double-pole Laurent contribution.
\end{lemma}

\begin{proof}
The upper factors \eqref{eq:Xn-upper}--\eqref{eq:Yn-upper} have the same structure as
the lower factors \eqref{eq:Xn-lower}--\eqref{eq:Yn-lower}, with
\(\varepsilon\mapsto-\varepsilon\) in the gamma and Pochhammer factors, so we consider
the latter.  Let \(|\varepsilon|<\varepsilon_0\).  Then \(\Gamma(1\pm\varepsilon)\),
\((1-\varepsilon)_n\) and \((1+\varepsilon)_K\) are analytic and non-vanishing because
\(|\varepsilon|<1\), \(H(s_n+\varepsilon)\) is analytic and non-vanishing by
Definition~\ref{def:admissible-parameters}(ii) because \(|\varepsilon|<R\), and
\(z^{\varepsilon}=e^{\varepsilon\log z}\) is entire and non-vanishing.  Hence \(X_n\),
\(Y_n\) and \(A_n\) are analytic and non-vanishing.  Since \(X_n(0)=Y_n(0)\), the branch
\(\Delta_n\) of \(\log(Y_n/X_n)\) with \(\Delta_n(0)=0\) exists and is analytic on this
disc.  Therefore \(D_n=\Delta_n/\varepsilon\), with \(D_n(0)=\Delta_n'(0)\), is analytic,
and so is \(P_n\) by \eqref{eq:pn-jet}.

For \(\varepsilon\ne0\), \(P_n\) is the oriented sum of the two residues by
\eqref{eq:pn-x-y} or \eqref{eq:pn-x-y-upper}.  By Lemma~\ref{lem:higher-logratio-dd}
with \(r=2\) and the circle of radius \(\varepsilon_0/2\) about \(s_n\), which encloses
exactly these two poles for \(|\varepsilon|<\varepsilon_0/2\), this sum tends to
\(\sigma z^{s_n}(c_{-1,n}+c_{-2,n}\log z)\) as \(\varepsilon\to0\).  By continuity, this limit is \(P_n(0)\).
\end{proof}

\begin{corollary}[First-order convergence to Laurent]
\label{cor:finite-eps-rate}
Let \(S_J(\varepsilon;z)=\sum_{n\ge0}P_n(\varepsilon;z)\) be the grouped
log-ratio jet series of an admissible pair, and let
\(S_L(0;z)=\sum_{n\ge0}\sigma z^{s_n}(c_{-1,n}+c_{-2,n}\log z)\) be the exact Laurent
series at \(\varepsilon=0\).  Then
\[
  S_J(\varepsilon;z)-S_L(0;z)
  =
  O(\varepsilon),
  \qquad \varepsilon\to0,
\]
uniformly on admissible sets.
\end{corollary}

\begin{proof}
Fix \(\rho_0\) as in Lemma~\ref{lem:slater-tail-ratio}, so that
\(\rho_0<\varepsilon_0\) with the \(\varepsilon_0\) of
Lemma~\ref{lem:logratio-limit}, independently of \(n\).  The
difference \(P_n(\varepsilon;z)-P_n(0;z)\) is analytic on \(|\varepsilon|\le\rho_0\)
and vanishes at \(\varepsilon=0\).  Since \(|P_n|\le E_n\) on this disc by
Lemma~\ref{lem:slater-tail-ratio}, with the envelope \(E_n\) for this \(\rho_0\), the
Schwarz lemma gives
\[
  |P_n(\varepsilon;z)-P_n(0;z)|
  \le
  \frac{2|\varepsilon|}{\rho_0}E_n .
\]
The sum
\(\sum_{n\ge0}E_n\) is finite and bounded uniformly on the admissible set.
Summing the inequality over \(n\) proves the claim, since by
Lemma~\ref{lem:logratio-limit} \(P_n(0;z)\) is the Laurent term.
\end{proof}

\subsection{Higher-order convergence}
\label{subsec:higher-convergence}

The higher-order grouped cluster and its stable Opitz representation were
defined in Section~\ref{subsec:higher-confluence}.  Here we record the
corresponding convergence statement.  It is the \(r\)-fold analogue of
Corollary~\ref{cor:finite-eps-rate}: if the cluster nodes vary analytically and
remain isolated, the grouped divided difference varies analytically with them,
so the finite-separation jet approaches the higher Laurent residue at first
order in the cluster separation.

\begin{corollary}[Higher-order convergence to Laurent]
\label{cor:higher-order-limit}
For fixed \(z\), let the parameters \(a_j\) and \(b_j\) of \(\Phi\), and hence the cluster
nodes, depend analytically on a separation parameter \(\varepsilon\) for
\(|\varepsilon|\le\rho_1\) and, together with \(z\), lie in an admissible set for an
isolated cluster of multiplicity \(r\) whose nodes coincide at \(\varepsilon=0\).  Let
\(C_{r,n}(\varepsilon)\) be the higher-order grouped cluster of residue index \(n\), and
let \(S_J(\varepsilon;z)=\sum_{n\ge0}C_{r,n}(\varepsilon)\) and
\(S_L(0;z)=\sum_{n\ge0}C_{r,n}(0)\) be the grouped series and the exact Laurent series.
Then
\[
  C_{r,n}(\varepsilon)-C_{r,n}(0)=O(\varepsilon)
  \quad\hbox{for each } n,
  \qquad
  S_J(\varepsilon;z)-S_L(0;z)=O(\varepsilon),
  \qquad \varepsilon\to0,
\]
uniformly over all such families with the same admissible set and the same
\(\rho_1\).
\end{corollary}

\begin{proof}
Let \(|\varepsilon_*|\le\rho_1\) and let \(R\) be as in
Definition~\ref{def:admissible-parameters}.  Consider the boundary of the union of the
discs of radius \(R/2\) about the \(r\) nodes of residue index \(n\) at
\(\varepsilon_*\).  By part (i) of that definition, for \(\varepsilon\) near
\(\varepsilon_*\) this contour still encloses exactly the cluster of residue index
\(n\), with no pole of \(\Phi\) on it.  As in the proof of
Lemma~\ref{lem:higher-logratio-dd}, \(C_{r,n}(\varepsilon)\) is therefore analytic near
\(\varepsilon_*\), and hence on \(|\varepsilon|\le\rho_1\).  Since
\(|C_{r,n}(\varepsilon)|\le E_n\) there by Lemma~\ref{lem:slater-tail-ratio}, the Schwarz
lemma gives
\[
  |C_{r,n}(\varepsilon)-C_{r,n}(0)|
  \le
  \frac{2|\varepsilon|}{\rho_1}E_n .
\]
Summing over \(n\) proves the claim, since \(\sum_{n\ge0}E_n\) is finite and bounded
uniformly on the admissible set, and by Lemma~\ref{lem:higher-logratio-dd}
\(C_{r,n}(0)\) is the Laurent contribution.
\end{proof}

\subsection{Floating-point cancellation}
\label{subsec:fp-cancellation}

The raw separated Slater representation is ill-conditioned near confluence.
Up to the factor \(\pm(-1)^Lz^{s_n}\), the paired contribution \eqref{eq:pn-x-y} or
\eqref{eq:pn-x-y-upper} has the form
\[
  \frac{X_n(\varepsilon)-Y_n(\varepsilon)}{\varepsilon},
\]
where \(X_n(\varepsilon)\) and \(Y_n(\varepsilon)\) approach the same limit as
\(\varepsilon\to0\).  If the two factors are computed with relative errors of order \(u\), as
\(\widehat X_n\) and \(\widehat Y_n\), then their difference
satisfies \citep{Higham2002Accuracy}
\[
  \frac{
    |(\widehat X_n-\widehat Y_n)-(X_n-Y_n)|
  }{
    |X_n-Y_n|
  }
  \lesssim
  u
  \frac{|X_n|+|Y_n|}{|X_n-Y_n|},
\]
where \(u\) is the unit roundoff.  For fixed \(n\) and an admissible pair,
\(X_n(0)=Y_n(0)\ne0\), so that
\[
  |X_n-Y_n|=O(|\varepsilon|)
  \qquad\text{and}\qquad
  |X_n|+|Y_n|\to2|X_n(0)|\ne0,
  \qquad \varepsilon\to0,
\]
and this bound on the relative error in the numerator grows at least like
\(u/|\varepsilon|\).

The log-ratio jet avoids this cancellation by evaluating \(D_n\) directly as the
sum \eqref{eq:Dn-lower} of \(\log z\) and difference quotients.  We write
\(D_n=\sum_{i=0}^{F}d_i\) for its summands, with \(d_0=\log z\) and \(F\) the number of
difference quotients.
The error analysis rests on the following accuracy model for the primitives,
which is a property of their implementation and is not proved here.  For
details on the stable evaluation of such primitives we refer to
\citet{Higham2002Accuracy} for \(\log1p\), \(\expmone\), and
\(\exprel\), and to \citet{Forrey1997} and \citet{MichelStoitsov2008} for
gamma-function differences at small separation.  For our implementation, the
assumption is supported by the experiments of Section~\ref{sec:experiments}: the
grouped coefficient shows no spacing-dependent loss
(Figure~\ref{fig:coefficient-cancellation}), and the error of the jet stays
flat as the separation decreases (Figure~\ref{fig:tube-float64}).

\emph{Assumption (A).}  Each divided-difference primitive returns
\(\widehat d_i\) with
\[
  |\widehat d_i-d_i|\le c\,u\,S_i,
\]
with a constant \(c\) independent of \(\varepsilon\) and \(n\), where
\(S_i\ge |d_i|\) is a local absolute error scale that, for each \(n\), is bounded
uniformly for \(|\varepsilon|\le\rho_0\), for a fixed \(\rho_0\) as in
Lemma~\ref{lem:slater-tail-ratio}, and the prefactor \(A_n\) and
the function \(\exprel\) are evaluated with relative error \(O(u)\).

Unlike a relative bound, the absolute form remains meaningful when \(d_i=0\).  Including
rounding in the summation gives the spacing-free absolute bound
\[
  |\widehat D_n-D_n|
  =O(u\mathcal S_{D,n}),
  \qquad
  \mathcal S_{D,n}=(F+1)\sum_{i=0}^{F}S_i.
\]
When \(D_n\ne0\), division by \(|D_n|\) gives the relative form
\[
  \frac{|\widehat D_n-D_n|}{|D_n|}
  =O\!\left(u\frac{\mathcal S_{D,n}}{|D_n|}\right).
\]
For the complete grouped coefficient \(P_n=A_nD_n\exprel(\varepsilon D_n)\), note
that \(\frac{d}{dD}\bigl[D\exprel(\varepsilon D)\bigr]=e^{\varepsilon D}\).
To first order in \(u\), assumption (A) therefore gives
\[
  |\widehat P_n-P_n|=O(u\,\mathcal S_{J,n}),
  \qquad
  \mathcal S_{J,n}
  =|A_n|\,\bigl|e^{\varepsilon D_n}\bigr|\,\mathcal S_{D,n}+|P_n|,
\]
where \(|e^{\varepsilon D_n}|=|Y_n/X_n|\) is bounded for
\(|\varepsilon|\le\rho_0\), for each \(n\).  For \(P_n\ne0\), define
\[
  K_J(n,z,\varepsilon)
  =\frac{\mathcal S_{J,n}}{|P_n|}.
\]
Away from zeros or ill-conditioned values of the individual primitives,
\(S_i=O(|d_i|)\). When the final divided difference is not intrinsically small,
the \(D_n\) component of \(K_J\) is therefore modest.  Near a zero, the absolute bound remains valid
while the relative condition factor may grow.  In either form the bound
contains no explicit raw \(1/|\varepsilon|\) subtraction amplification.

For an \(r\)-fold cluster the separated divided-difference residue formula
\(g[s_1,\ldots,s_r]=\sum_{k}g(s_k)/\prod_{j\ne k}(s_k-s_j)\) contains products of
inverse node separations.  For a fixed-shape collision \(s_k=s_0+h\xi_k\), \(h\to0\),
with distinct fixed \(\xi_k\) summing to zero, these scale like \(\delta^{-(r-1)}\), where \(\delta\) is
the cluster diameter.  Direct summation can therefore amplify local floating-point
errors like \(O(u\,\delta^{-(r-1)})\) before the \(r\) large terms cancel to a
finite value.  When that value is nonzero and comparable to the regularized
coefficient scale, about \((r-1)\log_{10}\delta^{-1}\) digits are lost.  Clusters
with some separations much smaller than \(\delta\) can lose more.  The higher-order
log-ratio jet removes this amplification in the same way as the pair method: it evaluates the smooth log-coefficient
\(\Lambda\) of Definition~\ref{def:higher-logratio-jet} and then computes the divided
difference of \(g=e^{\Lambda}f\) by a small matrix exponential, rather than subtracting
separated residues.

For exact Laurent evaluation, the coefficient \(c_{-1,n}\) is itself a sum,
\(c_{-1,n}=c_{-2,n}\sum_{i=1}^{F}d_i(0)\), where the \(d_i(0)\) are the signed
digamma and harmonic-number values contributed by the individual factors.  The
corresponding local floating-point condition number is bounded, up to a
constant factor, by
\[
  K_L(n,z)
  =
  \frac{\sum_{i=0}^{F}|d_i(0)|}{|D_n(0)|}\,
  K_{\Gamma}(n),
  \qquad
  D_n(0)=\log z+\sum_{i=1}^{F}d_i(0),
\]
where \(K_{\Gamma}(n)\) bounds the relative forward error in evaluating the
gamma-product coefficient, in units of \(u\).  If each gamma or Pochhammer factor is evaluated with relative forward error
\(O(u)\), product rounding gives \(K_{\Gamma}(n)=O(F)\) for \(Fu\le\tfrac12\)
\citep[Lemma~3.1]{Higham2002Accuracy}.

If the \(d_i(0)\) are likewise evaluated with relative error \(O(u)\), the
remaining loss comes from the first factor of \(K_L\).  It is large when the
log-polynomial combination
\[
  c_{-1,n}+c_{-2,n}\log z=c_{-2,n}D_n(0)
\]
nearly cancels, that is, when \(|D_n(0)|\) is small compared with
\(\sum_i|d_i(0)|\).  This is a cancellation mechanism separate from the
\(1/|\varepsilon|\) amplification of the separated Slater formula, and it does not
depend on \(\varepsilon\).  It affects both confluent representations alike, since the
same ratio \(\sum_i|d_i|/|D_n|\) appears in \(K_J\) and has the ratio in \(K_L\) as its
limit as \(\varepsilon\to0\).

\subsection{Summation conditioning}
\label{subsec:summation-conditioning}

The condition factors above are local: \(K_J\) and \(K_L\) bound the error of a
single grouped or Laurent coefficient.  A residue-series value is a sum of many
such coefficients together with the remaining separated series, and this sum
can itself be ill-conditioned.  Let \(T_0,\ldots,T_N\) be all retained terms
(grouped, unpaired, and ordinary), and let \(S_N=\sum_{n=0}^{N}T_n\) be their
sum.  For \(S_N\ne0\), define the summation condition number
\begin{equation}
  \kappa_{\rm sum}=\frac{\sum_{n=0}^{N}|T_n|}{|S_N|},
\label{eq:sum-kappa}
\end{equation}
the series analogue of the family-level proxy \eqref{eq:slater-kappa}.

\begin{lemma}[Summation conditioning]
\label{lem:summation-conditioning}
Let \(S_N=\sum_{n=0}^{N}T_n\) be the sum of the retained terms as in
\eqref{eq:sum-kappa}, and suppose that each \(T_n\) is evaluated in floating-point
arithmetic with unit roundoff \(u\), giving a computed value \(\widehat T_n\) with
\[
  |\widehat T_n-T_n|=O(uK_n)|T_n|
\]
for some \(K_n\ge1\).  Let \(\widehat S_N\) be the result of adding
\(\widehat T_0,\ldots,\widehat T_N\) by the cascaded compensated summation
\texttt{Sum2} of \citet{OgitaRumpOishi2005AccurateSum} without overflow.  Let
\(K_*=\max_{n\le N}K_n\) and \(\gamma_{N+1}=(N+1)u/(1-(N+1)u)\).  If \(S_N\ne0\),
\((N+1)u<1\) and \(uK_*\) is bounded, then
\[
  \frac{|\widehat S_N-S_N|}{|S_N|}
  =O\!\left(u+(uK_*+\gamma_{N+1}^2)\kappa_{\rm sum}\right).
\]
For fixed \(N\), the right-hand side is \(O(uK_*\kappa_{\rm sum})\) as
\(u\to0\).
\end{lemma}

\begin{proof}
By assumption, the errors of the terms satisfy
\(e:=\sum_{n=0}^{N}|\widehat T_n-T_n|=O(uK_*)\sum_{n=0}^{N}|T_n|\).
By \citet[Proposition~4.5]{OgitaRumpOishi2005AccurateSum}, applied to the real
and imaginary parts, accumulation contributes at most a constant times
\(u\bigl|\sum_{n=0}^{N}\widehat T_n\bigr|+\gamma_{N+1}^2\sum_{n=0}^{N}|\widehat T_n|\).
Using \(\bigl|\sum_{n=0}^{N}\widehat T_n\bigr|\le |S_N|+e\) and
\(\sum_{n=0}^{N}|\widehat T_n|\le\sum_{n=0}^{N}|T_n|+e\), and adding the term errors,
gives the bound.  For fixed \(N\), \(\gamma_{N+1}^2=O(u^2)\), and
\(\kappa_{\rm sum}\ge1\) gives the last claim.
\end{proof}

The factor \(K_n\) is the local condition factor of the term: \(K_J\) for a grouped term
of a pair, \(K_L\) for a Laurent term, \(K_\Gamma\) for a separated term, and the relative
form of Remark~\ref{rem:higher-conditioning-fp} for a higher-order cluster.

Cancellation between grouped terms is distinct from the raw
\(1/|\varepsilon|\) amplification and can affect both the Laurent series and
the log-ratio jet.  The condition number \(\kappa_{\rm sum}\) still depends on
\(\varepsilon\) through the terms and their sum, and can grow near a zero of
that sum.  In particular, a convergent power series evaluated away from its
natural regime can have large summation cancellation even at exact confluence.  For raw Slater, whose
paired terms enter \eqref{eq:sum-kappa} separately, \(\kappa_{\rm sum}\) also
contains the \(1/|\varepsilon|\) cancellation.  On the lower branch the largest
terms grow like \(\exp(\nu|z|^{1/\nu})\), \(\nu=q-p\), as \(|z|\) increases, and
on the upper branch the same holds with \(|z|\) replaced by \(1/|z|\) and
\(\nu=p-q\), whereas the Meijer \(G\)-value itself may be algebraically or
exponentially smaller, depending on \(\arg z\) and on \((m,n)\)
\citep{Braaksma1964BarnesIntegrals}.  Since
\(\kappa_{\rm sum}\) is accumulated alongside the series at negligible cost, it
is an a posteriori accuracy certificate, complementing the truncation
certificate of Lemma~\ref{lem:logratio-tail-certificate}. In our experiments the
observed loss of correct digits tracks \(\log_{10}\kappa_{\rm sum}\) to within
about two digits (Section~\ref{subsec:summation-experiment}).

For the grouped series the cancellation takes a concrete form, shown here at
\(\varepsilon=0\).  Writing
\(P_n=A_nD_n\) with \(D_n=D_0+I_n\), where the increments \(I_n\) are finite
sums of reciprocals \(1/(a+k)\) from the digamma recurrence,
\[
  \sum_n A_nD_n=D_0\sum_nA_n+\sum_nA_nI_n,
\]
and off the convergent regime both parts on the right can be of the size of the
largest term while their sum is of the size of \(G\).  The rounding error of the
starting value \(D_0\) is then amplified by approximately
\(\kappa_{\rm sum}\), whereas an error in the starting prefactor \(A_0\) rescales
the whole series and is amplified only by the ratio of that series to the total.
We know of no rearrangement in working precision that avoids this, because \(D_0\) itself must then
be known to a relative accuracy of about \(u/\kappa_{\rm sum}\).  Asymptotic expansions at large
argument avoid the cancellation but carry a truncation error, so that between
the two there can be
a range of \(|z|\) in which neither reaches working precision.  Pure working-precision
summation therefore suffices exactly while \(\kappa_{\rm sum}\) is moderate.
Beyond that, either a different representation, such as contour integration, or
additional working precision is required.  Since the loss is about
\(\log_{10}\kappa_{\rm sum}\) digits, about \(\log_2\kappa_{\rm sum}\) additional bits
restore working precision, and double-double arithmetic, which roughly doubles the
precision of Float64, covers \(\kappa_{\rm sum}\) up to \(10^{14}\) at about five times
the Float64 cost (Section~\ref{subsec:summation-experiment}).  The implementation
therefore switches to double-double arithmetic only when \(\kappa_{\rm sum}>10^{2}\)
or the series is off its convergent regime (Algorithm~\ref{alg:dispatch}), and then
re-evaluates the start state, the remaining series, the recurrence and the
accumulation, in the grouped series as well as in the separated Slater expansion
(Appendix~\ref{app:doubled-precision}).

\subsection{Combined error bounds}

Let \(\widehat S_{L,N}(0;z)\) be the floating-point truncation of the exact Laurent
series \(S_L(0;z)\) after the term of index \(N\).  The terms of \(S_L(0;z)\) are
\(P_n(0;z)\) by Lemma~\ref{lem:logratio-limit}.  Then
\[
  |\widehat S_{L,N}(0;z)-S_L(0;z)|
  \le
  E_{\mathrm{tail},L}(N)
  +
  E_{\mathrm{fp},L}(N),
\]
where, once \(|P_{n+1}(0;z)/P_n(0;z)|\le\theta_N<1\) has been established for
all \(n\ge N\),
\[
  E_{\mathrm{tail},L}(N)
  \le
  \frac{|P_{N+1}(0;z)|}{1-\theta_N}.
\]
Under the term-accuracy assumptions and \texttt{Sum2} accumulation of
Lemma~\ref{lem:summation-conditioning}, the floating-point
term satisfies the schematic bound
\[
  E_{\mathrm{fp},L}(N)
  \lesssim
  u\sum_{n=0}^{N}K_L(n,z)|P_n(0;z)|
  +u|S_{L,N}|+\gamma_{N+1}^2\sum_{n=0}^{N}|P_n(0;z)|,
\]
where \(S_{L,N}\) is the exact partial sum.  As in that lemma, this assumes
\((N+1)u<1\), bounded relative term errors, and no overflow.

Similarly, for the floating-point truncation \(\widehat S_{J,N}(\varepsilon;z)\) of the
log-ratio jet series,
\[
  |\widehat S_{J,N}(\varepsilon;z)-S_J(\varepsilon;z)|
  \le
  E_{\mathrm{tail},J}(N,\varepsilon)
  +
  E_{\mathrm{fp},J}(N,\varepsilon),
\]
with, for every \(N\) satisfying \eqref{eq:tail-conditions},
\[
  E_{\mathrm{tail},J}(N,\varepsilon)
  \le
  \frac{|A_N|\vartheta_N h(\mu_N+c_N/(N+1))}{1-\Theta_N}
\]
by \eqref{eq:logratio-certified-tail}.  At
\(\varepsilon=0\), the same certificate applies to the equal exact-limit
log-ratio and Laurent paired series.  For a direct Laurent implementation,
the more elementary geometric estimate above remains valid whenever its ratio
hypothesis has been established for all subsequent terms.
The floating-point term is
\[
  E_{\mathrm{fp},J}(N,\varepsilon)
  \lesssim
  (1+u+\gamma_{N+1}^2)u\sum_{n=0}^{N}\mathcal S_{J,n}(\varepsilon)
  +u|S_{J,N}|+\gamma_{N+1}^2\sum_{n=0}^{N}|P_n(\varepsilon)|,
\]
where \(S_{J,N}\) is the exact partial sum, again assuming \((N+1)u<1\)
and no overflow.  The factor \(1+u+\gamma_{N+1}^2\) accounts for accumulation
of the absolute term errors, including at zero coefficients.
If the log-ratio jet is compared to the exact Laurent value at
\(\varepsilon=0\), Corollary~\ref{cor:finite-eps-rate} gives, with \(\rho_0\) as in
its proof, the additional modeling term
\[
  |S_J(\varepsilon;z)-S_L(0;z)|
  \le
  C(z)|\varepsilon|,
  \qquad |\varepsilon|\le\rho_0.
\]
Hence, for such \(\varepsilon\),
\[
  |\widehat S_{J,N}(\varepsilon;z)-S_L(0;z)|
  \le
  E_{\mathrm{tail},J}
  +
  E_{\mathrm{fp},J}
  +
  C(z)|\varepsilon|.
\]

At exact confluence, the log-ratio exact-limit evaluator has
\(\varepsilon=0\), so the modeling term vanishes.  Therefore the exact Laurent
kernel and the log-ratio exact-limit kernel compute the same limiting series,
with the same tail convergence rate, but with different local floating-point
condition numbers.

For a higher-order isolated cluster of multiplicity \(r\), the same decomposition
holds with the grouped series \(S_J\) and the Laurent series \(S_L\) of
Corollary~\ref{cor:higher-order-limit}, with three changes.  The tail term is bounded
by \(\sum_{n>N}E_n\) with the envelope of Lemma~\ref{lem:slater-tail-ratio}: it has the
same rate, but its constants are not explicit, and we do not give a computable
certificate like \eqref{eq:logratio-certified-tail} for \(r>2\).  The floating-point term uses the bound of
Remark~\ref{rem:higher-conditioning-fp} in place of \(\mathcal S_{J,n}\).  The modeling
term is \(O(\varepsilon)\) by Corollary~\ref{cor:higher-order-limit}.  The local
floating-point factor contains no explicit inverse-power spacing amplification, unlike
that of the separated form (Section~\ref{subsec:fp-cancellation}), as
Lemma~\ref{lem:higher-conditioning} and Remark~\ref{rem:higher-conditioning-fp} make
precise.

\begin{lemma}[Absence of explicit spacing amplification in the higher-order jet]
\label{lem:higher-conditioning}
Let \(s_0\), \(\delta_k\), \(f\) and \(\Lambda\) be as in
Section~\ref{subsec:higher-confluence}, let \(R\) be as in
Definition~\ref{def:admissible-parameters} for an admissible isolated cluster of
multiplicity \(r\), and let \(\rho=\max_k|\delta_k|\le R/4\).  Let
\[
  M_\Lambda=\max_{|s-s_0|\le R/2}|\Lambda(s)-\Lambda(s_0)|,
  \qquad
  M_f=\max_{|s-s_0|\le R/2}|f(s)|.
\]
Then, for \(1\le i\le j\le r\),
\begin{align*}
  \big|\bigl(\Lambda(Z(s_1,\ldots,s_r))-\Lambda(s_0)I\bigr)_{ij}\big|
  &\le \Bigl(\frac{4}{R}\Bigr)^{j-i}M_\Lambda,\\
  \big|\bigl(f(Z(s_1,\ldots,s_r))\bigr)_{ij}\big|
  &\le \Bigl(\frac{4}{R}\Bigr)^{j-i}M_f,
\end{align*}
where, at each residue index, \(M_\Lambda\) and \(M_f\) are bounded uniformly over the
parameters in the admissible set with \(\rho\le R/4\).  For any matrix \(E\)
and any induced norm,
\begin{multline*}
  \big\|\exp\bigl(\Lambda(Z(s_1,\ldots,s_r))+E\bigr)-\exp\Lambda(Z(s_1,\ldots,s_r))\big\|\\
  \le \bigl|e^{\Lambda(s_0)}\bigr|\,\|E\|\,
  e^{\|\Lambda(Z(s_1,\ldots,s_r))-\Lambda(s_0)I\|+\|E\|}.
\end{multline*}
\end{lemma}

\begin{proof}
For \(|s-s_0|\le R/2\) we have \(|s-s_k|\le R/2+\rho<R\), so \(\Lambda\) is analytic
there by Definition~\ref{def:admissible-parameters}(ii), and \(f\) is entire.  By
Opitz' formula, the \((i,j)\) entry of
\(\Lambda(Z(s_1,\ldots,s_r))-\Lambda(s_0)I\) with \(i\le j\) is the divided difference of \(\Lambda-\Lambda(s_0)\) over
\(s_i,\ldots,s_j\).  By the Hermite--Genocchi representation, it is an average of
\((\Lambda-\Lambda(s_0))^{(j-i)}/(j-i)!\) over the convex hull of those nodes
\citep{DeBoor2005DividedDifferences}.  The hull lies within distance
\(\rho\le R/4\) of \(s_0\), so the disc of radius \(R/4\) about each of its points lies
in \(|s-s_0|\le R/2\), and Cauchy's estimate gives the first bound.  The same
argument for \(f\) gives the second.

The difference \(\Lambda(s)-\Lambda(s_0)\) does not depend on the branch of the
logarithm of \(\Phi_{\rm reg}/f\).  By Definition~\ref{def:admissible-parameters}(ii),
it is continuous in \(s\), \(s_0\) and the parameters, and so is \(f\).  Hence, at each
residue index, \(M_\Lambda\) and \(M_f\) are bounded on the admissible set.

Since \(\Lambda(s_0)I\) commutes with every matrix,
\[
  \exp\bigl(\Lambda(Z(s_1,\ldots,s_r))+E\bigr)
  =
  e^{\Lambda(s_0)}\exp\bigl(\Lambda(Z(s_1,\ldots,s_r))-\Lambda(s_0)I+E\bigr),
\]
also for \(E=0\).  The last bound is then the standard perturbation estimate for the
matrix exponential \citep{Higham2008FunctionsOfMatrices}, applied to
\(\Lambda(Z(s_1,\ldots,s_r))-\Lambda(s_0)I\).
\end{proof}

In practical terms, the matrix whose exponential gives the jet has entries of
moderate size however close the nodes are.  An absolute error of order \(u\) in
computing this matrix therefore changes the grouped coefficient by
\(O(uM_f|e^{\Lambda(s_0)}|)\), with a constant that does not
depend on the node spacing.  The separated residue formula instead amplifies such
errors by up to \(\delta^{-(r-1)}\), where \(\delta\) is the cluster diameter
(Section~\ref{subsec:fp-cancellation}).  On an admissible set,
\(M_\Lambda=O(\log n)\) at residue index \(n\ge2\) by Stirling's series, so this
constant grows at most algebraically with \(n\).

\begin{remark}[Floating-point consequence]
\label{rem:higher-conditioning-fp}
Suppose that (a) the computed approximation of
\(\Lambda(Z(s_1,\ldots,s_r))-\Lambda(s_0)I\) has absolute error \(O(u(1+M_\Lambda))\) in norm; (b) the prefactor \(e^{\Lambda(s_0)}\) is evaluated
with relative error \(O(u)\), like \(A_n\) in assumption (A); (c) the matrix
exponential is evaluated by a forward-stable method; and (d) if \(f\ne1\),
\(f(Z(s_1,\ldots,s_r))\) is computed with absolute error \(O(uM_f)\).  Then, for fixed \(r\),
Lemma~\ref{lem:higher-conditioning} gives an absolute error
\(O\bigl(uK_r|e^{\Lambda(s_0)}|\bigr)\) in the computed entry
\(\bigl(\exp\Lambda(Z(s_1,\ldots,s_r))\bigr)_{1r}\).  Here \(K_r\) depends only on
\(r\), \(R\), \(M_\Lambda\) and the constants in (a)--(d), and in particular not on the
node spacing.  If \(f\ne1\), the grouped coefficient has absolute error
\(O\bigl(uK_rM_f|e^{\Lambda(s_0)}|\bigr)\).  A relative-error bound additionally
requires the exact grouped coefficient not to be small relative to
\(|e^{\Lambda(s_0)}|\), or to \(M_f|e^{\Lambda(s_0)}|\) when \(f\ne1\).  For the Taylor
jets of Section~\ref{subsec:higher-confluence}, the errors in (a) and (d) include the
truncation errors \(T(Z(s_1,\ldots,s_r))-\Lambda(Z(s_1,\ldots,s_r))\) and
\(T_f(Z(s_1,\ldots,s_r))-f(Z(s_1,\ldots,s_r))\).  By the truncation bounds of that
section with \(R'=R/2\), these are \(O(uM_\Lambda)\) and \(O(uM_f)\) if
\[
  d_{\mathrm{jet}}^{\,r-1}\Bigl(\frac{2\rho}{R}\Bigr)^{d_{\mathrm{jet}}-r+2}\le u .
\]
Such a degree \(d_{\mathrm{jet}}=O(\log(1/u))\) exists uniformly for \(\rho\le R/4\), and
at full confluence \(d_{\mathrm{jet}}=r-1\) suffices.
\end{remark}

By Lemma~\ref{lem:higher-conditioning} and Remark~\ref{rem:higher-conditioning-fp},
for fixed \(r\) the higher-order jet has an absolute error bound with no inverse power
of the node spacing, where the separated form has the inverse-separation
amplification of Section~\ref{subsec:fp-cancellation}.  The remaining error comes from
the multiplicity, the size of \(\Lambda\) near the cluster, the evaluation of the matrix exponential, and intrinsic cancellation in the grouped
coefficient.  In the companion implementation \texttt{MeijerG.jl} (v0.2.2,
Section~\ref{sec:experiments}), the higher-order route is validated and enabled for
\(r=3\) and \(r=4\) (Section~\ref{subsec:higher-order-tube-tests}).  Higher
multiplicities \(r>4\) are not enabled by default, because the constants are not claimed to be
uniform in \(r\) and no tolerance thresholds have been set for them.

\subsection{Main result}

The preceding lemmas combine into the following guarantee: the log-ratio jet
evaluates confluent and near-confluent poles without the spacing-dependent error
amplification of the separated Slater expansion.

\begin{theorem}[Log-ratio jet evaluation]
\label{thm:main}
Let \(\mathcal K\) be an admissible parameter set for an isolated active pole
pair with real or complex separation \(\varepsilon\), with \(z\) in a lower (\(p<q\)) or
upper (\(p>q\)) Slater region.  Let
\(S_J(\varepsilon;z)=\sum_{n\ge0}P_n(\varepsilon;z)\) be the grouped log-ratio jet
series, with \(P_n\) as in Definition~\ref{def:grouped-coeff}, and let \(S_L(0;z)\) be
the exact Laurent series of Corollary~\ref{cor:finite-eps-rate}.  Then, for parameters
in \(\mathcal K\):
\begin{enumerate}
  \item \emph{(Representation.)} The Meijer \(G\)-value equals \(S_J(\varepsilon;z)\)
    plus the remaining separated active series and, for \(L\ge1\), the finite head
    of unpaired simple residues of Section~\ref{sec:jets}, also at \(\varepsilon=0\).
  \item \emph{(Convergence and tail bound.)} There are constants \(C\) and \(M\),
    depending only on \(\mathcal K\), such that
    \begin{gather*}
      |P_n(\varepsilon;z)|\le C\,\frac{|z|^n}{(n!)^{q-p}}(n+1)^M
      \ \hbox{(lower)},\\
      |P_n(\varepsilon;z)|\le C\,\frac{|z|^{-n}}{(n!)^{p-q}}(n+1)^M
      \ \hbox{(upper)},
    \end{gather*}
    the rate of the separated Slater series, and \(S_J(\varepsilon;z)\) converges
    absolutely and uniformly on \(\mathcal K\).  The conditions
    \eqref{eq:tail-conditions} hold for all sufficiently large \(N\), and for every
    \(N\) satisfying them, \(\bigl|\sum_{n>N}P_n(\varepsilon;z)\bigr|\) is at most the
    right-hand side of \eqref{eq:logratio-certified-tail}.
  \item \emph{(Exact limit.)} \(S_J(0;z)=S_L(0;z)\), and
    \[
      S_J(\varepsilon;z)-S_L(0;z)=O(\varepsilon),\qquad \varepsilon\to0,
    \]
    uniformly on \(\mathcal K\).
  \item \emph{(Conditioning.)} Let \(u\) be the unit roundoff, and let
    \(\mathcal S_{J,n}\) and \(K_J\) be as in Section~\ref{subsec:fp-cancellation}.
    Under assumption (A) of that section, the computed coefficients satisfy
    \(|\widehat P_n-P_n|=O(u\,\mathcal S_{J,n})\), where, for each \(n\),
    \(\mathcal S_{J,n}\) is bounded uniformly for \(|\varepsilon|\le\rho_0\), with
    \(\rho_0\) as in Lemma~\ref{lem:slater-tail-ratio}.  For \(P_n\ne0\),
    \(|\widehat P_n-P_n|/|P_n|=O\!\left(u\,K_J(n,z,\varepsilon)\right)\).
\end{enumerate}
For an admissible set of an isolated cluster of multiplicity \(r>2\), the same
holds with the grouped clusters \(C_{r,n}\) of Definition~\ref{def:higher-cluster-dd}
in place of \(P_n\), with these changes:
\begin{itemize}
  \item in clause 1, the finite head consists of clusters of lower multiplicity when
    the members are shifted by integers, and coincident nodes take the place of
    \(\varepsilon=0\);
  \item clause 2 holds without the tail bound \eqref{eq:logratio-certified-tail};
  \item clause 3 holds under the hypotheses and with the uniformity of
    Corollary~\ref{cor:higher-order-limit}, with \(S_J\) and \(S_L\) as defined there;
  \item in place of clause 4, under assumptions (a)--(d) of
    Remark~\ref{rem:higher-conditioning-fp} and for \(\rho\le R/4\), the computed
    \(C_{r,n}\) has absolute error \(O\bigl(uK_rM_f|e^{\Lambda(s_0)}|\bigr)\), where
    \(K_r\) does not depend on the node spacing.
\end{itemize}
\end{theorem}

\begin{proof}
Clause 1 follows for \(\varepsilon\ne0\) from \eqref{eq:pn-x-y},
\eqref{eq:pn-x-y-upper} and the Slater expansions \eqref{eq:lower-slater-form} and
\eqref{eq:upper-slater-form}.  At \(\varepsilon=0\) it follows by continuity: the
integral over a fixed loop contour is continuous in \(\varepsilon\) by the uniform
decay of the integrand along the loop, and so are the grouped series by clause 3,
the remaining separated series, and the unpaired head, whose gamma factors stay away
from their poles.  Clause 2 is Lemmas~\ref{lem:slater-tail-ratio}
and~\ref{lem:logratio-tail-certificate}, with uniform convergence by the Weierstrass
M-test.  Clause 3 is Lemma~\ref{lem:logratio-limit}, summed termwise, together with
Corollary~\ref{cor:finite-eps-rate}.  For clause 4, the bound
\(|\widehat P_n-P_n|=O(u\,\mathcal S_{J,n})\) is derived in
Section~\ref{subsec:fp-cancellation} under assumption (A).  For \(|\varepsilon|\le\rho_0\),
the scales \(S_i\), and hence \(\mathcal S_{D,n}\), are bounded by (A); \(A_n\) and
\(e^{\varepsilon D_n}=Y_n/X_n\) are bounded because \(A_n\), \(X_n\) and \(Y_n\) are
analytic and \(X_n\) is non-vanishing for \(|\varepsilon|<\varepsilon_0\)
(Lemma~\ref{lem:logratio-limit}), and \(\rho_0<\varepsilon_0\); and \(|P_n|\le E_n\) by
Lemma~\ref{lem:slater-tail-ratio}.  Hence \(\mathcal S_{J,n}\) is bounded.  The cluster
case follows in the same way from Lemmas~\ref{lem:higher-logratio-dd},
\ref{lem:slater-tail-ratio} and~\ref{lem:higher-conditioning},
Corollary~\ref{cor:higher-order-limit} and Remark~\ref{rem:higher-conditioning-fp}.
At coincident nodes, each cluster term, including the lower-order clusters of the
finite head, is continuous in the nodes by \eqref{eq:cluster-contour} on a fixed
circle, and the uniform envelope makes the grouped series continuous.
\end{proof}

In plain terms, in exact arithmetic the log-ratio jet has the same value as the
separated Slater expansion for \(\varepsilon\ne0\) and agrees with the exact Laurent
formula at \(\varepsilon=0\).  Under the accuracy model (A), the floating-point error
of each grouped coefficient stays bounded as the separation shrinks, whereas the
error of the separated expansion can grow like \(u/|\varepsilon|\).  For a cluster of
multiplicity \(r\), the corresponding amplification by \(\delta^{-(r-1)}\) of the
separated form is likewise absent.

\section{Cost and role in a polyalgorithm}
\label{sec:algorithm}

In this section we compare the cost of the log-ratio jet with that of the Slater
series it replaces and state its role in the polyalgorithm implemented in
\texttt{MeijerG.jl} (Algorithm~\ref{alg:dispatch}), which we refer to as the default
dispatch.

\begin{remark}[Cost relative to Slater]
\label{rem:cost}
The grouped series has the tail rate of the two Slater series it replaces
(Lemma~\ref{lem:slater-tail-ratio}) and therefore needs the same number of terms.
Advancing either by one term costs a number of arithmetic operations
proportional to \(p+q\), the number of gamma factors in \eqref{eq:phi}: a
Slater term ratio is a rational function with \(p+q\) linear factors, and the
prefactor \(A_n\) of the grouped coefficient advances in the same way.  In
addition, the jet needs \(p+q\) evaluations of \(\log1p\) per term, one for each
increment of \(D_n\) as in \eqref{eq:divided-diff}, and one evaluation of
\(\exprel\).  At \(\varepsilon=0\) these increments reduce to reciprocals and no
such evaluations remain.  At the start of the series, the gamma products of the
two Slater prefactors are replaced by one gamma product and the difference
quotients of \eqref{eq:Dn-lower}, and the implementation recomputes both at
regular intervals to limit rounding drift.  For a cluster of multiplicity \(r\),
the \(r\) Slater series cost a number of operations proportional to \(r(p+q)\)
per term, and the higher-order jet costs
\(O\bigl((p+q)\,d_{\mathrm{jet}}+d_{\mathrm{jet}}r^2+r^3\bigr)\): a
degree-\(d_{\mathrm{jet}}\) Taylor update for each gamma factor, the evaluation
of the jet polynomial at the bidiagonal node matrix, and a small dense matrix
exponential for the divided difference.  At the cost stated here, raw Slater
catastrophically loses accuracy near confluence.  Keeping its accuracy by raising the working
precision would require about \(\log_2|\varepsilon|^{-1}\) additional bits for a
pair (Section~\ref{subsec:fp-cancellation}).
\end{remark}

\begin{algorithm}
\caption{Default dispatch of \texttt{MeijerG.jl}}
\label{alg:dispatch}
\begin{algorithmic}[1]
\Require parameters \(a,b,m,n\) and argument \(z\)
\If{a special-function reduction applies}
  \State \Return the reduction
\ElsIf{one active pair, or one active cluster with \(r=3\) or \(r=4\), is exactly or nearly confluent}
  \State \(S\gets\) log-ratio jet series
\ElsIf{no confluence is detected}
  \State \(S\gets\) raw Slater series
\Else
  \State \Return the fallback contour integral
\EndIf
\If{\(S\) is off its convergent regime or has \(\kappa_{\rm sum}>10^{2}\)}
  \State recompute \(S\) and its \(\kappa_{\rm sum}\) in double-double arithmetic (Appendix~\ref{app:doubled-precision})
  \If{\(\kappa_{\rm sum}>10^{14}\)}
    \State \Return the fallback contour integral
  \EndIf
\EndIf
\State \Return \(S\)
\end{algorithmic}
\end{algorithm}

\section{Numerical experiments}
\label{sec:experiments}

All experiments were run with \texttt{MeijerG.jl} v0.2.2~\citep{MeijerGJL} on a
MacBook Pro (Apple M3 Pro, 18\,GB RAM), in Float64 unless stated otherwise.
They span active-cluster multiplicities \(r=2,3,4\), integer pole shifts
\(L\ge0\), and the lower (\(p<q\)) and upper (\(p>q\)) regimes.  The main
figures compare raw separated-pole Slater, the log-ratio jet, the
exact-confluence Laurent limit, contour integration, and mpmath's
branch-selected series.  We are
not aware of another Meijer \(G\) package aimed primarily at fast Float64
evaluation.  Mathematica, Maple, and Arb have different design goals (symbolic
transformation, broad coverage, certified high precision), so we compare against
the reproducible raw Slater and mpmath baselines.  A Float32
repeat of the double-confluence tube is reported in
Appendix~\ref{app:float32}.

Accuracy is measured against a branch-matched \(100\)-digit mpmath reference,
with \(\texttt{series}=1\) in the lower and \(\texttt{series}=2\) in the upper
region.  The mpmath method under comparison runs at \(15\) digits for Float64
input.  Julia was started with \texttt{--threads=auto} (11 worker threads),
with BLAS using its default thread selection (5 threads).  Benchmark cases
were run sequentially.  Wall times are the median of five
\texttt{BenchmarkTools.jl}~\citep{ChenRevels2016BenchmarkTools,BenchmarkToolsJL}
samples after a warm-up call, so compilation is excluded.

The tube experiments of this section lie inside the convergent regime of their
branch, where \(\kappa_{\rm sum}\) stays of order one.  They are therefore pure
Float64 evaluations, and the doubled-precision re-evaluation of
Section~\ref{subsec:summation-conditioning} plays no role in them.  It is
tested in Section~\ref{subsec:summation-experiment}.
Appendix~\ref{app:doubled-precision} describes the double-double arithmetic and
repeats the higher-order tube experiments off the convergent regime, where it
is used.

\subsection{Summation conditioning and doubled precision}
\label{subsec:summation-experiment}

\begin{figure*}[t]
\centering
\includegraphics[width=0.96\textwidth]{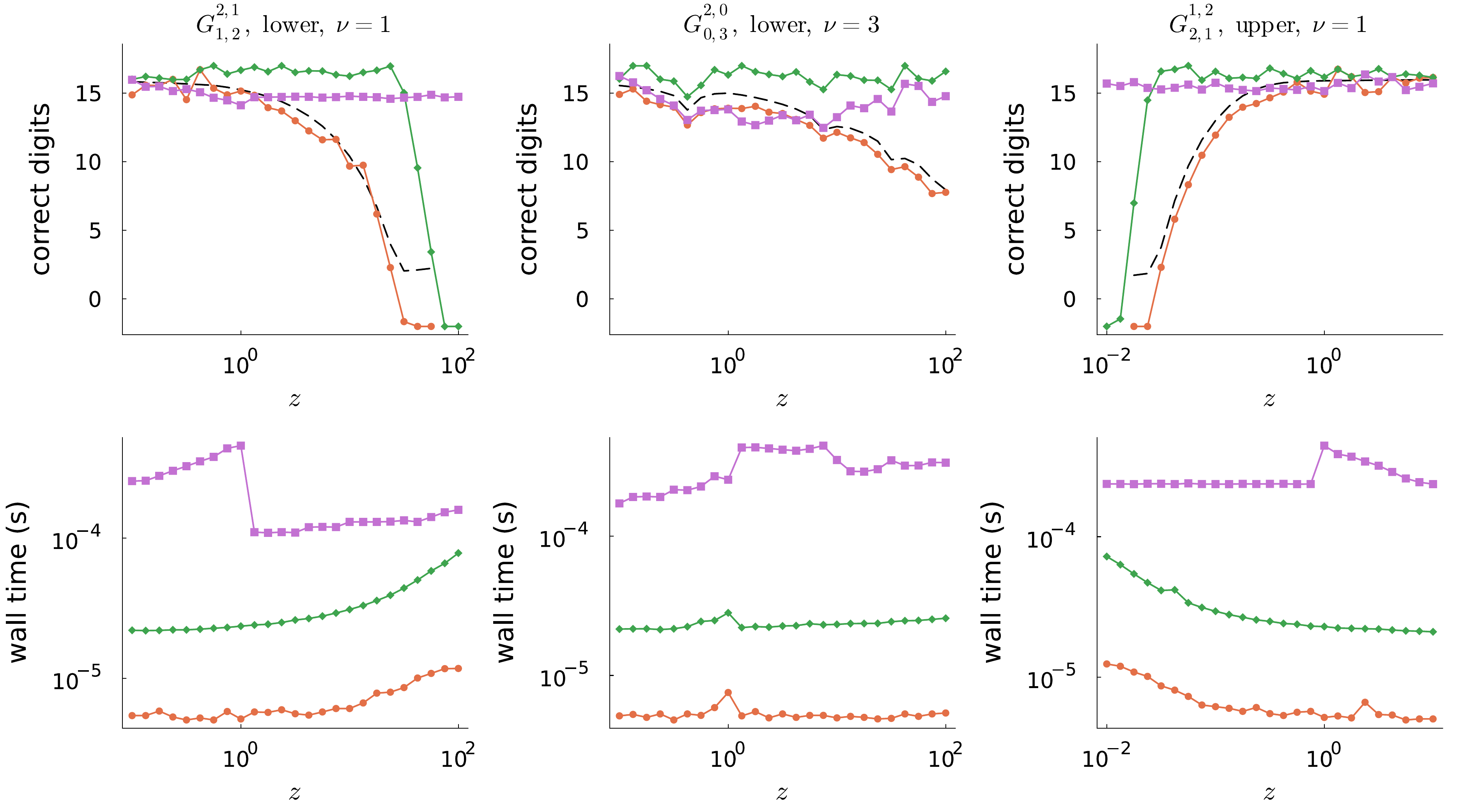}
\par\smallskip
\includegraphics[width=0.90\textwidth]{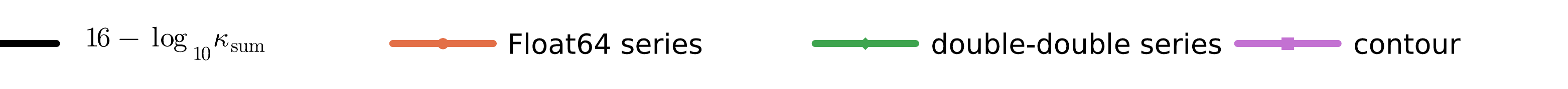}
\caption{Summation conditioning for the three exact-confluent families of
Section~\ref{subsec:summation-experiment}.  Top: correct digits against
branch-matched \(100\)-digit mpmath for the Float64 grouped series, its
double-double re-evaluation, and contour integration, with the estimate
\(16-\log_{10}\kappa_{\rm sum}\) (dashed).  Bottom: wall times of the same
evaluations.  The three series are timed as kernels, without the dispatch
overhead.}
\label{fig:summation-conditioning}
\end{figure*}

Figure~\ref{fig:summation-conditioning} isolates the summation effect of
Section~\ref{subsec:summation-conditioning} on three exact-confluent families
with real parameters and integer shift \(L=1\), chosen so that the cancellation
grows quickly off the convergent regime:
\[
G^{2,1}_{1,2}\!\left(z\,\middle|\begin{matrix}0.3\\0.2,\ 1.2\end{matrix}\right),
\qquad
G^{2,0}_{0,3}\!\left(z\,\middle|\begin{matrix}-\\0.2,\ 1.2,\ 0.7\end{matrix}\right),
\qquad
G^{1,2}_{2,1}\!\left(z\,\middle|\begin{matrix}0.2,\ 1.2\\0.3\end{matrix}\right).
\]
The first two use the lower expansion (\(\nu=1\) and \(\nu=3\)) with \(z\) up to
\(10^{2}\), the third the upper expansion (\(\nu=1\)) with \(z\) down to
\(10^{-2}\).

The figure supports the two thresholds of Algorithm~\ref{alg:dispatch}.
The Float64 series follows the estimate \(16-\log_{10}\kappa_{\rm sum}\) to
within two digits, so \(\kappa_{\rm sum}\) is a reliable measure of the digits
lost, and Float64 retains at least \(13\) correct digits while
\(\kappa_{\rm sum}\le10^{2}\).  The double-double re-evaluation (Appendix~\ref{app:doubled-precision}) retains at least
\(14\) correct digits while \(\kappa_{\rm sum}\le10^{14}\), at roughly five
times the cost of the Float64 series.  Beyond that point it also fails, and
contour integration remains, at a median cost of roughly \(4\) to \(13\) times
that of the double-double series.

\subsection{Complex confluence directions}
\label{subsec:complex-epsilon-experiment}

The analysis allows a complex separation \(\varepsilon\).  We test this with
displacements with
\(|\varepsilon|\in\{10^{-2},10^{-4},10^{-6},10^{-8},10^{-10}\}\) and
\(\arg\varepsilon\in\{0,\pi/4,\ldots,7\pi/4\}\), in three generic complex families per
regime (Appendix~\ref{app:tube-families}), giving 240 parameter
points.

\begin{figure*}[t]
\centering
\includegraphics[width=0.96\textwidth]{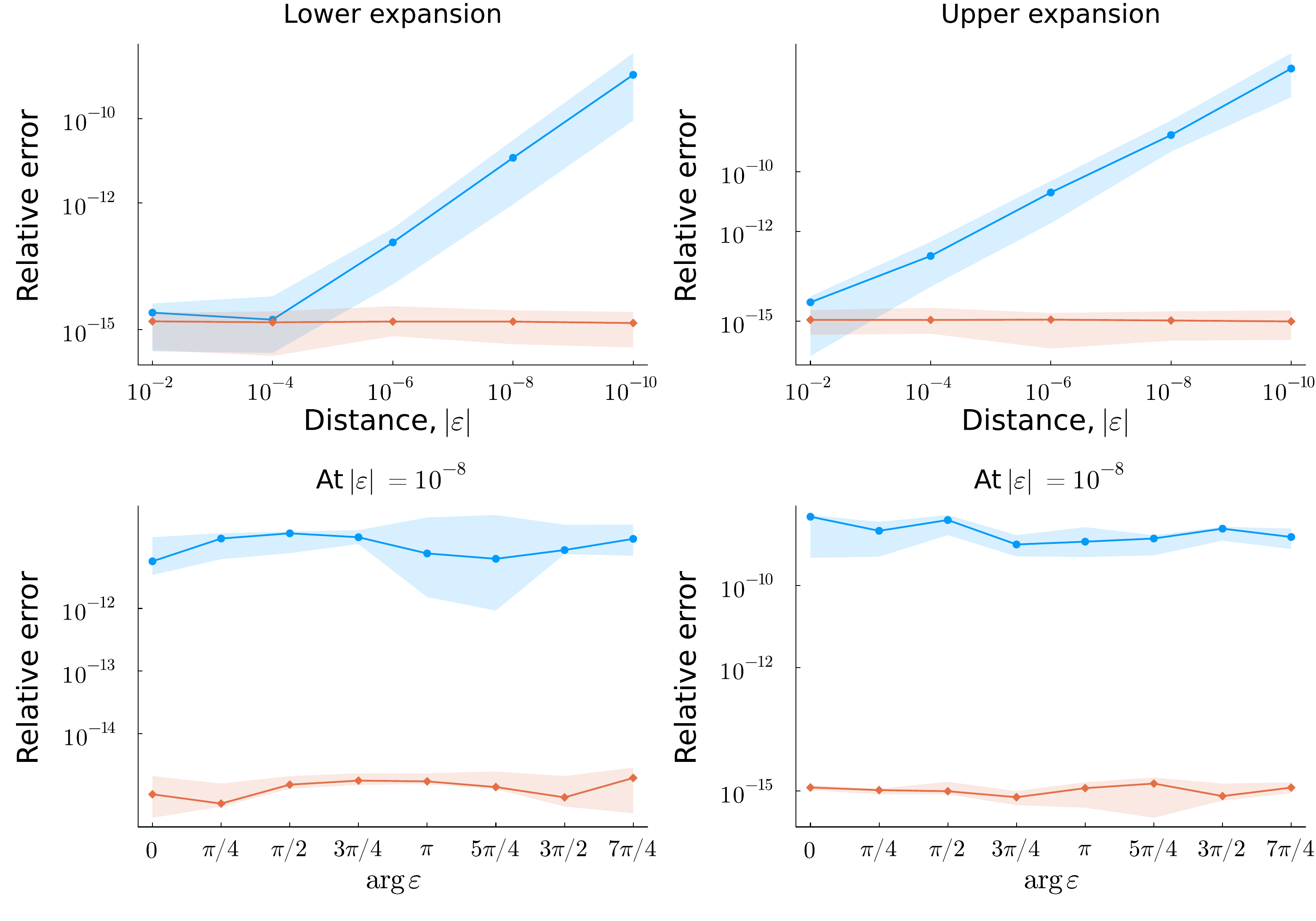}
\par\smallskip
\includegraphics[width=0.90\textwidth]{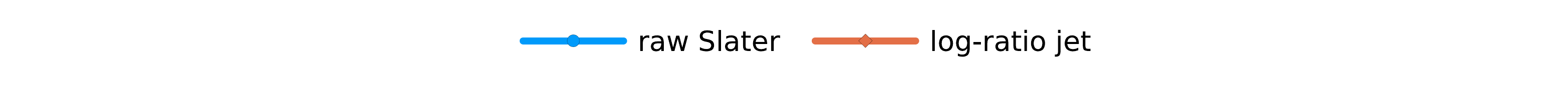}
\caption{Float64 accuracy for complex confluence displacements in three generic
families per branch.  Top: relative error against \(|\varepsilon|\), with the
median line and full range across the three families and eight rays.  Bottom:
dependence on \(\arg\varepsilon\) at \(|\varepsilon|=10^{-8}\), with the median
and full range across the three families.  Raw Slater eventually loses accuracy
as the confluence distance shrinks along every tested direction, whereas the log-ratio
jet remains near machine precision.  References use branch-matched mpmath at
100 digits.}
\label{fig:complex-epsilon-rays}
\end{figure*}

Figure~\ref{fig:complex-epsilon-rays} shows that the direction of approach does
not matter.  The jet error stays at the Float64 level, at most
\(3.6\times10^{-15}\), with no systematic dependence on \(\arg\varepsilon\),
while raw Slater loses accuracy along every ray as \(|\varepsilon|\) decreases.

The experiment measures the accuracy of the summed value.  The cancellation
within individual grouped terms that can occur for purely imaginary
\(\varepsilon\) (Remark~\ref{rem:complex-tail-envelope}) appears only at very
large indices and is not tested here.

\subsection{Coefficient-level cancellation}

\begin{figure}[t]
\centering
\includegraphics[width=0.82\linewidth]{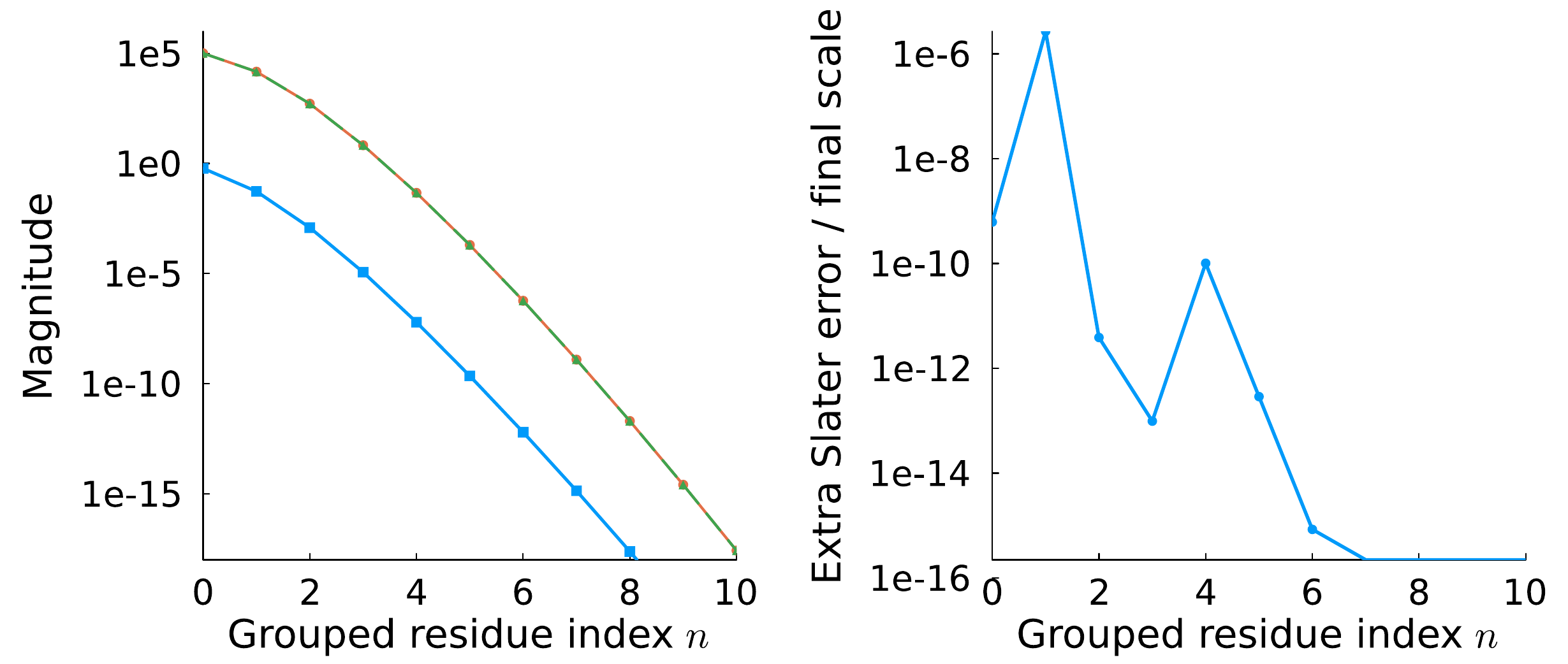}
\par\smallskip
\includegraphics[width=0.82\linewidth]{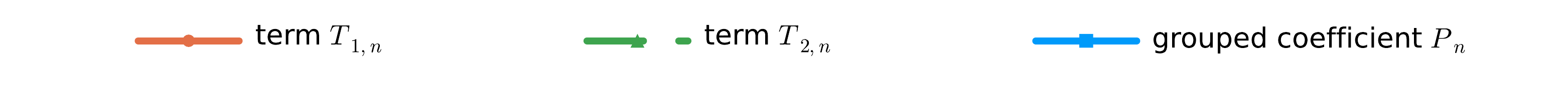}
\caption{Coefficient-level cancellation for the near-confluent \(G^{3,2}_{3,5}\) pair of the text (\(b_2=b_1+\varepsilon\), \(\varepsilon=10^{-6}\)).  Left: the two paired terms are large and nearly cancel, while the grouped coefficient is small.  Right: the per-term excess Float64 error of the separated pair relative to the log-ratio grouped coefficient, normalized by the grouped-series scale.}
\label{fig:coefficient-cancellation}
\end{figure}

The reason for treating confluence specially is visible before any function
value is formed.  Figure~\ref{fig:coefficient-cancellation} plots the paired terms of one
lower residue series at \(|\varepsilon|=10^{-6}\) for the generic example
\begingroup\small
\[
G^{3,2}_{3,5}\!\left(
10^{-1}e^{-0.09\mathrm{i}}\;\middle|\;
\begin{matrix}
0.20+0.25\mathrm{i},\;0.78-0.15\mathrm{i},\;1.31+0.19\mathrm{i}\\
0.52+0.14\mathrm{i},\;0.52+0.14\mathrm{i}+\varepsilon,\;-0.23+0.28\mathrm{i},\;1.05-0.21\mathrm{i},\;1.67+0.16\mathrm{i}
\end{matrix}
\right).
\]
\endgroup
The two separated coefficients are large and nearly opposite (left panel).
Here \(\kappa\sim|\varepsilon|^{-1}\) in the sense of \eqref{eq:slater-kappa},
and the separated pair loses up to about ten decimal digits before
summation.  The grouped coefficient does not incur this loss (right panel),
which accounts for the deterioration of raw Slater in the function-level tests
below.

\subsection{Performance and error tests}
\label{subsec:performance-tests}

We now test the log-ratio jet at function level, on forty deterministic generic
near-confluent families in each regime at integer shift \(L=0\)
(Appendix~\ref{app:tube-families}).  The families are chosen to avoid
special-case reductions, which would bypass the residue problem under study.
All methods are evaluated across the full distance grid, independently of the
default dispatch.

\begin{figure*}[t]
\centering
\begin{tabular}{@{}cc@{}}
\includegraphics[width=0.47\textwidth]{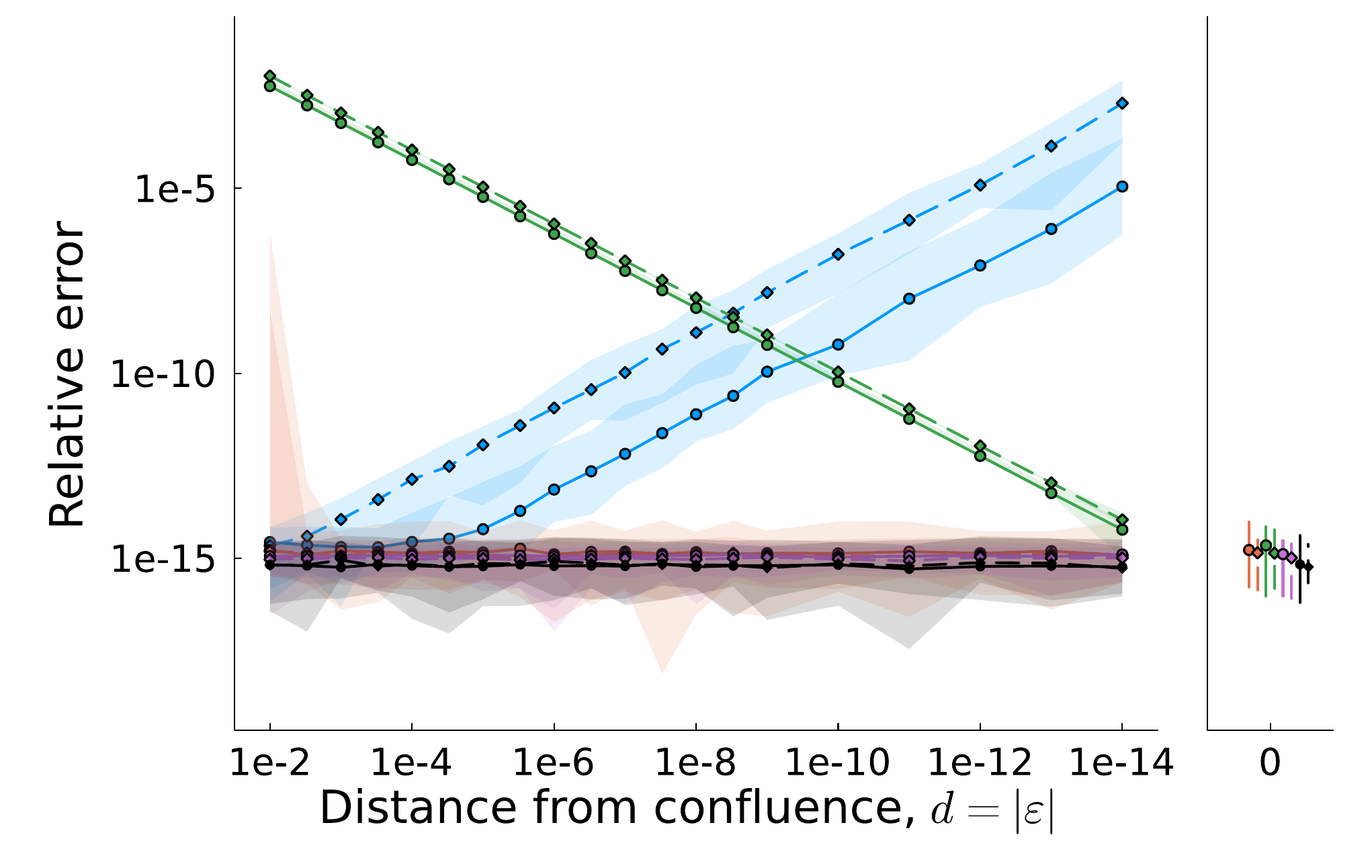} &
\includegraphics[width=0.47\textwidth]{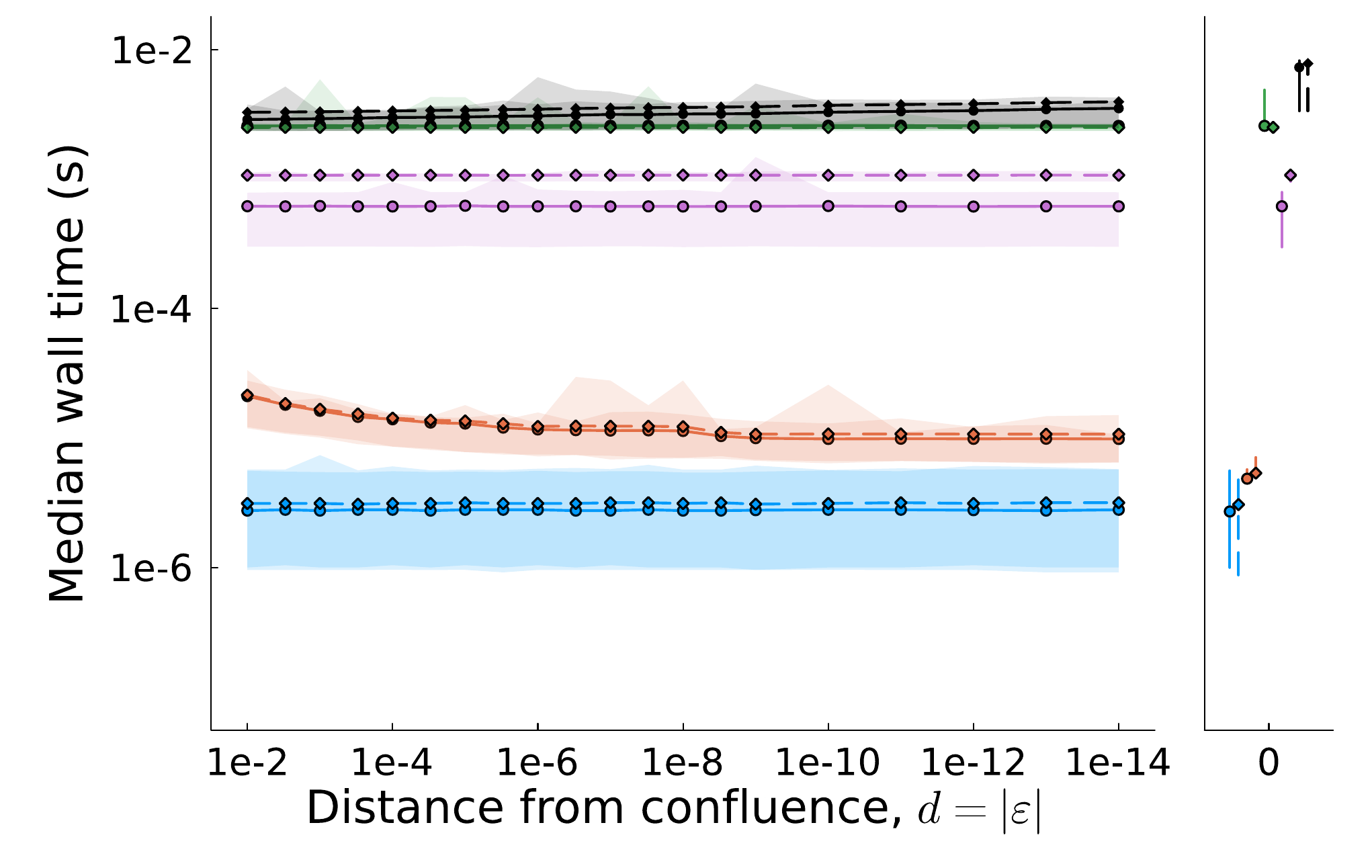}
\end{tabular}
\par\smallskip
\includegraphics[width=0.90\textwidth]{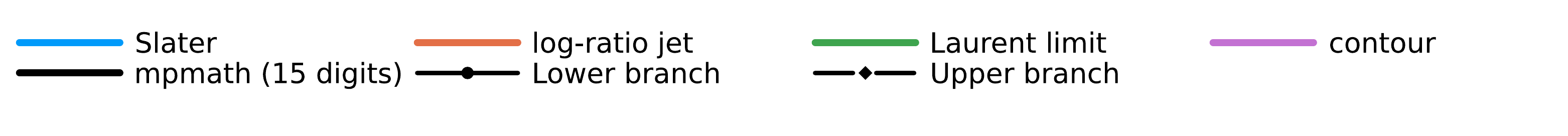}
\caption{Float64 tube plots at integer shift \(L=0\) for forty generic near-confluent families, \(G^{3,2}_{3,5}\) (lower) and \(G^{2,3}_{5,3}\) (upper).  Left: relative error against \(100\)-digit mpmath.  Right: median wall time.  The horizontal axis is the active-pole separation \(d=|\varepsilon|\), decreasing toward exact confluence, and the narrow panel labelled \(0\) reports \(\varepsilon=0\).  Shaded tubes give the minimum-to-maximum range over the forty families and solid lines the median.  Marker shape and line style distinguish the lower and upper branches.}
\label{fig:tube-float64}
\end{figure*}

Figure~\ref{fig:tube-float64} shows the main result.  Raw Slater loses accuracy
in proportion to \(1/|\varepsilon|\), as predicted in
Section~\ref{subsec:fp-cancellation}, while the log-ratio jet stays at the
Float64 level throughout, at a cost comparable to raw Slater.  The
Laurent curve is the value at the exact-confluent limit, so away from
\(\varepsilon=0\) it shows the modeling error of replacing the near-confluent
value by that limit.  At exact confluence the jet limit is at least as accurate
as the Laurent evaluator at comparable or lower wall time, here and in
Figures~\ref{fig:tube-higher-r-L0}, \ref{fig:tube-higher-r-L3},
and~\ref{fig:tube-float32}.  The default dispatch therefore evaluates exact
confluence by the jet limit.

\begin{figure}[t]
\centering
\includegraphics[width=0.82\linewidth]{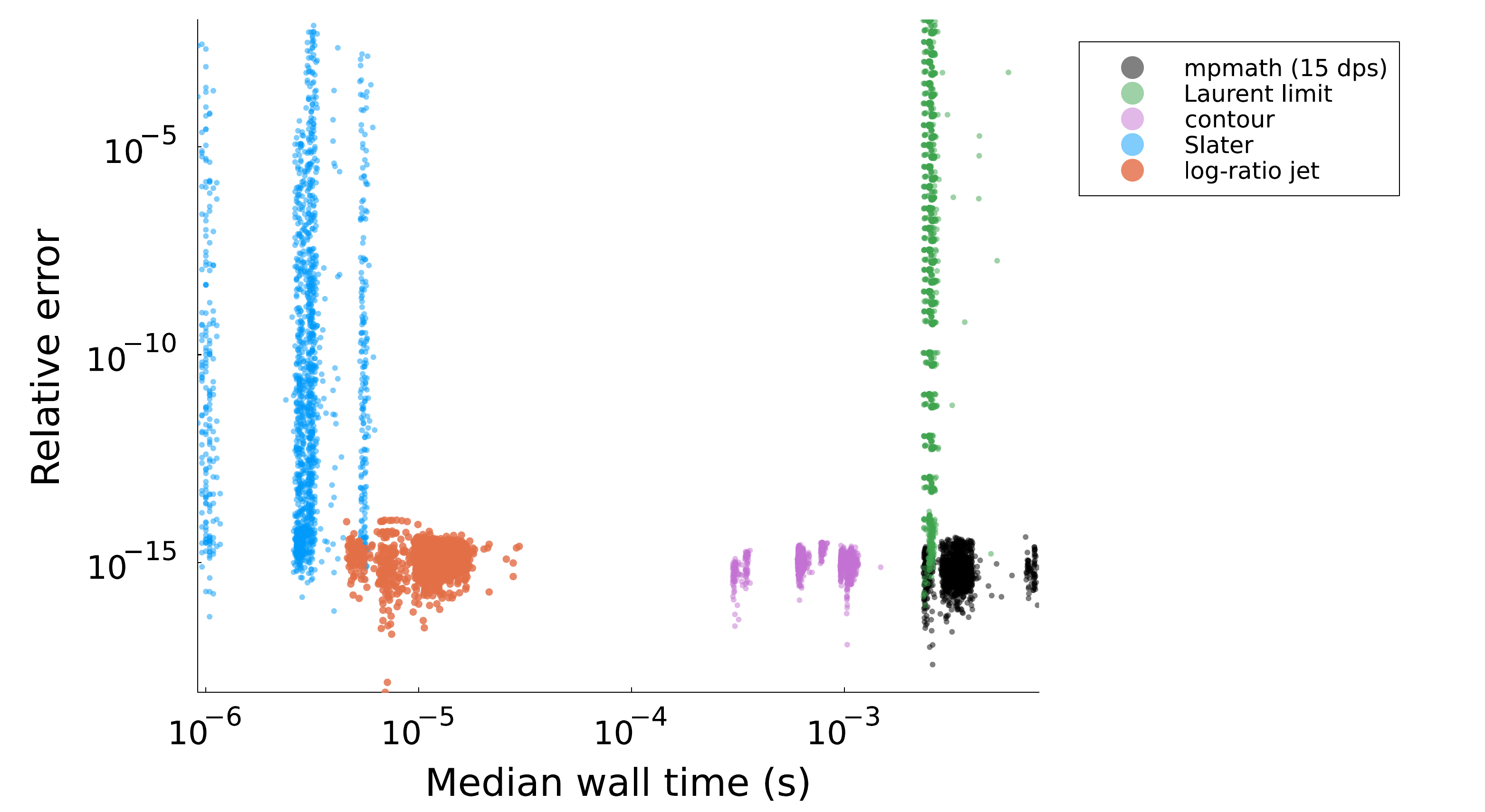}
\caption{Float64 time/error Pareto scatter over the lower and upper tube
batches.  Each point is one successful method evaluation at one confluence
distance and one parameter family.  The log-ratio jet is shown where the
default dispatch uses it, \(|\varepsilon|\le1.1\times10^{-3}\) including exact
confluence.  Lower-left is better.}
\label{fig:pareto-scatter}
\end{figure}

Figure~\ref{fig:pareto-scatter} summarizes the same data as a time/error
tradeoff: the jet combines a cost comparable to raw Slater with the accuracy of the
mpmath reference.  Contour integration reaches the Float64 level on both
branches, at about a fifth (lower) and a third (upper) of the mpmath cost.  Its
median cost is about \(50\) (lower) and \(90\) (upper) times that of the
log-ratio jet.

\subsection{Robustness to integer pole shift}
\label{subsec:integer-shift}

The log-ratio construction is defined for every integer shift \(L\ge0\), but a
larger \(L\) lengthens the Pochhammer and gamma-ratio products and the
recurrences, so \(L\) is a floating-point stress parameter even when the grouped
coefficient stays well conditioned.  We test it in two ways, with the families
and methods of the \(L=0\) tests of Section~\ref{subsec:performance-tests}.

\begin{figure*}[t]
\centering
\begin{tabular}{@{}cc@{}}
\includegraphics[width=0.47\textwidth]{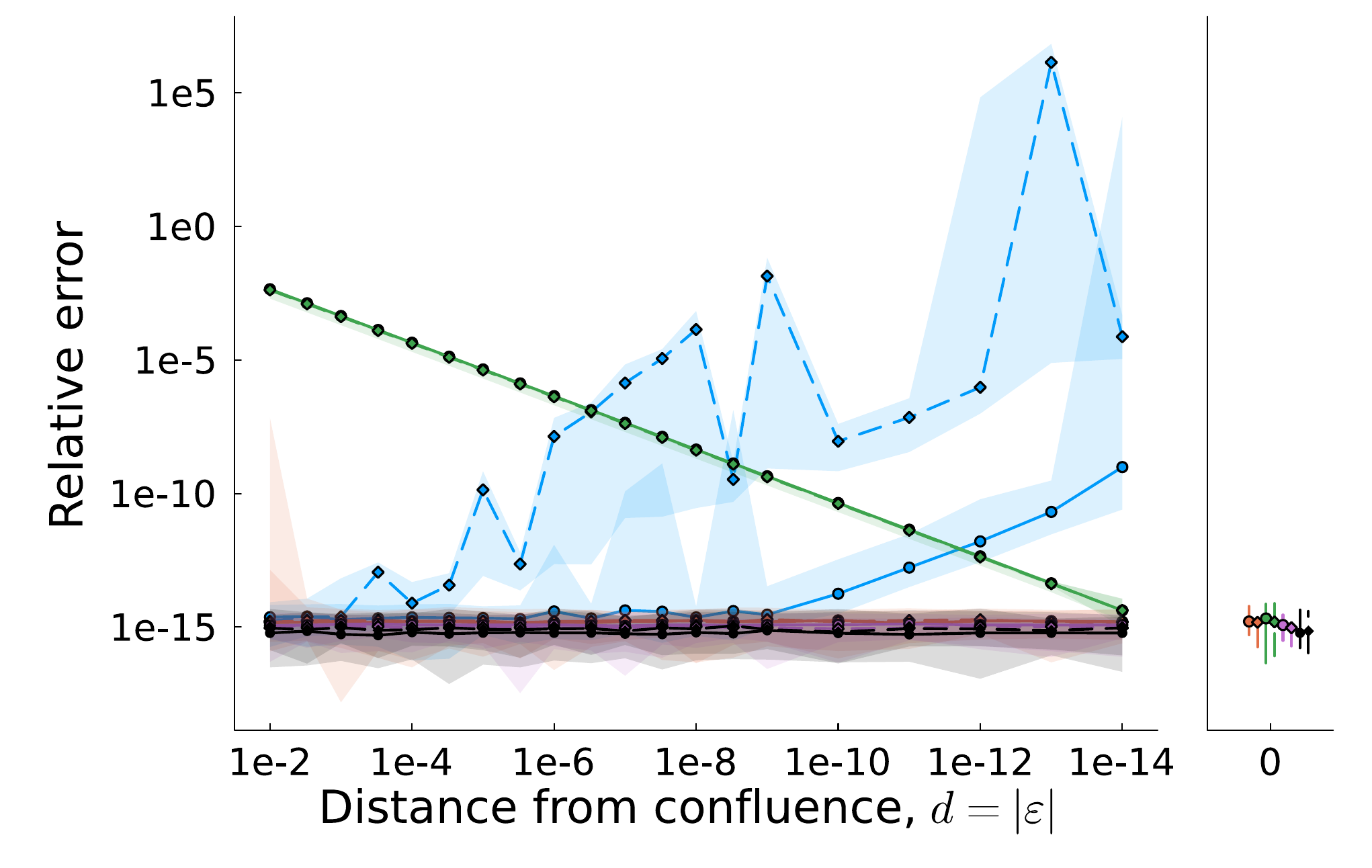} &
\includegraphics[width=0.47\textwidth]{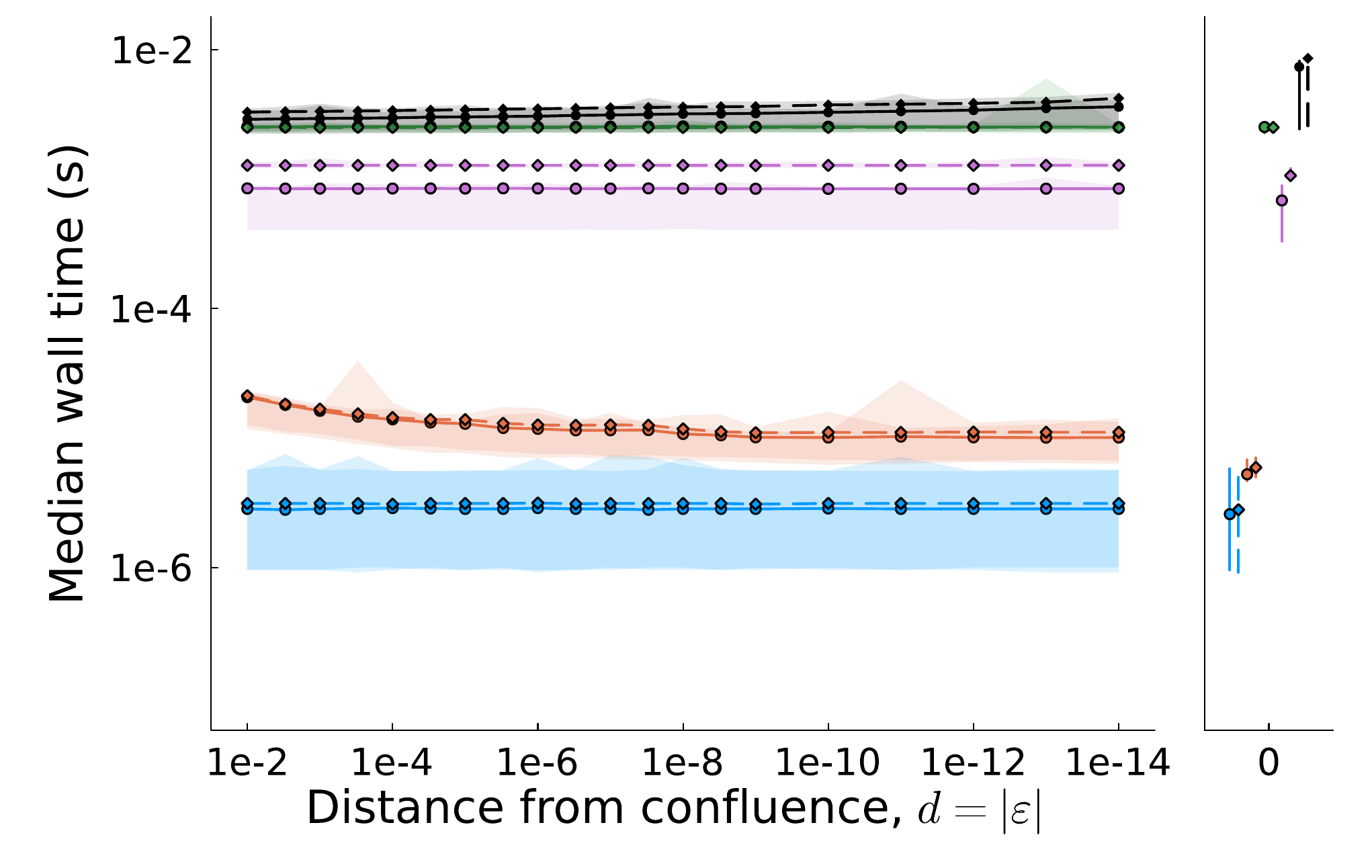}
\end{tabular}
\par\smallskip
\includegraphics[width=0.90\textwidth]{tube_combined_legend_float64.pdf}
\caption{Float64 tube plots at integer shift \(L=1\), same families, axes, methods, and encoding as Figure~\ref{fig:tube-float64}, with \(d=|\varepsilon|\) the residual separation beyond the shift.}
\label{fig:tube-float64-L1}
\end{figure*}

\begin{figure*}[t]
\centering
\begin{tabular}{@{}cc@{}}
\includegraphics[width=0.47\textwidth]{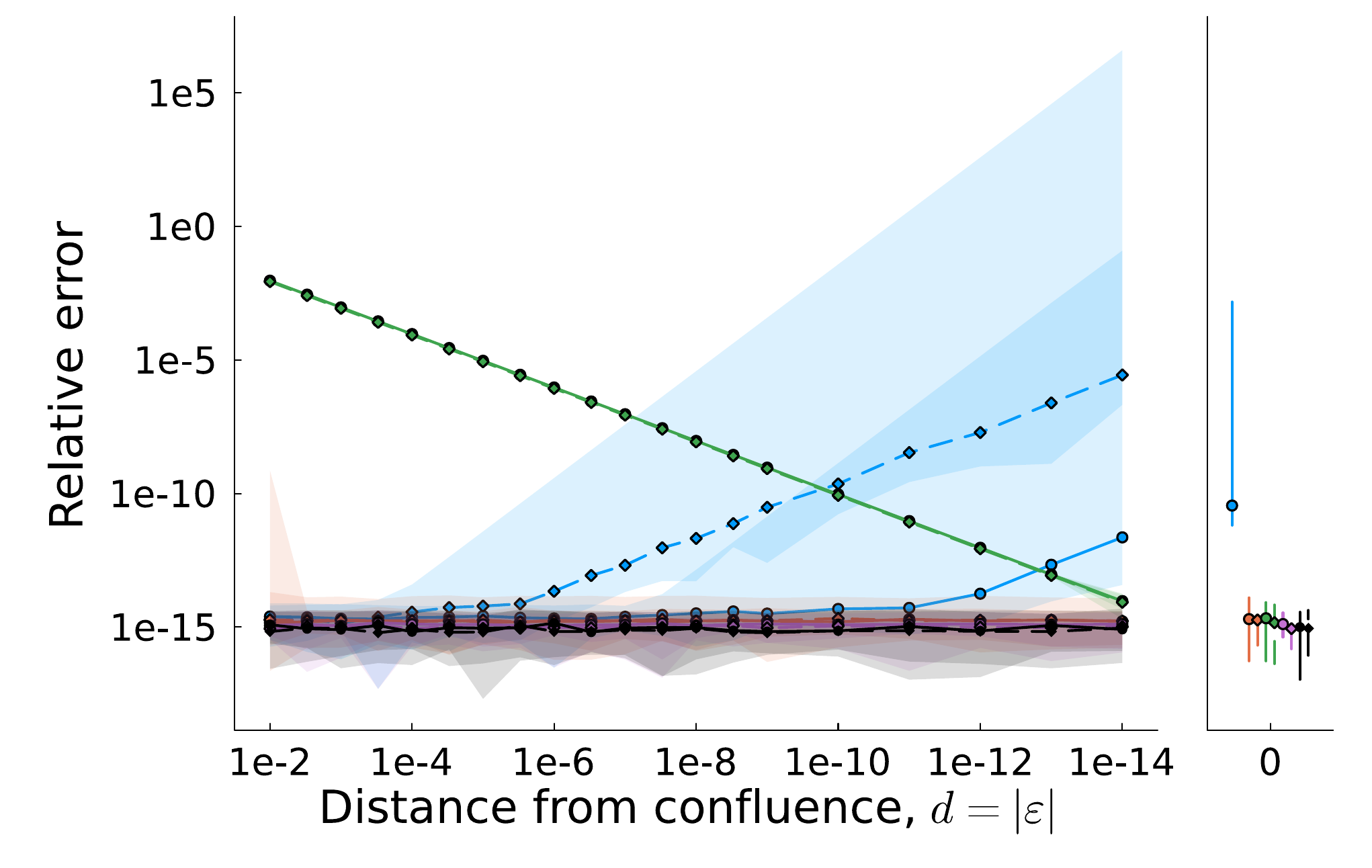} &
\includegraphics[width=0.47\textwidth]{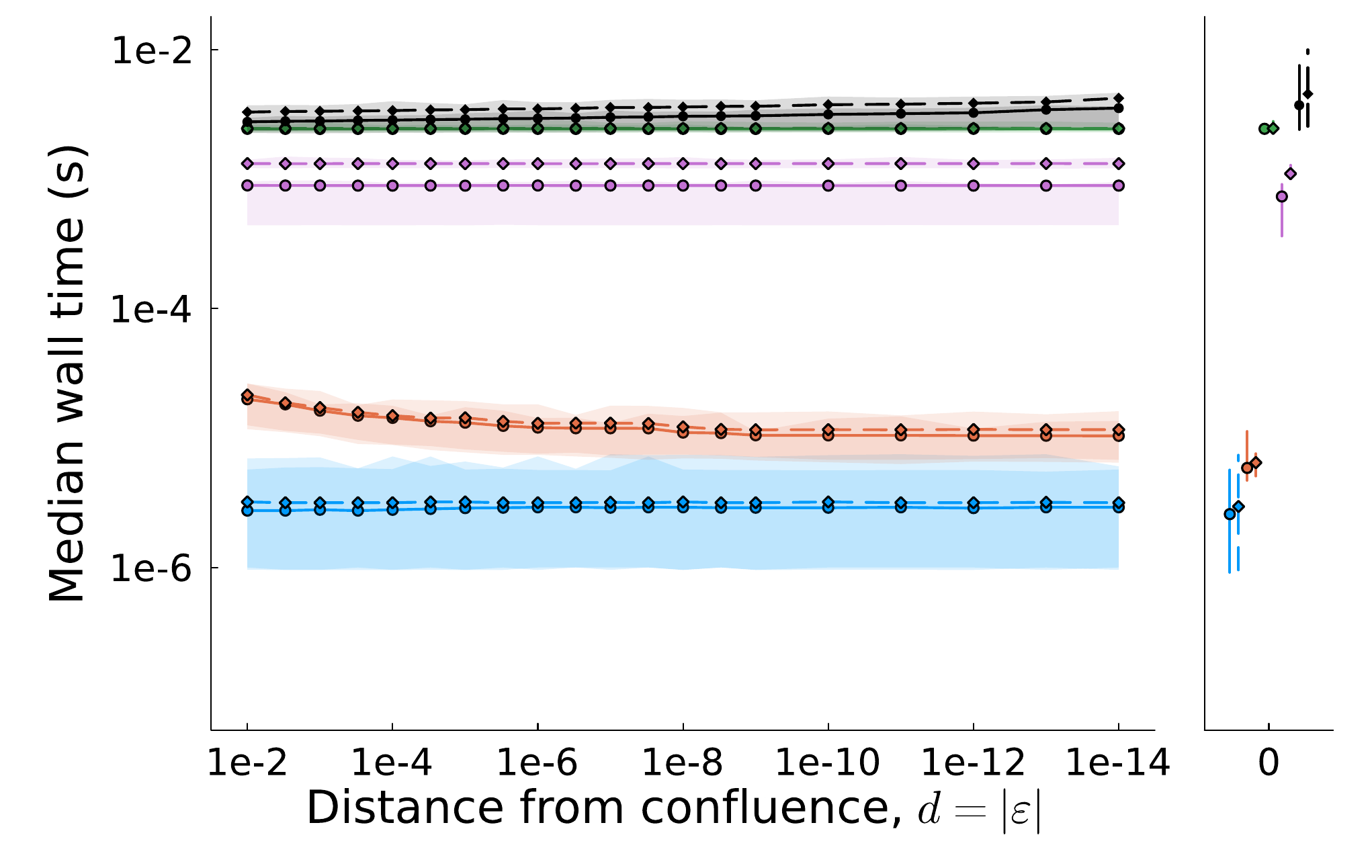}
\end{tabular}
\par\smallskip
\includegraphics[width=0.90\textwidth]{tube_combined_legend_float64.pdf}
\caption{Float64 tube plots at integer shift \(L=2\), same families, axes, methods, and encoding as Figure~\ref{fig:tube-float64}.}
\label{fig:tube-float64-L2}
\end{figure*}

First, Figures~\ref{fig:tube-float64-L1} and~\ref{fig:tube-float64-L2} repeat
the distance sweep at \(L=1\) and \(L=2\).  The jet reproduces its \(L=0\)
behaviour, staying at the Float64 level where raw Slater loses digits.

\begin{figure*}[t]
\centering
\includegraphics[width=0.96\textwidth]{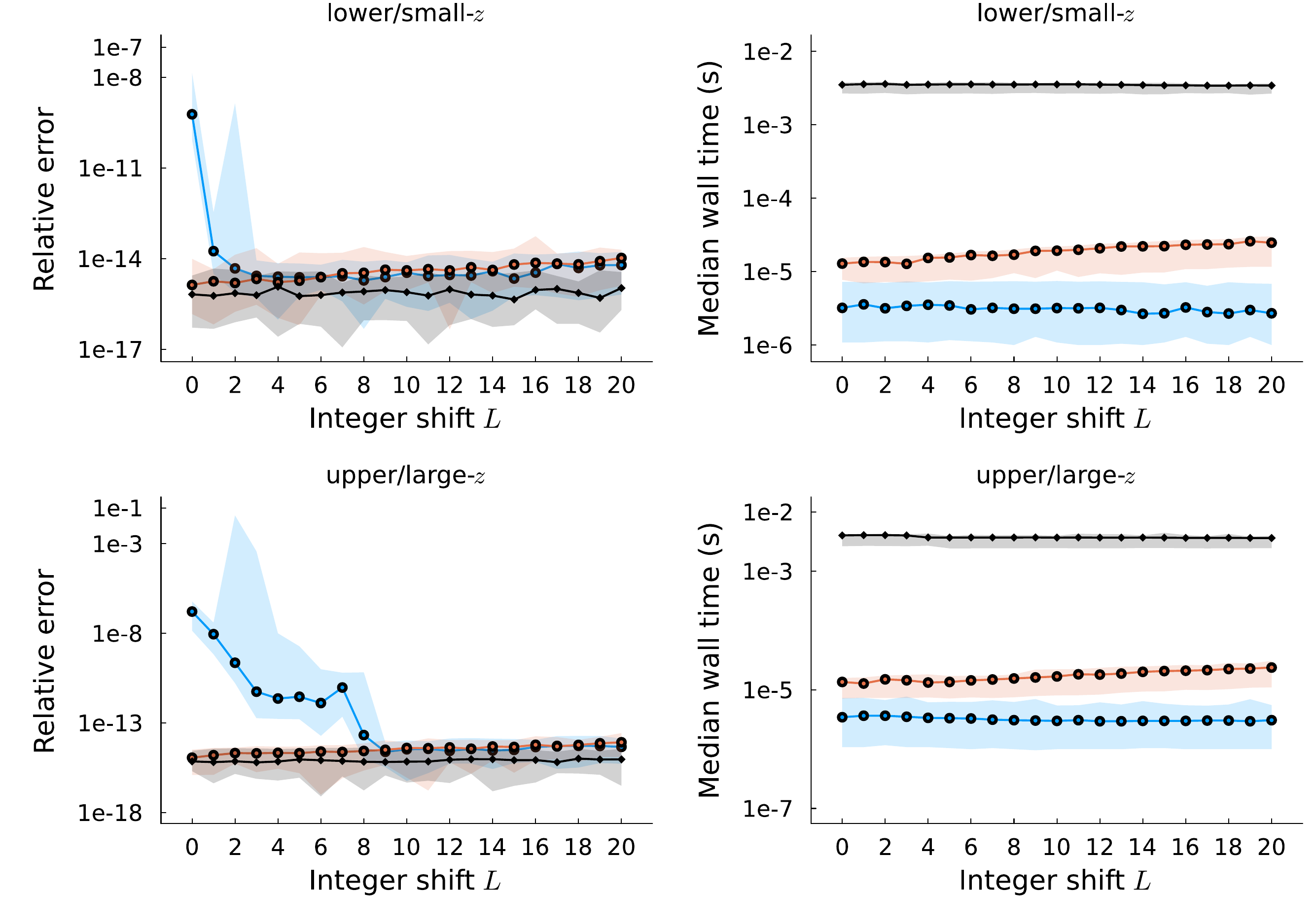}
\par\smallskip
\includegraphics[width=0.90\textwidth]{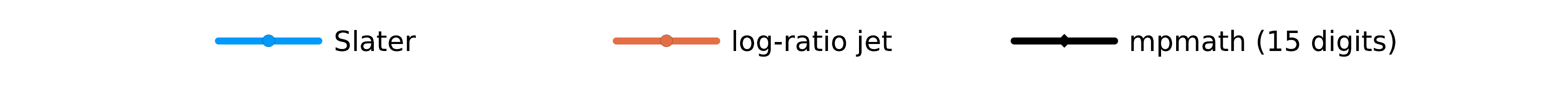}
\caption{Float64 integer-shift tube plots at fixed residual \(|\varepsilon|=10^{-10}\) over integer shift \(L=0,\ldots,20\), using the same families as the distance sweeps.  Rows show the lower and upper regimes, columns the relative error against \(100\)-digit mpmath and median wall time.  Methods shown: raw Slater, the log-ratio jet, and mpmath at \(15\) dps.}
\label{fig:tube-shift-float64}
\end{figure*}

\begin{figure*}[t]
\centering
\includegraphics[width=0.96\textwidth]{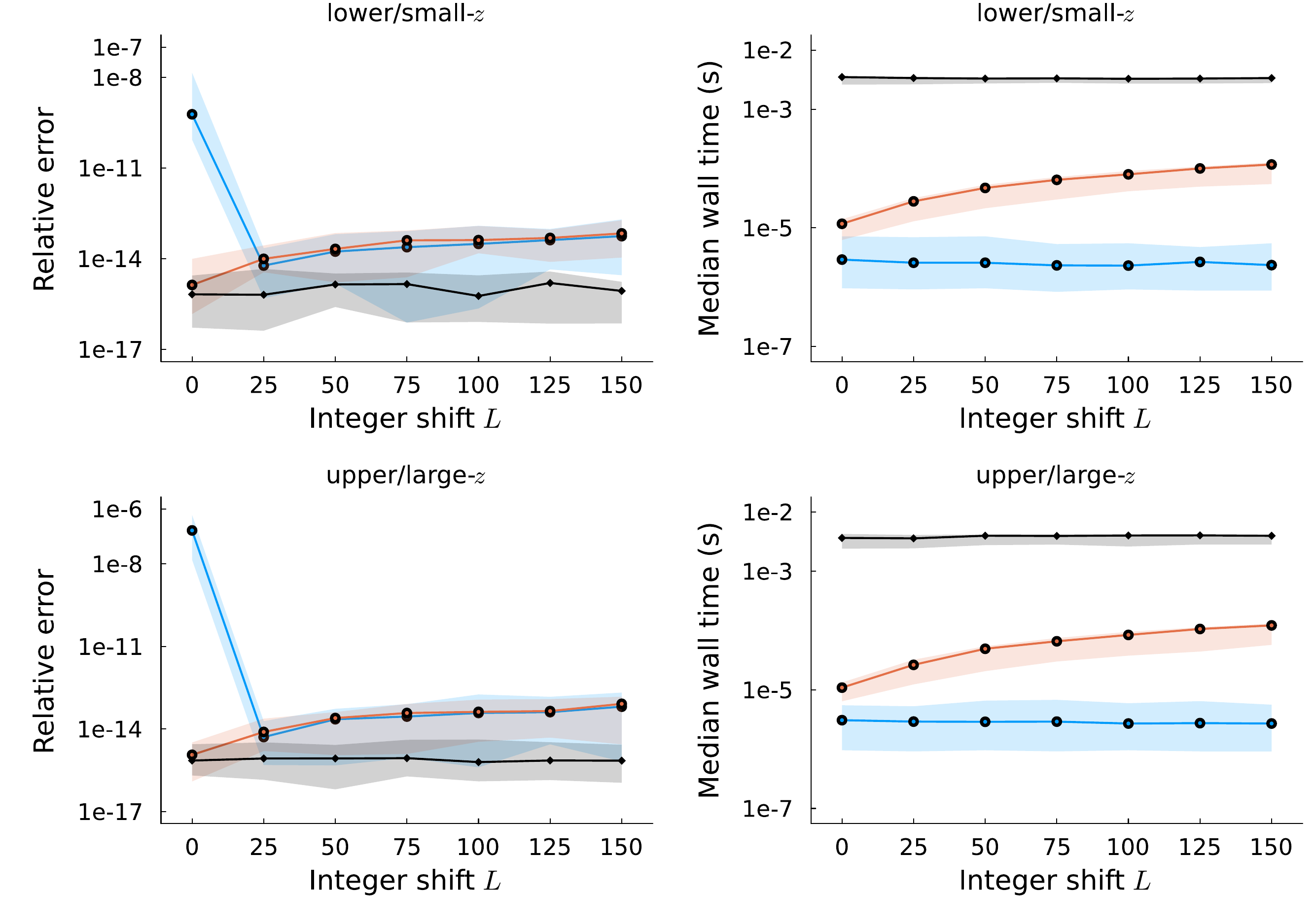}
\par\smallskip
\includegraphics[width=0.90\textwidth]{tube_shift_legend.pdf}
\caption{Large-\(L\) Float64 stress sweep: the families of Figure~\ref{fig:tube-shift-float64} with \(|\varepsilon|=10^{-10}\) fixed and \(L\in\{0,25,50,75,100,125,150\}\), probing the practical floating-point boundary at very large shifts.}
\label{fig:tube-shift-largeL-float64}
\end{figure*}

Second, Figure~\ref{fig:tube-shift-float64} fixes \(|\varepsilon|=10^{-10}\) and
sweeps \(L=0,\ldots,20\).  The jet stays within a few \(10^{-14}\) of the
reference across the sweep, and its wall time rises mildly with the length of
the shifted products.  Raw Slater is worst at small shifts, where the two nearly cancelling
series are comparable, and recovers as \(L\) grows.
Figure~\ref{fig:tube-shift-largeL-float64} extends the sweep to \(L=150\).
There the jet error grows slowly to about \(10^{-13}\) and coincides with that
of raw Slater, so the limit at very large shifts is the length of the products,
which both methods share, and no longer confluence cancellation.

\subsection{Higher-order active-cluster tests}
\label{subsec:higher-order-tube-tests}

The previous tests concern pairs.  We repeat the tube protocol for isolated
active clusters of multiplicity \(r=3\) and \(r=4\) (families in
Appendix~\ref{app:higher-tube-families}), comparing raw Slater, the higher-order
Laurent residue, the higher-order log-ratio jet, and mpmath.

\begin{figure*}[t]
\centering
\begin{tabular}{@{}c@{\quad}cc@{}}
\figrowlabel{\(r=3\)} &
\raisebox{-0.5\height}{\includegraphics[width=0.43\textwidth]{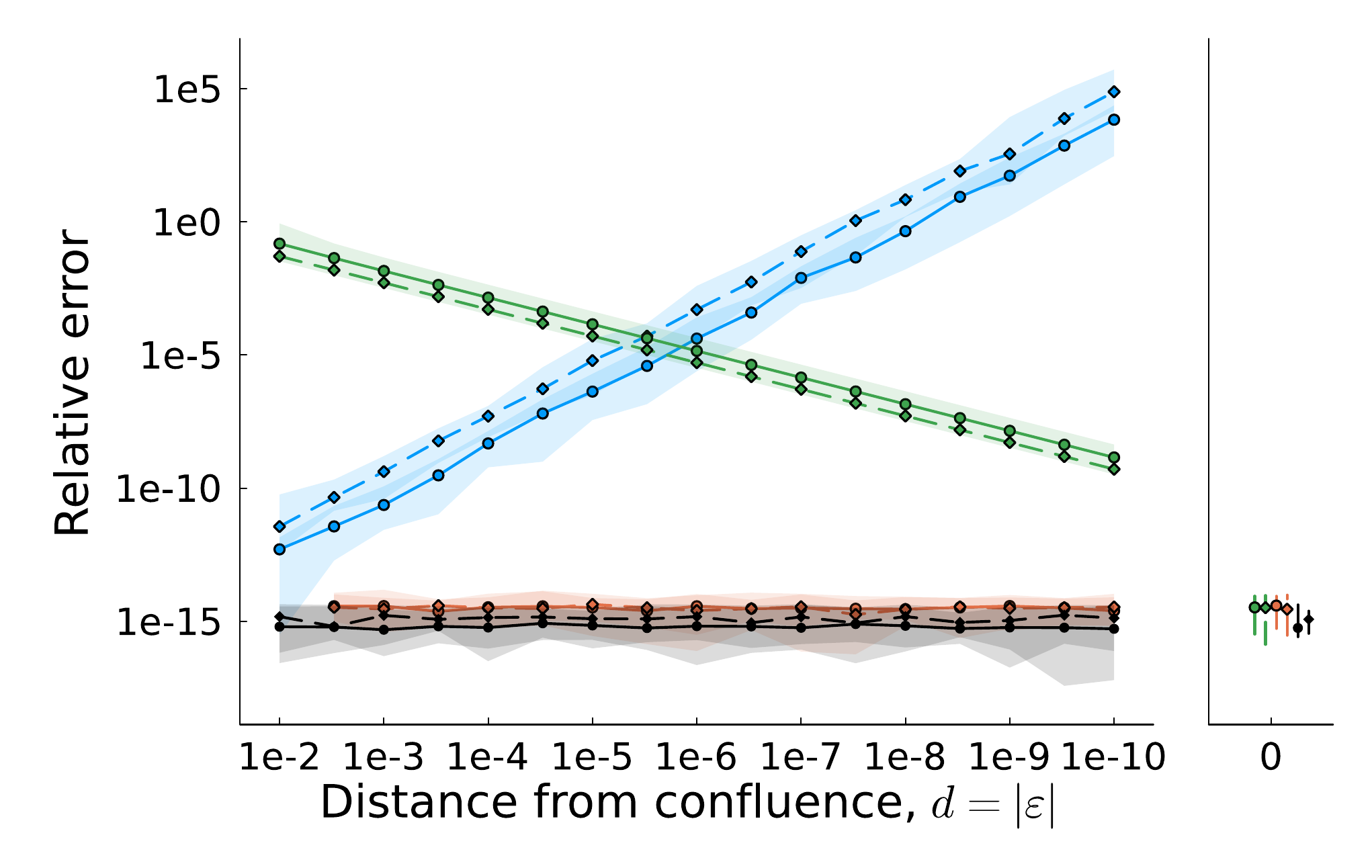}} &
\raisebox{-0.5\height}{\includegraphics[width=0.43\textwidth]{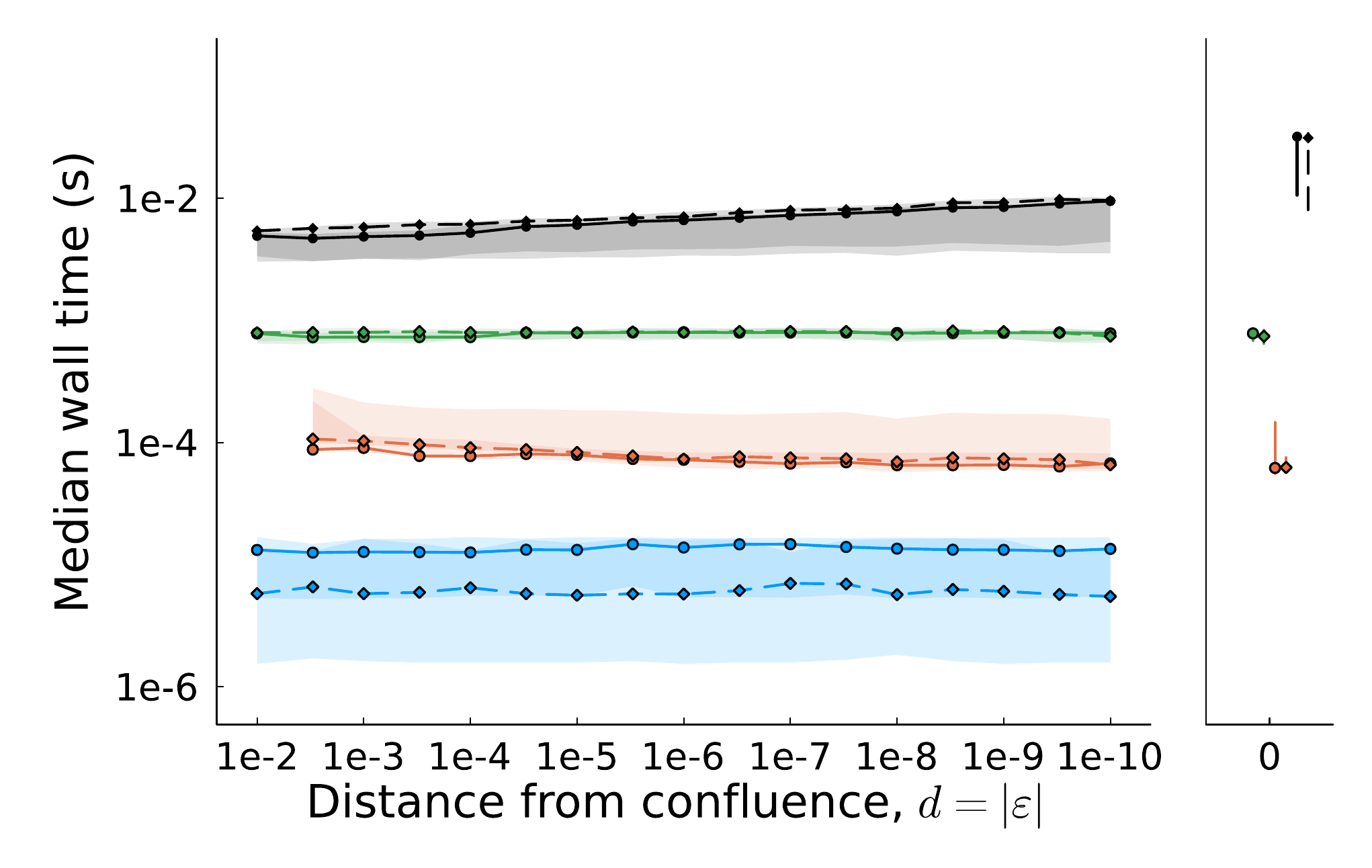}}\\[0.5em]
\figrowlabel{\(r=4\)} &
\raisebox{-0.5\height}{\includegraphics[width=0.43\textwidth]{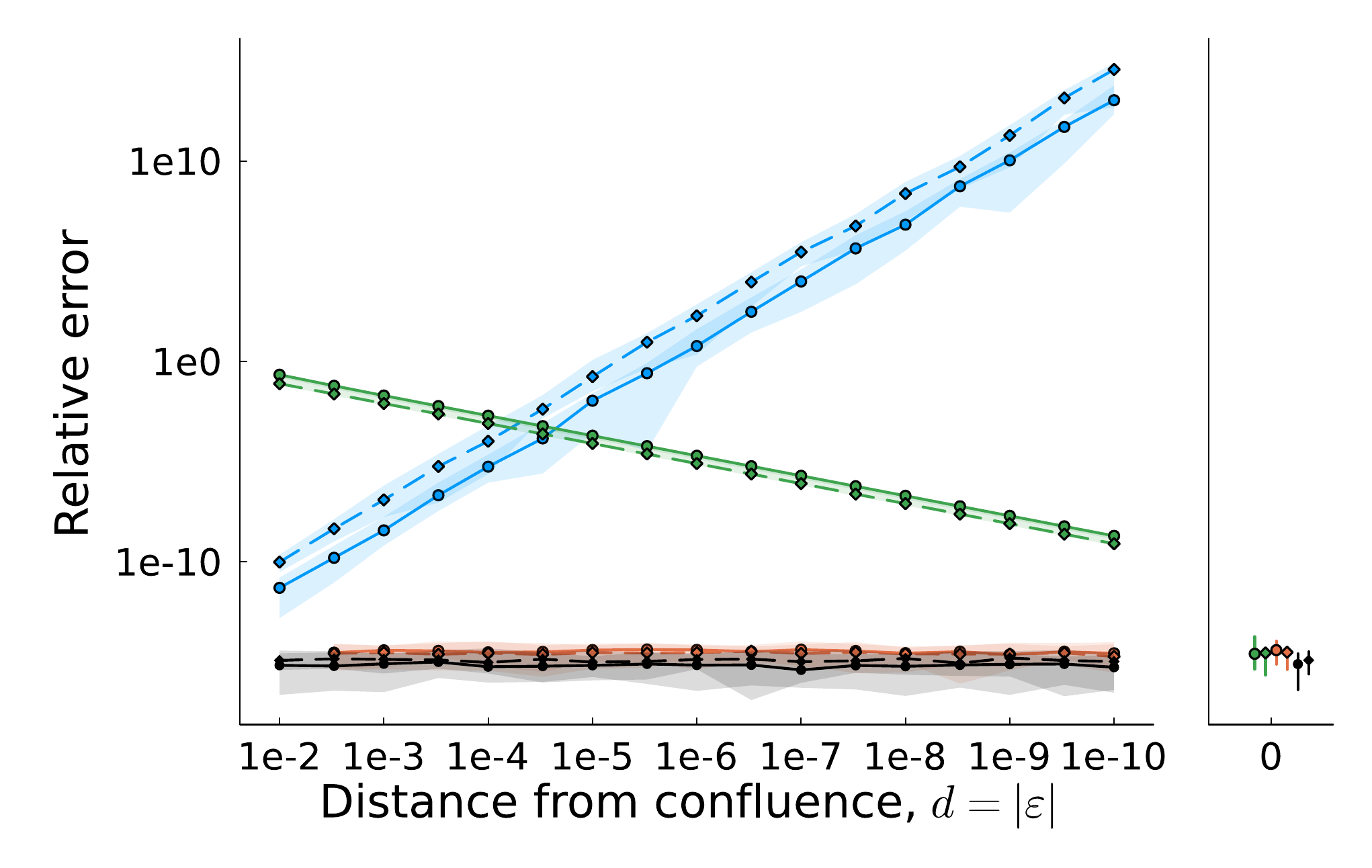}} &
\raisebox{-0.5\height}{\includegraphics[width=0.43\textwidth]{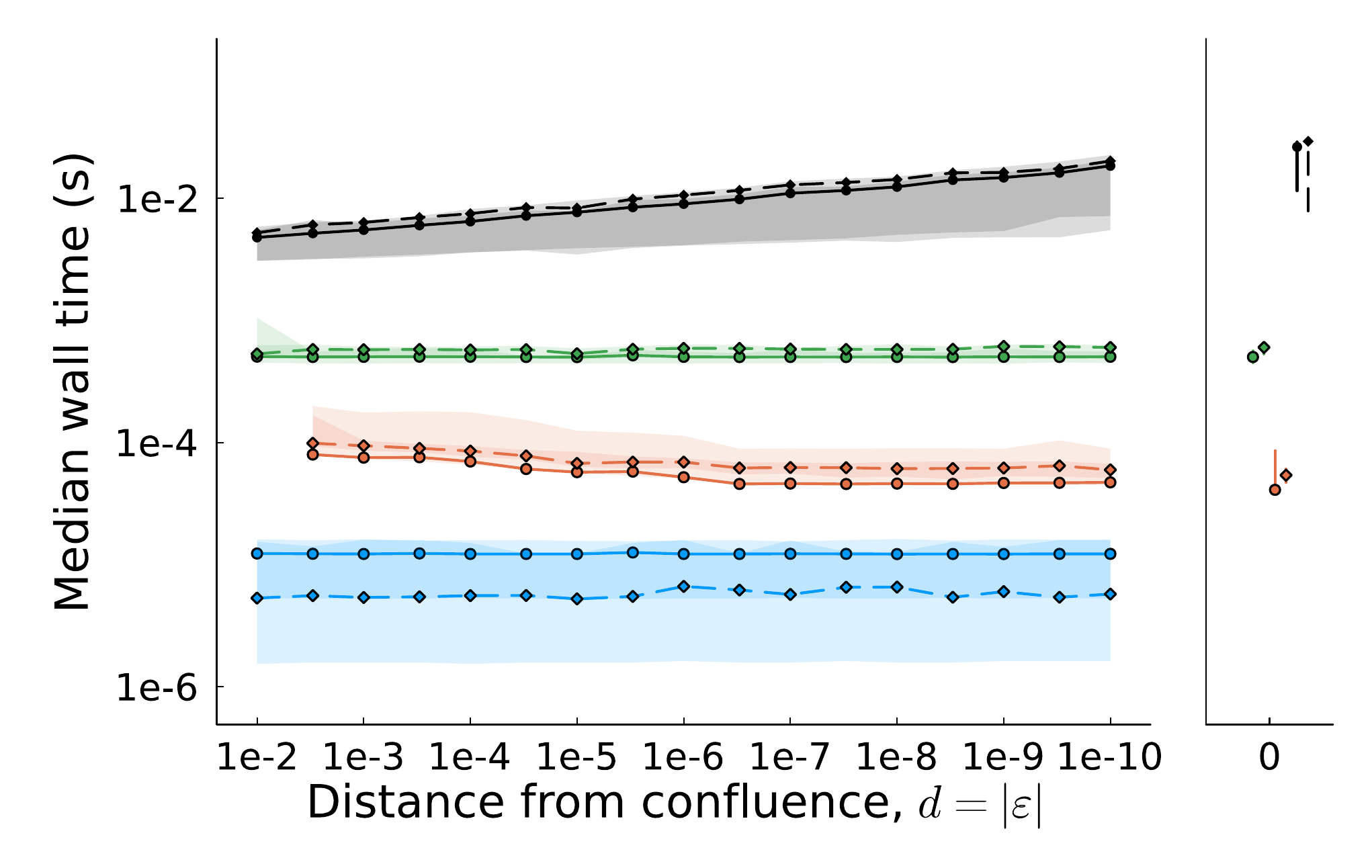}}
\end{tabular}
\par\smallskip
\includegraphics[width=0.90\textwidth]{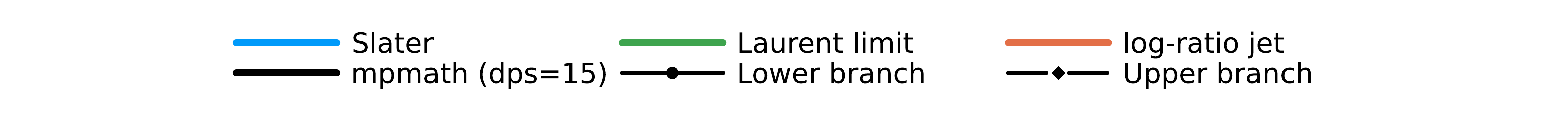}
\caption{Higher-order Float64 tube plots at integer shift \(L=0\).  Rows show cluster multiplicity \(r=3\) and \(r=4\), columns the relative error against \(100\)-digit mpmath and median wall time.  Each panel overlays lower and upper samples, with encoding as in Figure~\ref{fig:tube-float64}.  The mpmath timing uses \(15\) digits.}
\label{fig:tube-higher-r-L0}
\end{figure*}

\begin{figure*}[t]
\centering
\begin{tabular}{@{}c@{\quad}cc@{}}
\figrowlabel{\(r=3\)} &
\raisebox{-0.5\height}{\includegraphics[width=0.43\textwidth]{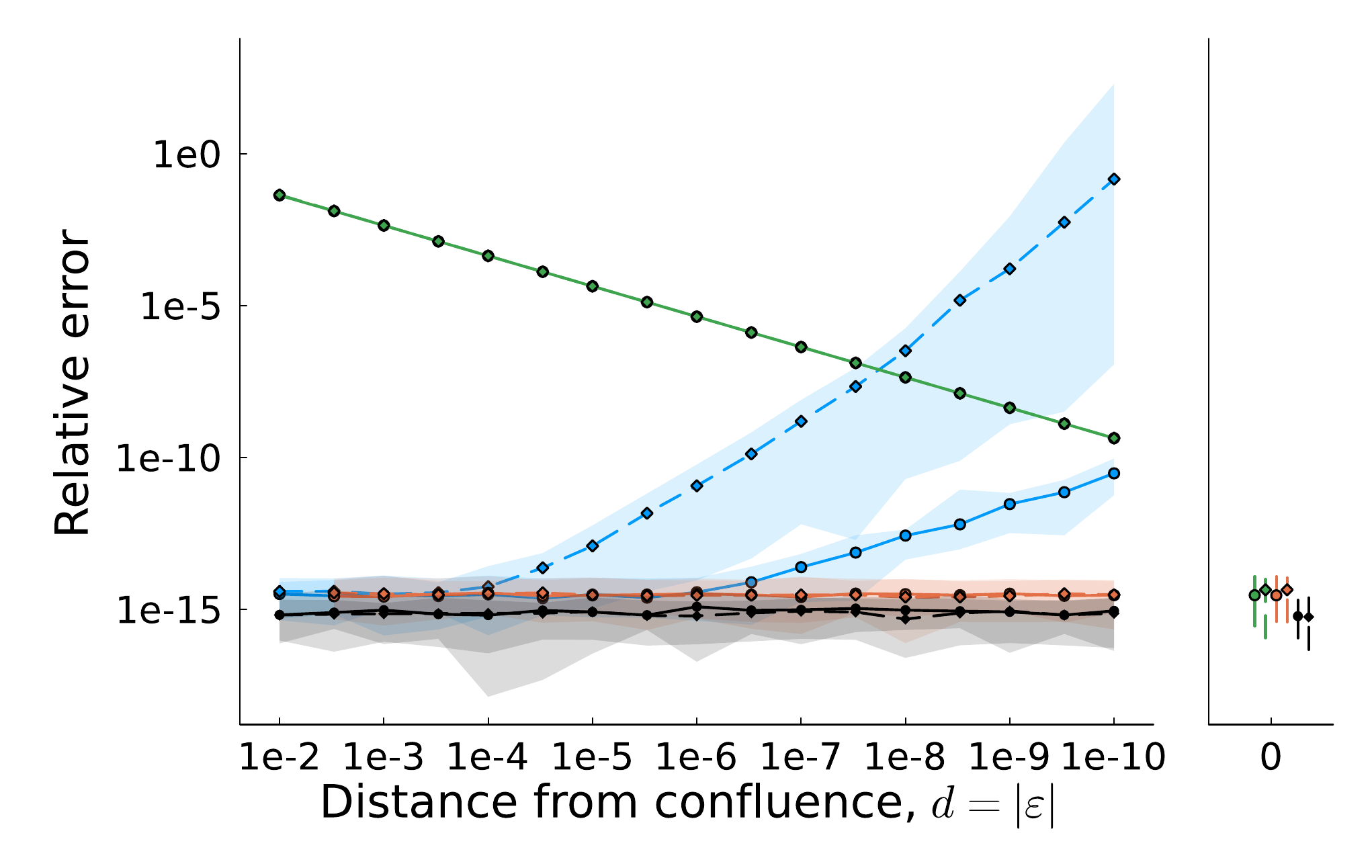}} &
\raisebox{-0.5\height}{\includegraphics[width=0.43\textwidth]{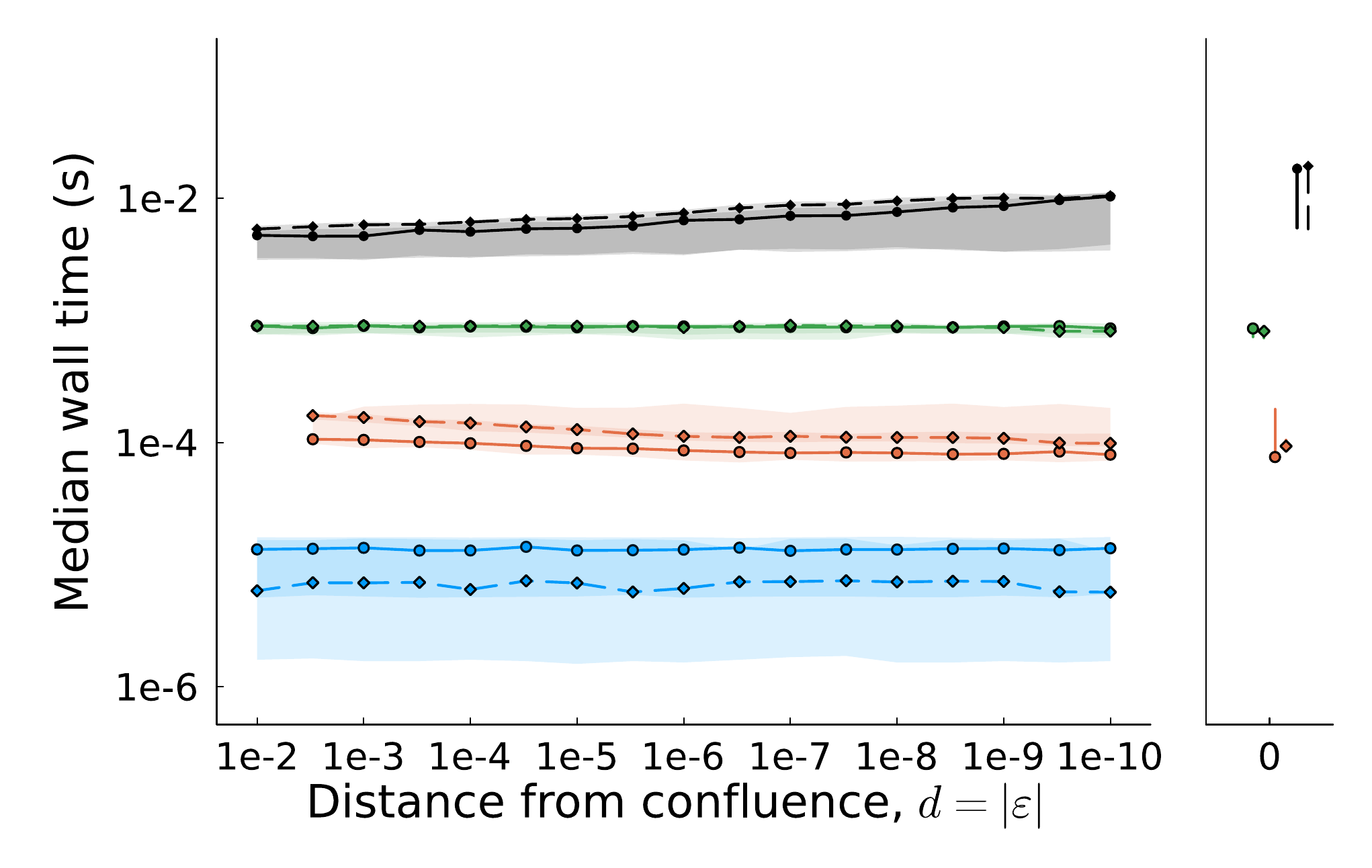}}\\[0.5em]
\figrowlabel{\(r=4\)} &
\raisebox{-0.5\height}{\includegraphics[width=0.43\textwidth]{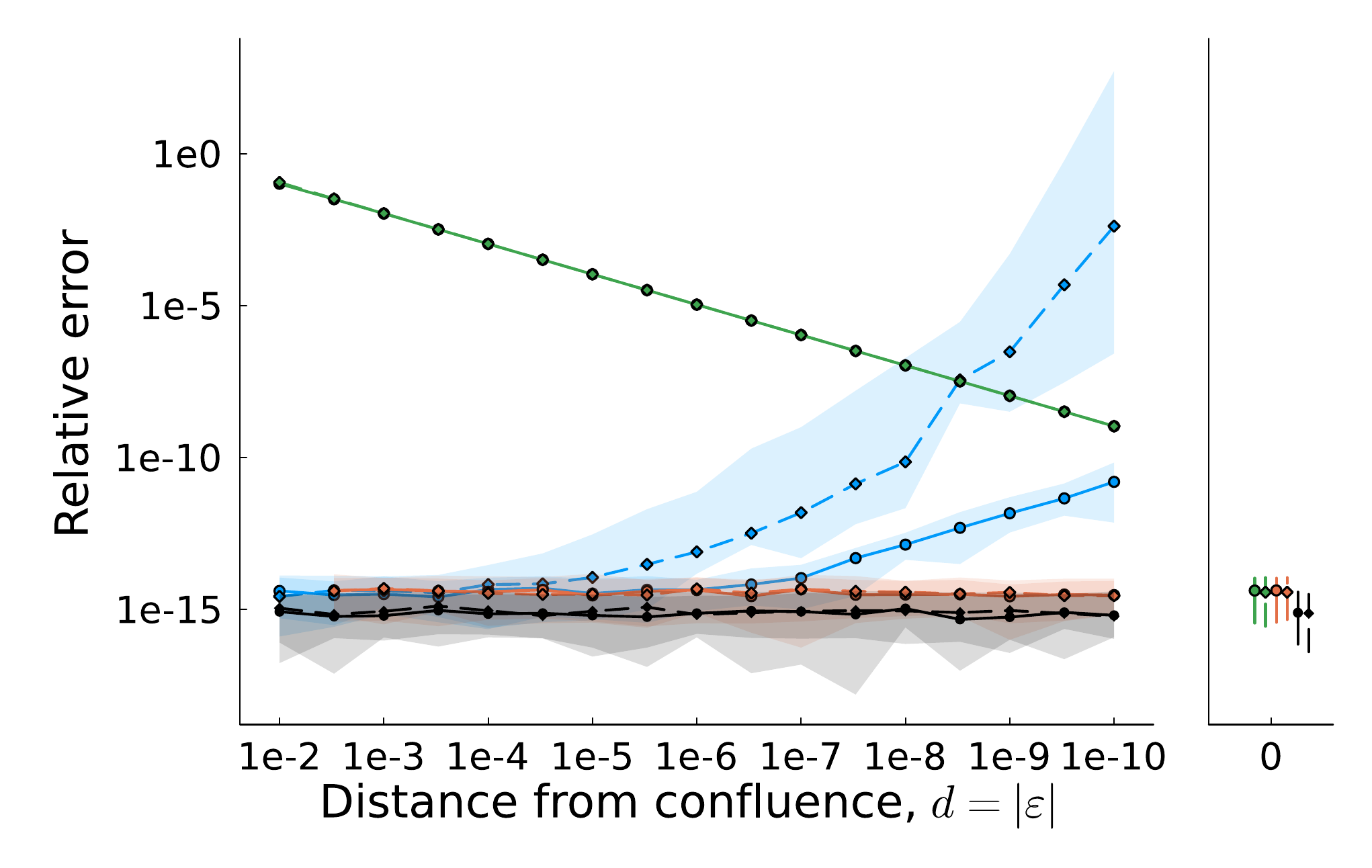}} &
\raisebox{-0.5\height}{\includegraphics[width=0.43\textwidth]{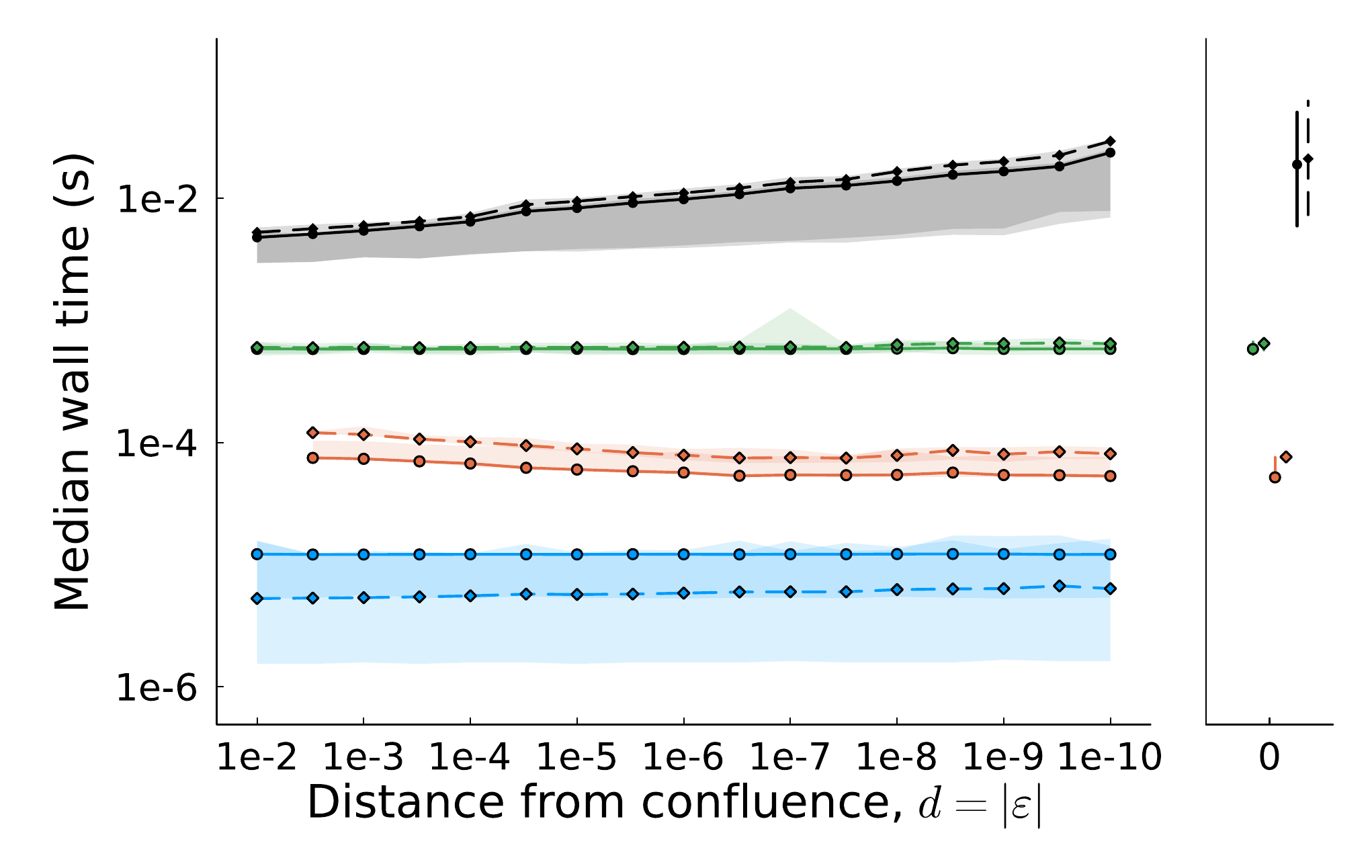}}
\end{tabular}
\par\smallskip
\includegraphics[width=0.90\textwidth]{tube_higher_float64_legend.pdf}
\caption{Higher-order Float64 tube plots at integer shift \(L=3\), with methods, colors, markers, references, and encoding as in Figure~\ref{fig:tube-higher-r-L0}.}
\label{fig:tube-higher-r-L3}
\end{figure*}

Figures~\ref{fig:tube-higher-r-L0} and~\ref{fig:tube-higher-r-L3} show the
unshifted case \(L=0\), where all active families collide at the same exponent,
and the shifted case \(L=3\).  In both, the jet stays at the Float64 level
across the tube and at exact confluence.  Raw Slater loses accuracy like
\(\delta^{-(r-1)}\) along these fixed-shape contractions, two orders of magnitude per decade
for \(r=3\) and three for \(r=4\), as the analysis of
Section~\ref{subsec:fp-cancellation} predicts, and returns nonfinite values at
exact confluence.

\section{Conclusion}

We have described a confluence-aware extension of Slater evaluation for the
Meijer \(G\)-function.  Near active-pole confluence, coefficient-level
log-ratio jets pair the nearly cancelling residue terms before summation.  At exact
double confluence, the continuous jet limit equals the Laurent residue, which
serves as an independent reference.  For
an isolated cluster of multiplicity \(r\), the same principle gives an
\((r-1)\)-st divided difference evaluated through Opitz' theorem.  Theorem~\ref{thm:main}
collects the resulting Slater-rate convergence, exact-limit, and first-order
finite-separation guarantees, together with the absence of explicit
inverse-spacing amplification in the grouped evaluation.  Residue series
evaluated off their convergent regime can also lose accuracy to cancellation
between their terms, including at exact confluence.  The summation condition number
\(\kappa_{\rm sum}\) certifies this loss a posteriori and shows how far pure
Float64 summation can be pushed, and a double-double re-evaluation of the residue
series restores near-machine precision at a small multiple of the Float64 cost,
about five times for the exact-pair series, so that contour integration is needed
only under extreme cancellation.

The construction is Meijer--\(G\)-specific: it uses the active pole geometry
of the Mellin--Barnes integrand and the Slater residue structure, not a generic
\({}_pF_q\) identity.  The double case is the simplest and most common
instance.  The higher-order construction is validated numerically for \(r=3\)
and \(r=4\) and extends to larger \(r\).  In Float64 experiments spanning
multiplicities \(r=2,3,4\), integer pole shifts, and the lower and upper
regimes, with a single-precision repeat of the double-confluence tube, the
method stays accurate to near machine precision, measured against \(100\)-digit
mpmath, in regimes where raw Slater loses many digits or returns nonfinite
values.  For pairs, its wall times are comparable to raw Slater and far below
arbitrary-precision evaluation.  The methods are
implemented in the open-source Julia package
\texttt{MeijerG.jl}~\citep{MeijerGJL}.  Overlapping clusters, multiple
simultaneous confluences, the finite balanced \(p=q\) connection problem, and
asymptotic expansions for very large arguments are left for future work.

\section*{Acknowledgements}

The author thanks Mikael Slevinsky for helpful discussions of hypergeometric and
Meijer \(G\)-functions, and for his work on
\texttt{HypergeometricFunctions.jl}~\citep{HypergeometricFunctionsJL}, which
motivated the creation of \texttt{MeijerG.jl}.  Thanks also go to Ioannis P.\ A.\
Papadopoulos for rekindling the author's enthusiasm for these functions after a
short break from working on them, and to the School of Computer Science at the
University of Leeds for its support and for the research environment
that made this work possible.

\section*{Declarations}

\bmhead{Funding}
The author declares that no funds, grants, or other support were received
during the preparation of this manuscript.

\bmhead{Competing interests}
The author has no competing interests to declare that are relevant to the
content of this article.

\bmhead{Declaration of AI use}
We used language models, in particular Claude Opus 5.5 and Fable 5.1 and 5.2, in an
assistive role to help with prototyping, to improve readability and in assistant
and antagonistic reviewer roles.  All ideas, experiments, analysis and
conclusions originate with the author who takes full ownership and
responsibility for this work.

\bmhead{Data and code availability}
All numerical results in this article were produced with the open-source
Julia package \texttt{MeijerG.jl}~\citep{MeijerGJL}, which implements the
methods described here and is publicly available under the MIT license.  Reference values and comparison
timings were computed with mpmath~1.4.0~\citep{mpmath}, which is open source
and available separately.  No other data were generated or analyzed.

\newpage
\appendix

\section{Doubled-precision evaluation of the residue series}
\label{app:doubled-precision}

This appendix describes the doubled-precision re-evaluation of
Section~\ref{subsec:summation-conditioning} and why it restores near-machine
accuracy.  The working type is double-double arithmetic: a number is an
unevaluated sum \(x_{\rm hi}+x_{\rm lo}\) of two Float64 values with
\(|x_{\rm lo}|\le\tfrac12\operatorname{ulp}(x_{\rm hi})\), so that the unit
roundoff is \(u_{\rm dd}=2^{-106}\approx10^{-32}\).  Sums and products are formed
from the error-free transformations of
\citet[Algorithms~3.1 and~3.5]{OgitaRumpOishi2005AccurateSum}, and the
elementary and gamma-family functions that enter the series are evaluated to
about \(10^{-30}\) relative accuracy.

The bound of Lemma~\ref{lem:summation-conditioning} motivates the precision
choice.  If the assembled terms have relative errors \(O(\eta)\), with
\(\eta\approx10^{-30}\), and accumulation satisfies the \texttt{Sum2} error
model at precision \(u_{\rm dd}\), then the relative floating-point error is
\[
  O\!\left(u_{\rm dd}+(\eta+\gamma_{N+1,\rm dd}^{\,2})
    \kappa_{\rm sum}\right),
  \qquad
  \gamma_{N+1,\rm dd}=\frac{(N+1)u_{\rm dd}}{1-(N+1)u_{\rm dd}},
\]
where \(N+1\) is the number of retained terms and \((N+1)u_{\rm dd}<1\).
For \(\gamma_{N+1,\rm dd}^{\,2}\ll\eta\), this predicts errors of order
\(10^{-16}\) or smaller when \(\kappa_{\rm sum}\le10^{14}\), before the final
rounding to Float64.  The threshold is supported by the experiments
below.

In double-double arithmetic the residue series are evaluated with the same term
recurrences as in Float64.  The grouped pair series is truncated by the tail
bound of Lemma~\ref{lem:logratio-tail-certificate}, which bounds the exact terms
and therefore holds in any arithmetic.  A separated series may exceed the final
value by the factor \(\kappa_{\rm sum}\), so each is summed until its terms fall
below about \(u_{\rm dd}\) times its partial sum.  The same arithmetic is used
at exact and finite separation, for the higher-order clusters of
Section~\ref{subsec:higher-confluence}, and for the separated Slater expansion.

\begin{figure*}[t]
\centering
\begin{tabular}{@{}c@{\quad}cc@{}}
\figrowlabel{\(r=3\)} &
\raisebox{-0.5\height}{\includegraphics[width=0.43\textwidth]{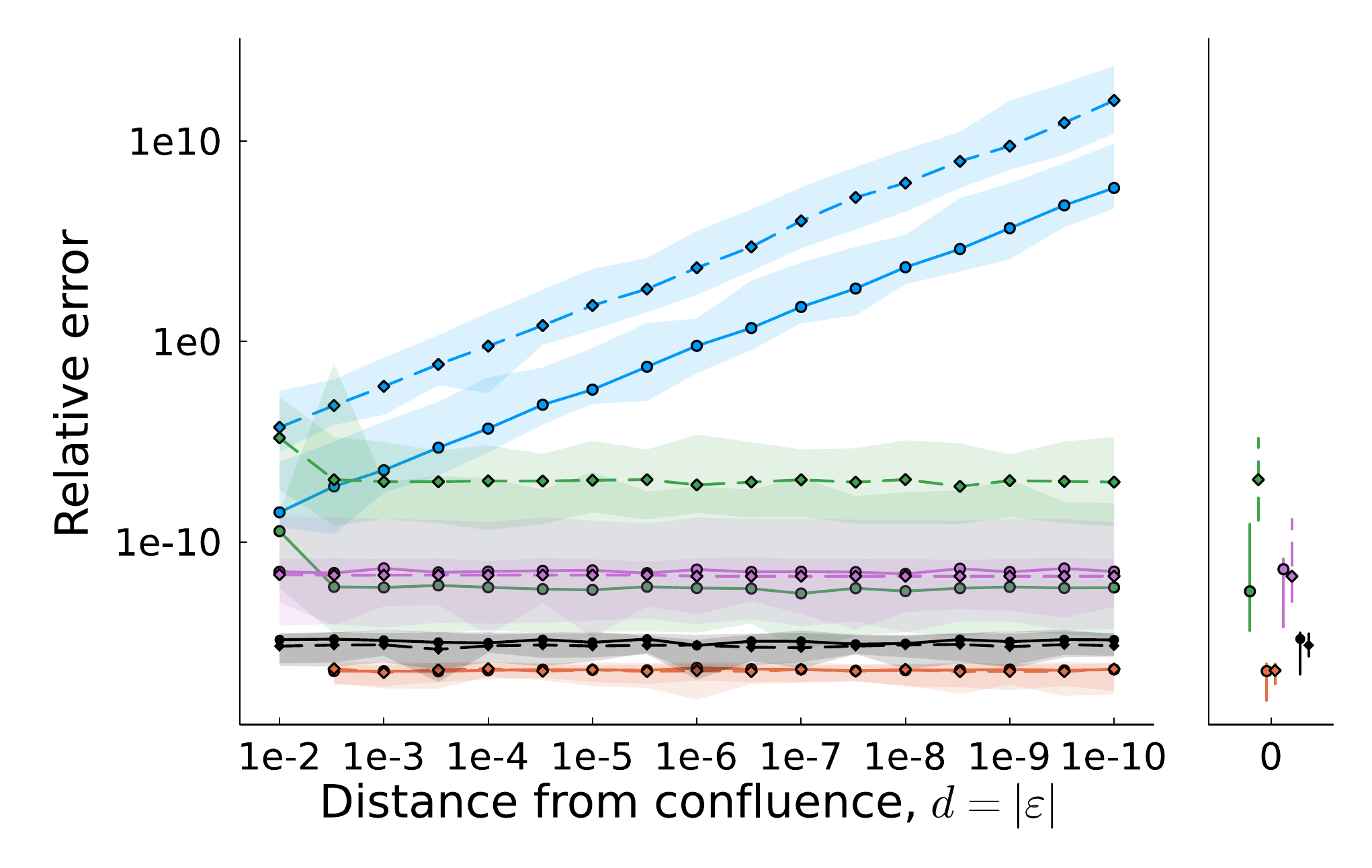}} &
\raisebox{-0.5\height}{\includegraphics[width=0.43\textwidth]{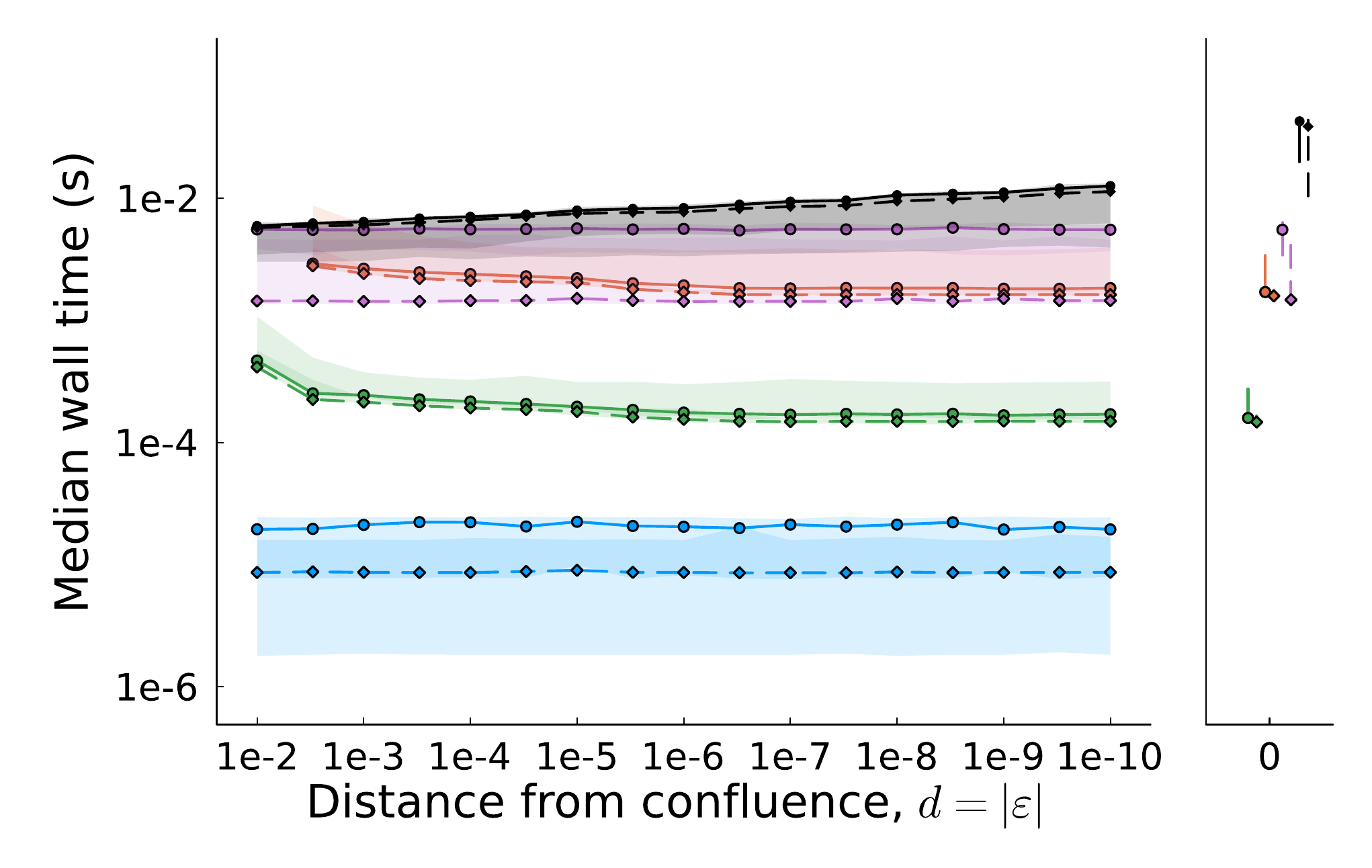}}\\[0.5em]
\figrowlabel{\(r=4\)} &
\raisebox{-0.5\height}{\includegraphics[width=0.43\textwidth]{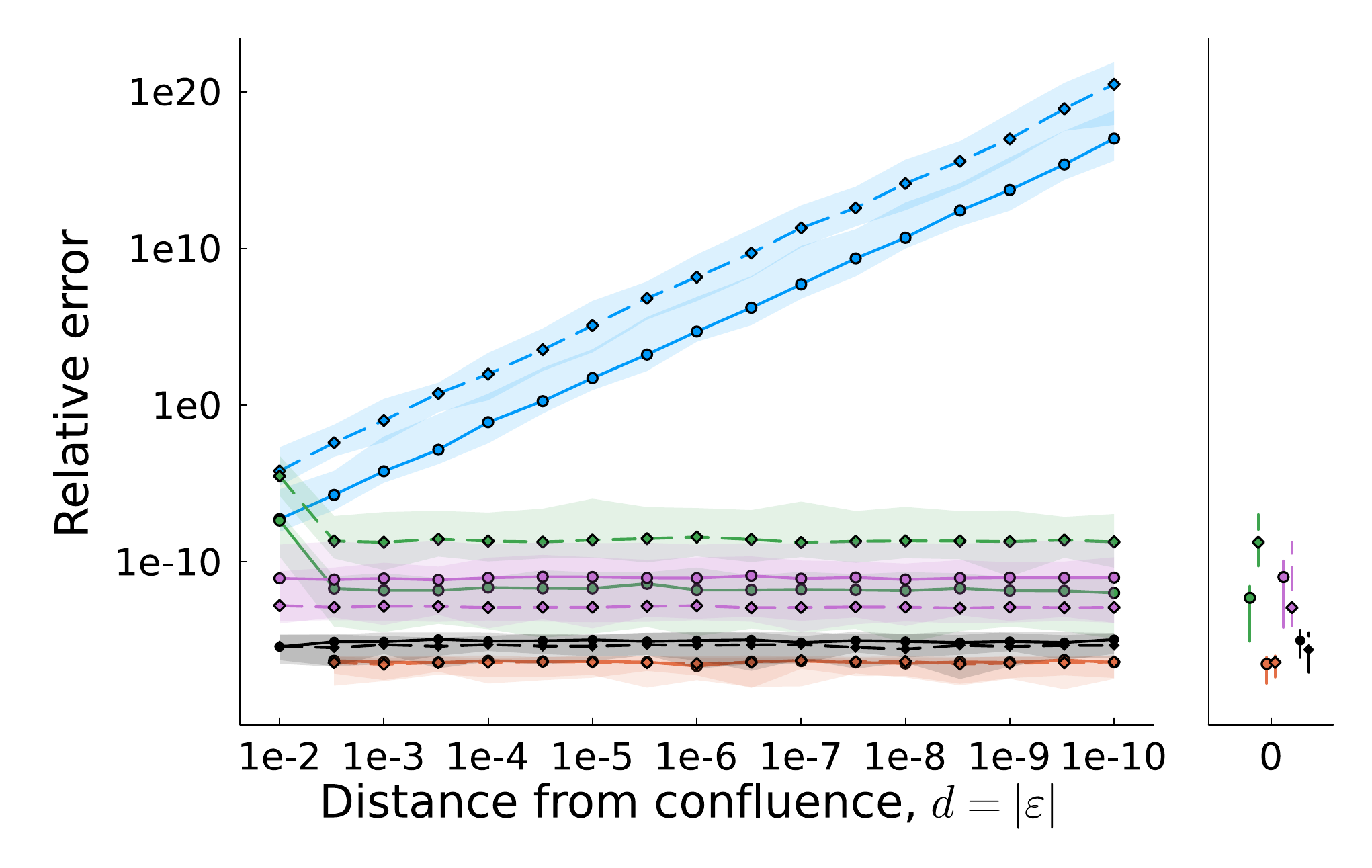}} &
\raisebox{-0.5\height}{\includegraphics[width=0.43\textwidth]{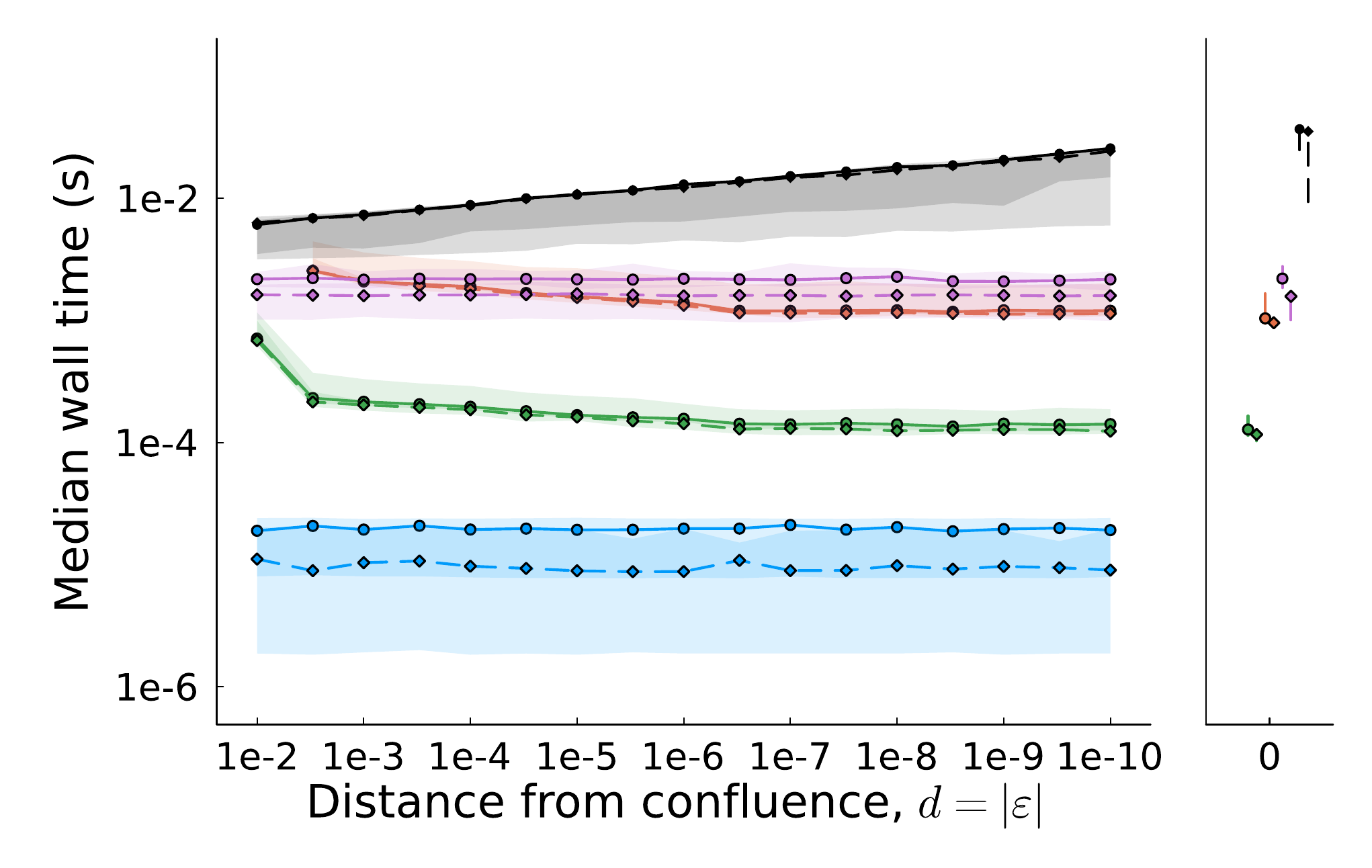}}
\end{tabular}
\par\smallskip
\includegraphics[width=0.90\textwidth]{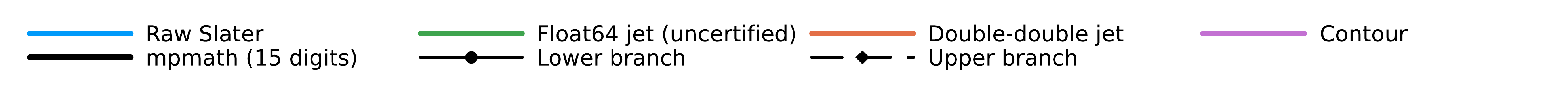}
\caption{Higher-order tube plots off the convergent regime at integer shift \(L=0\), \(|z|=200\) for the lower and \(|z|=0.01\) for the upper families.  Rows show cluster multiplicity \(r=3\) and \(r=4\), columns the relative error against \(100\)-digit mpmath and median wall time.  Methods: raw Slater, the Float64 log-ratio jet series summed without its certificate, the double-double re-evaluation, contour integration, and mpmath at \(15\) digits.  Encoding as in Figure~\ref{fig:tube-higher-r-L0}.}
\label{fig:tube-higher-dd-L0}
\end{figure*}

\begin{figure*}[t]
\centering
\begin{tabular}{@{}c@{\quad}cc@{}}
\figrowlabel{\(r=3\)} &
\raisebox{-0.5\height}{\includegraphics[width=0.43\textwidth]{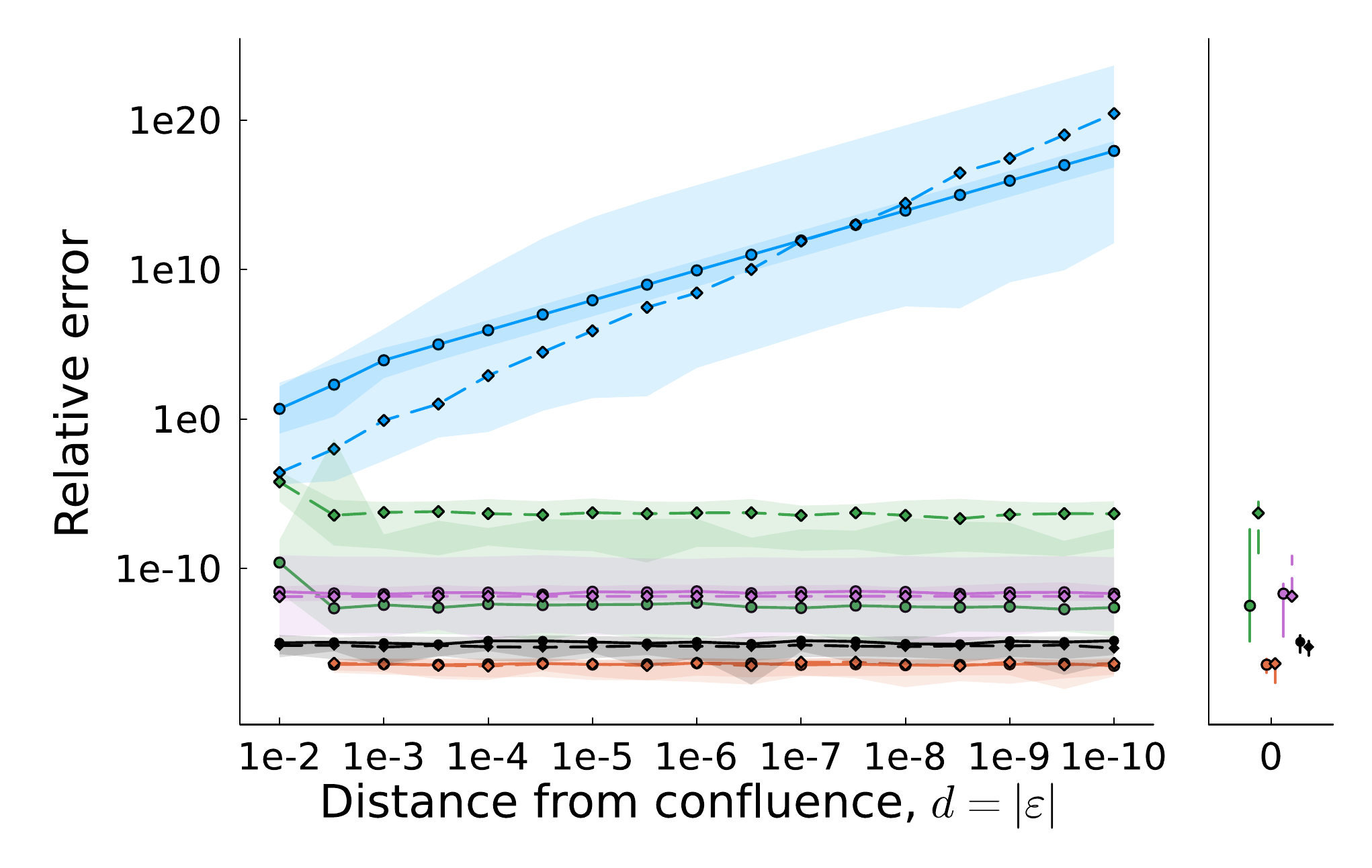}} &
\raisebox{-0.5\height}{\includegraphics[width=0.43\textwidth]{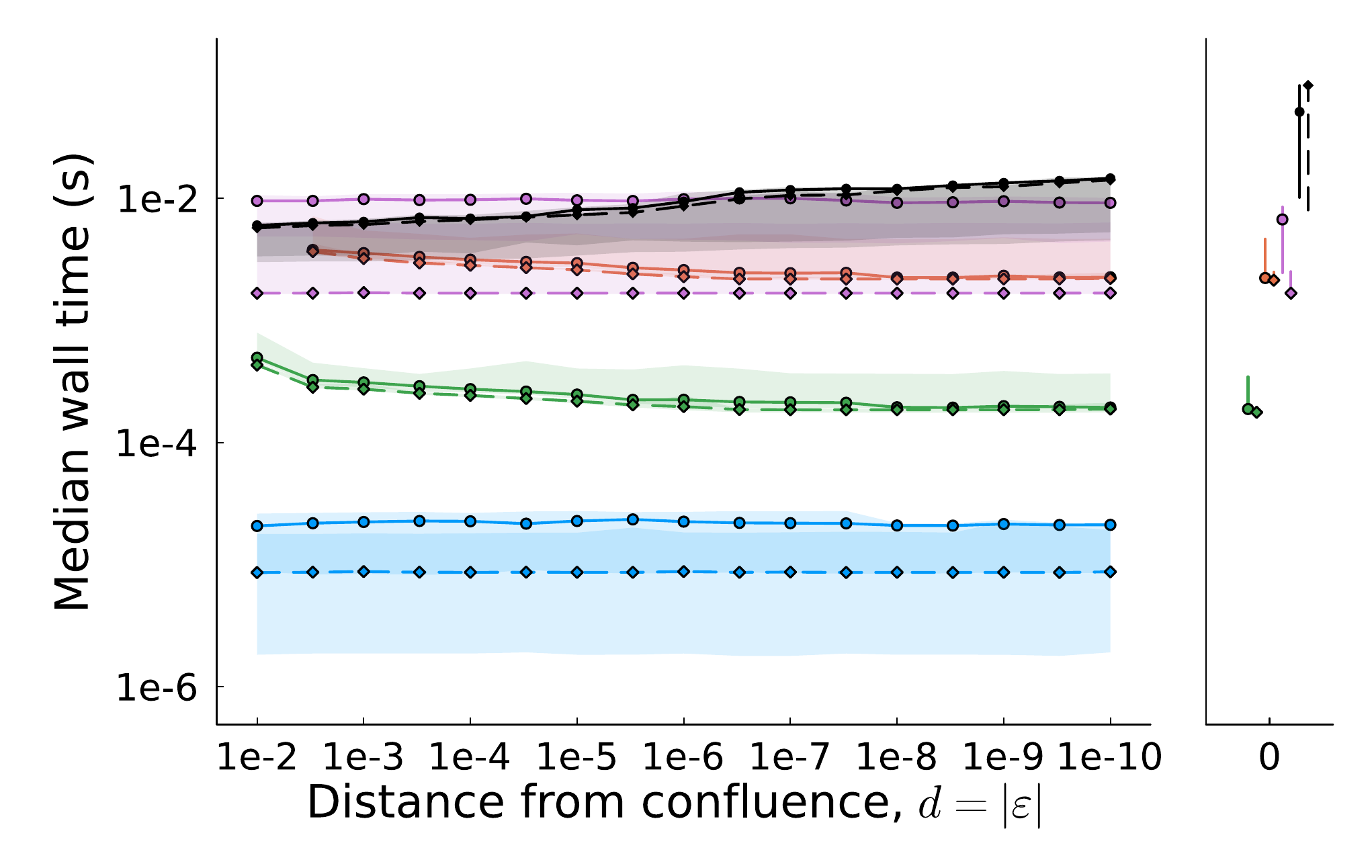}}\\[0.5em]
\figrowlabel{\(r=4\)} &
\raisebox{-0.5\height}{\includegraphics[width=0.43\textwidth]{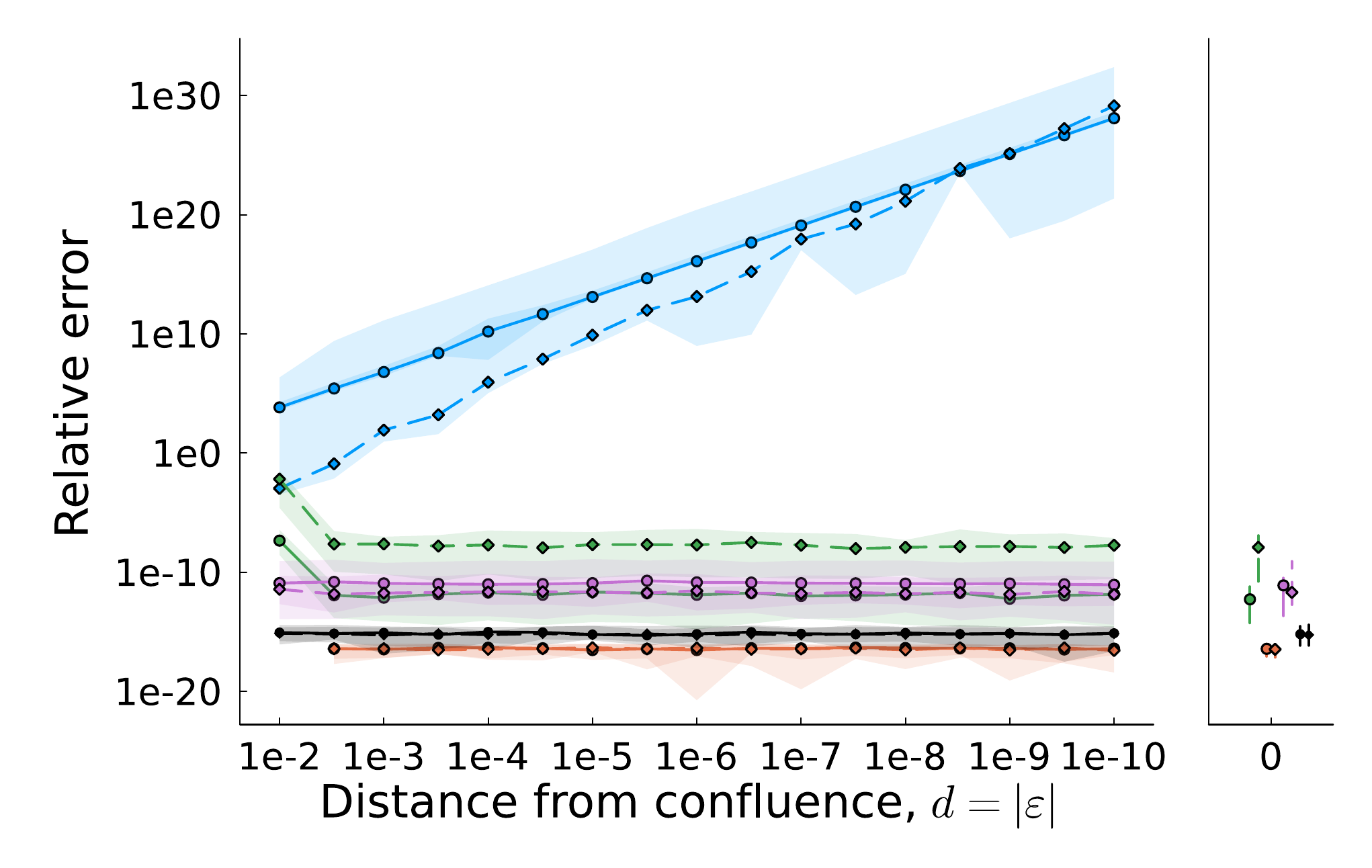}} &
\raisebox{-0.5\height}{\includegraphics[width=0.43\textwidth]{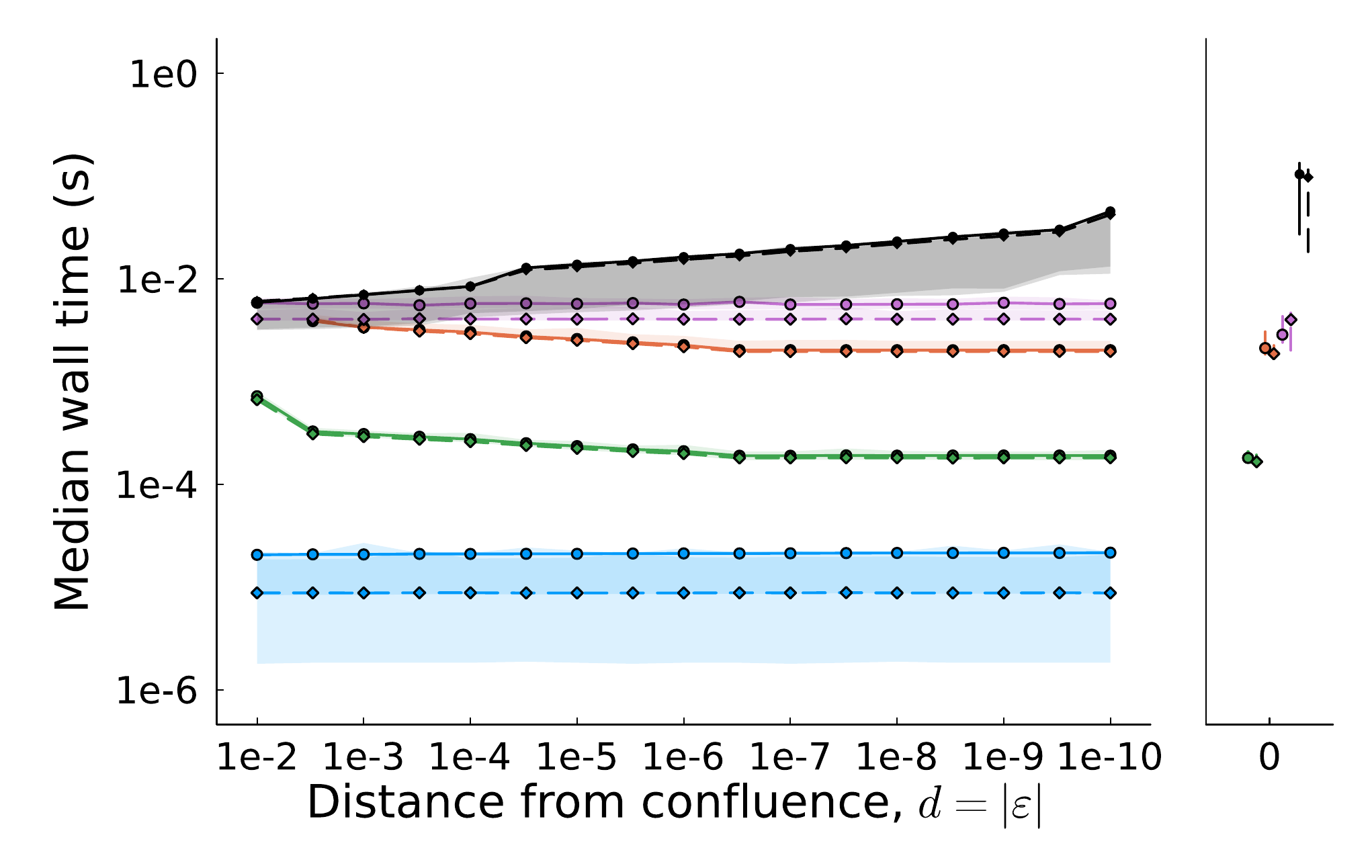}}
\end{tabular}
\par\smallskip
\includegraphics[width=0.90\textwidth]{tube_higher_dd_legend.pdf}
\caption{Higher-order tube plots off the convergent regime at integer shift \(L=3\), with methods, references and encoding as in Figure~\ref{fig:tube-higher-dd-L0}.}
\label{fig:tube-higher-dd-L3}
\end{figure*}

Figures~\ref{fig:tube-higher-dd-L0} and~\ref{fig:tube-higher-dd-L3} test this on
the higher-order families of Section~\ref{subsec:higher-order-tube-tests} at
arguments off the convergent regime, \(|z|=200\) for the lower and \(|z|=0.01\)
for the upper expansion.  There \(\kappa_{\rm sum}\) lies between about
\(10^{4}\) and \(10^{9}\), and the Float64 series fails its summation
certificate.  The accepted double-double re-evaluations attain relative errors of at most
\(1.1\times10^{-16}\) on every panel, exact confluence included.  The Float64 series
summed without the certificate loses between three and nine digits in the
median.  With geometrically grouped loop contours and numerical acceptance
checks, contour integration succeeds in all \(3456\) cases, with relative errors
below \(2.2\times10^{-9}\).

\begin{figure*}[t]
\centering
\includegraphics[width=\textwidth]{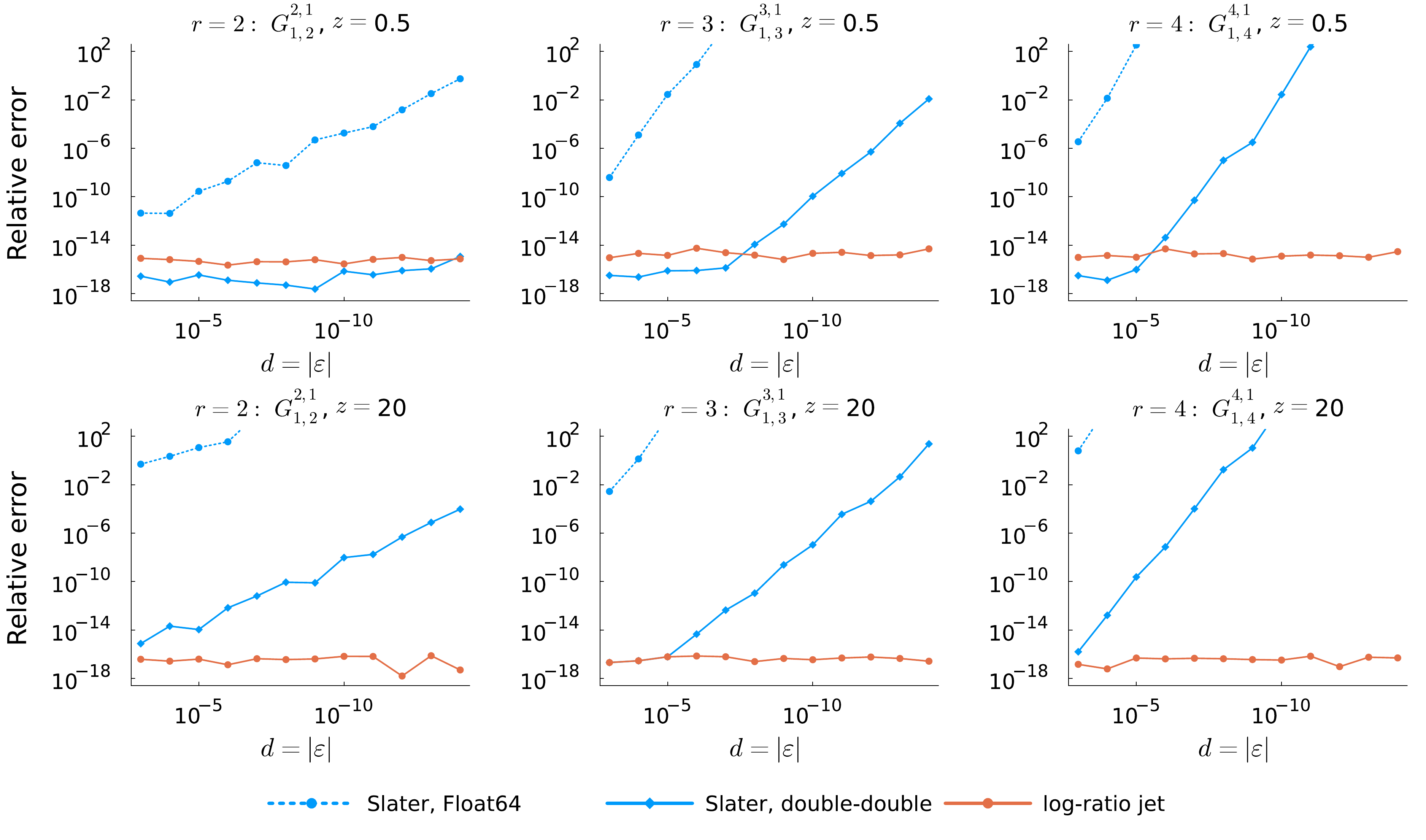}
\caption{Relative error of the separated Slater expansion in Float64 and in double-double arithmetic, and of the log-ratio jet (Float64 inside, double-double outside the convergent regime), against the distance \(d\) from confluence for the lower clusters \(\mathbf{b}=(0.2,1.2+\varepsilon)\), \((0.2,1.2+\varepsilon,2.2-\varepsilon)\) and \((0.2,1.2+\varepsilon,2.2-\varepsilon,3.2+2\varepsilon)\) with \(\mathbf{a}=(0.3)\) and \(m=r\), \(n=1\).  Columns show \(r=2,3,4\), rows \(z=0.5\) and \(z=20\).  References: mpmath at \(120\) digits.}
\label{fig:dd-slater}
\end{figure*}

If double-double arithmetic rescues the log-ratio jets, why not apply it to the
separated Slater expansion directly?  Figure~\ref{fig:dd-slater} compares the two
on clusters of \(r=2,3,4\) active poles at distance \(d\), inside (\(z=0.5\)) and
outside (\(z=20\)) the convergent regime.  Doubled precision helps the separated
expansion, but it cannot overcome the cancellation between its paired terms,
which grow like \(d^{-(r-1)}\).  Its error therefore grows roughly like
\(u_{\rm dd}\,\kappa_{\rm sum}\), where \(\kappa_{\rm sum}\) of the separated
expansion itself grows like \(d^{-(r-1)}\).  For an isolated pair inside the
regime this is enough, but for \(r=4\) the error reaches order one near
\(d=10^{-10}\) inside the regime and near \(d=10^{-8}\) outside it, and at exact
confluence the separated terms are infinite in any precision.  The log-ratio
jets stay at full accuracy throughout.

\clearpage
\section{Single-precision (Float32) evaluation}
\label{app:float32}

\begin{figure*}[t]
\centering
\begin{tabular}{@{}cc@{}}
\includegraphics[width=0.47\textwidth]{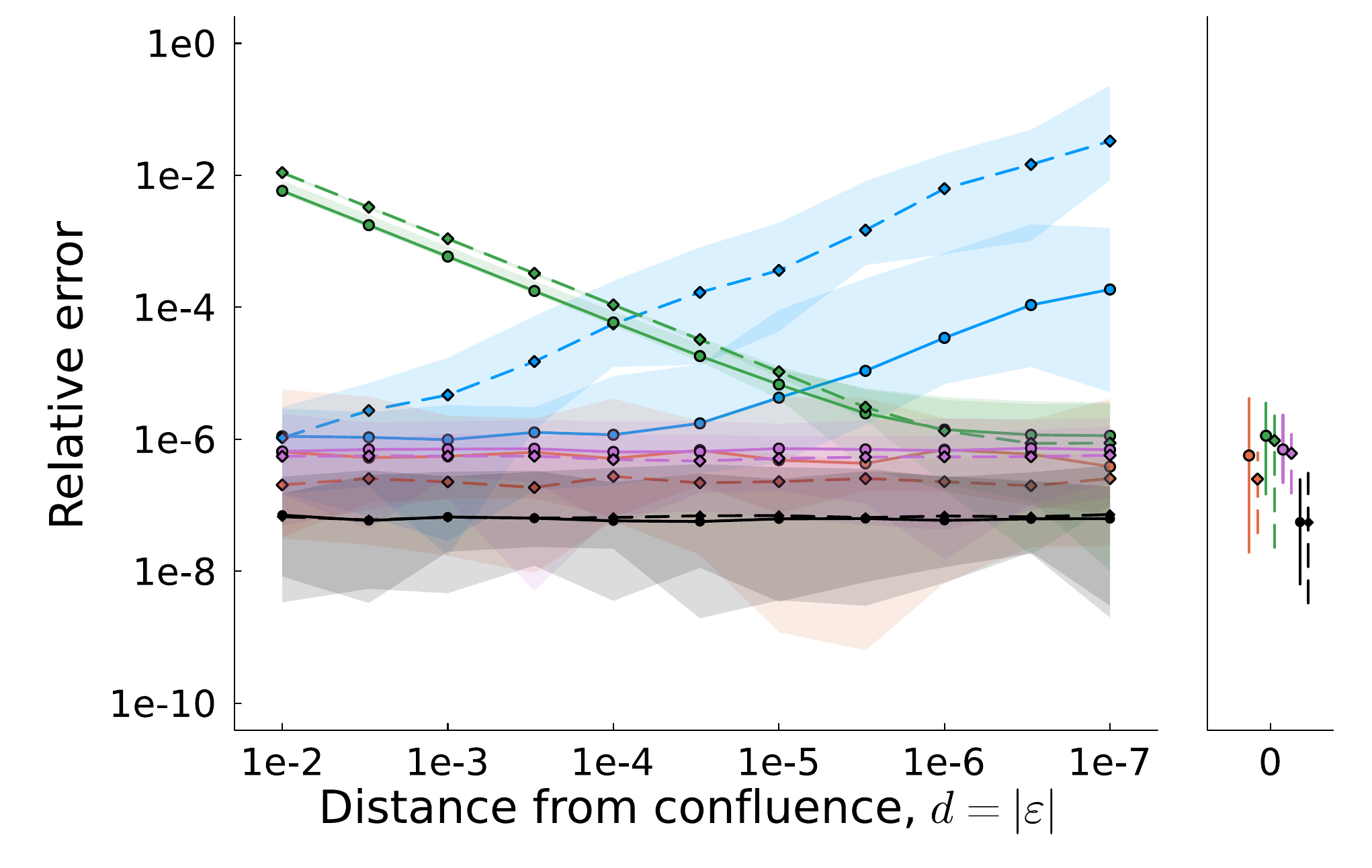} &
\includegraphics[width=0.47\textwidth]{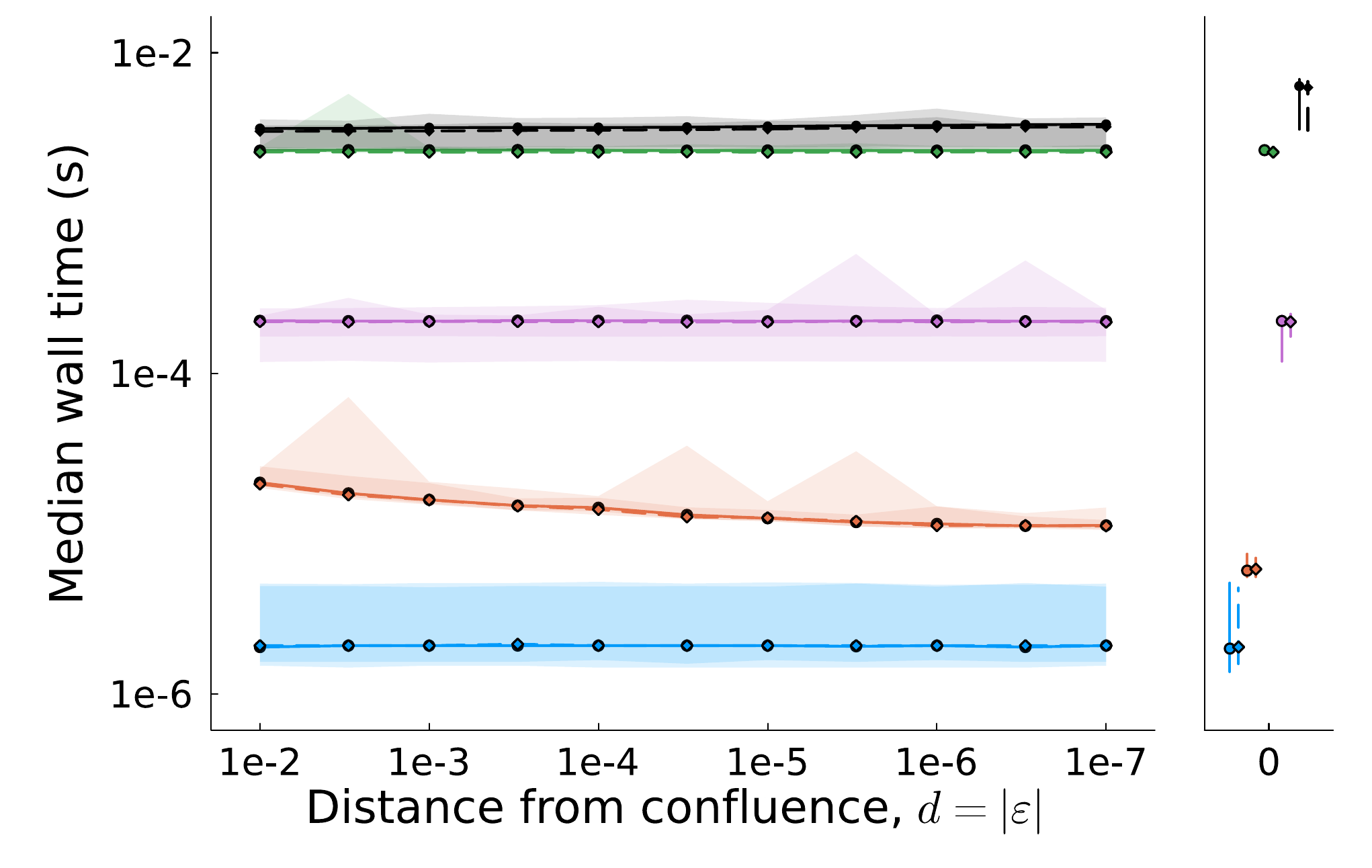}
\end{tabular}
\par\smallskip
\includegraphics[width=0.90\textwidth]{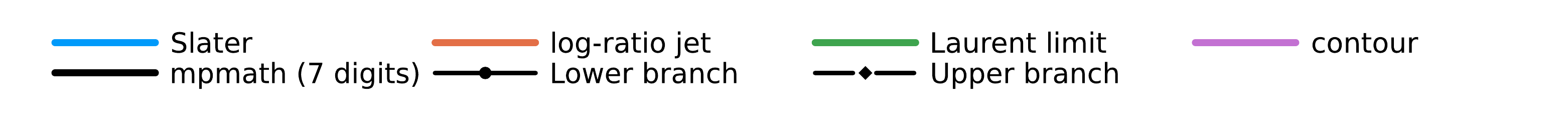}
\caption{Float32 tube plots for the same forty families and encoding as Figure~\ref{fig:tube-float64} (inputs cast to Float32/ComplexF32, mpmath timing at \(7\) digits).  At exact confluence raw Slater returns \texttt{NaN}, so it has no marker in the zero panel.}
\label{fig:tube-float32}
\end{figure*}

The grouped evaluation also has a single-precision variant, of interest when
many Meijer \(G\)-values are evaluated in bulk.  Figure~\ref{fig:tube-float32}
repeats the double-confluence tube experiment of Figure~\ref{fig:tube-float64}
with the inputs converted to Float32.  The log-ratio jet retains
single-precision accuracy where raw Slater is cancellation dominated.  The
distance range is shorter, reflecting the Float32 spacing near exact
confluence.  The benchmark evaluates one value at a time without SIMD
vectorization, and scalar Float32 arithmetic is not substantially faster than
Float64.  The wall times of the jet are therefore close to those of
Figure~\ref{fig:tube-float64}, and the experiment tests accuracy only.  A speed
advantage of Float32 would require vectorized evaluation of many values, which
the implementation does not provide.

\clearpage
\section{\texorpdfstring{Meijer \(G\)-families used in the pair experiments}{Meijer G-families used in the pair experiments}}
\label{app:tube-families}

The tube plots in Figures~\ref{fig:tube-float64} and~\ref{fig:tube-float32} use
deterministic generic parameter families.  This
keeps the figures reproducible while still varying the real and imaginary
parts of the active and inactive parameters.  Each tube batch contains thirty
generic complex cases, five all-real cases, and five imaginary-axis cases.  The
parameters were also chosen
to avoid named-function and low-order hypergeometric reductions.  Such
special-case reductions are an essential part of any serious Meijer \(G\)
polyalgorithm, including MeijerG.jl, but they are deliberately excluded from
these tube tests because they would measure reduction recognition rather than
near-confluent Slater conditioning.  Let \(t=0,\ldots,39\)
index the cases.  The first thirty are the
generic complex cases.  The final ten cases are written separately below
using \(\nu=0,\ldots,4\).  The Float32 experiments use the same formulas after
conversion of the input parameters and argument to Float32/ComplexF32.  The same
families are used for the representative plotted shifts \(L=0,1,2\): the active
pair is separated by an integer shift plus residual \(\varepsilon\), so \(L=0\)
gives Figures~\ref{fig:tube-float64} and~\ref{fig:tube-float32}, while \(L=1\)
and \(L=2\) give the Float64 Figures~\ref{fig:tube-float64-L1}
and~\ref{fig:tube-float64-L2}.

For the lower/small-\(z\) tube plots we use
\[
G^{3,2}_{3,5}\!\left(z_t\,\middle|\begin{matrix}
a_1,a_2,a_3\\
b_1,b_2,b_3,b_4,b_5
\end{matrix}\right),
\qquad b_2=b_1+L+\varepsilon,
\]
with the generic complex cases \(t=0,\ldots,29\) given by
\begin{equation}
\label{eq:tube-lower-cases}
\begin{aligned}
a_1 &= 0.20+0.011t + \mathrm{i}\,(0.25+0.006(t\bmod 5)),\\
a_2 &= 0.78+0.009t - \mathrm{i}\,(0.15+0.004(t\bmod 7)),\\
a_3 &= 1.31+0.007t + \mathrm{i}\,(0.19+0.005(t\bmod 6)),\\
b_1 &= 0.52+0.008t + \mathrm{i}\,(0.14+0.003(t\bmod 8)),\\
b_3 &= -0.47+0.006t + \mathrm{i}\,(0.28+0.004(t\bmod 6)),\\
b_4 &= 1.05+0.010t - \mathrm{i}\,(0.21+0.003(t\bmod 5)),\\
b_5 &= 1.67+0.012t + \mathrm{i}\,(0.16+0.002(t\bmod 7)),
\end{aligned}
\end{equation}
and
\[
  z_t=(2.5\times 10^{-5}+1.5\times10^{-6}(t\bmod 10))
      \exp\!\left(\mathrm{i}\,0.03((t\bmod 7)-3)\right).
\]
This is the zero-branch Slater regime, so mpmath is evaluated with
\(\texttt{series}=1\).

The five lower real-axis cases use \(\nu=0,\ldots,4\),
\[
\begin{aligned}
(a_1,a_2,a_3) &= (0.23+0.037\nu,\;0.81+0.041\nu,\;1.36+0.029\nu),\\
b_1 &= 0.51+0.033\nu,\\
(b_3,b_4,b_5) &= (-0.44+0.027\nu,\;1.09+0.031\nu,\;1.69+0.039\nu),\\
z &= 2.4\times10^{-5}+2.1\times10^{-6}\nu.
\end{aligned}
\]
The five lower imaginary-axis cases use
\[
\begin{aligned}
a_1 &= 0.24+0.013\nu + \mathrm{i}(0.21+0.017\nu),\\
a_2 &= 0.86+0.011\nu - \mathrm{i}(0.17+0.013\nu),\\
a_3 &= 1.29+0.019\nu + \mathrm{i}(0.23+0.011\nu),\\
b_1 &= 0.49+0.014\nu + \mathrm{i}(0.12+0.009\nu),\\
b_3 &= -0.39+0.017\nu + \mathrm{i}(0.31+0.011\nu),\\
b_4 &= 1.08+0.013\nu - \mathrm{i}(0.26+0.007\nu),\\
b_5 &= 1.71+0.016\nu + \mathrm{i}(0.19+0.006\nu),\\
z &= \mathrm{i}(2.6\times10^{-5}+2.0\times10^{-6}\nu).
\end{aligned}
\]

For the upper/large-\(z\) tube plots we use
\[
G^{2,3}_{5,3}\!\left(z_t\,\middle|\begin{matrix}
a_1,a_2,a_3,a_4,a_5\\
b_1,b_2,b_3
\end{matrix}\right),
\qquad a_2=a_1-L+\varepsilon,
\]
with the generic complex cases \(t=0,\ldots,29\) given by
\begin{equation}
\label{eq:tube-upper-cases}
\begin{aligned}
a_1 &= 0.46+0.007t + \mathrm{i}\,(0.16+0.004(t\bmod 7)),\\
a_3 &= 1.18+0.010t - \mathrm{i}\,(0.22+0.003(t\bmod 5)),\\
a_4 &= -0.35+0.006t + \mathrm{i}\,(0.31+0.005(t\bmod 6)),\\
a_5 &= 1.73+0.012t + \mathrm{i}\,(0.18+0.002(t\bmod 8)),\\
b_1 &= 0.26+0.009t - \mathrm{i}\,(0.19+0.004(t\bmod 6)),\\
b_2 &= 0.91+0.008t + \mathrm{i}\,(0.24+0.003(t\bmod 7)),\\
b_3 &= 1.42+0.011t - \mathrm{i}\,(0.17+0.002(t\bmod 5)),
\end{aligned}
\end{equation}
and
\[
  z_t=(35.0+1.7(t\bmod 10))
      \exp\!\left(\mathrm{i}\,0.025((t\bmod 7)-3)\right).
\]
This is the infinity-branch Slater regime, so mpmath is evaluated with
\(\texttt{series}=2\).

The five upper real-axis cases use \(\nu=0,\ldots,4\),
\[
\begin{aligned}
a_1 &= 0.44+0.031\nu,\\
(a_3,a_4,a_5) &= (1.15+0.037\nu,\;-0.32+0.029\nu,\;1.72+0.041\nu),\\
(b_1,b_2,b_3) &= (0.28+0.033\nu,\;0.89+0.027\nu,\;1.46+0.035\nu),\\
z &= 34.0+2.1\nu.
\end{aligned}
\]
The five upper imaginary-axis cases use
\[
\begin{aligned}
a_1 &= 0.43+0.012\nu + \mathrm{i}(0.18+0.010\nu),\\
a_3 &= 1.16+0.015\nu - \mathrm{i}(0.24+0.008\nu),\\
a_4 &= -0.31+0.018\nu + \mathrm{i}(0.34+0.010\nu),\\
a_5 &= 1.76+0.014\nu + \mathrm{i}(0.20+0.007\nu),\\
b_1 &= 0.29+0.016\nu - \mathrm{i}(0.20+0.008\nu),\\
b_2 &= 0.94+0.013\nu + \mathrm{i}(0.27+0.009\nu),\\
b_3 &= 1.47+0.017\nu - \mathrm{i}(0.16+0.006\nu),\\
z &= \mathrm{i}(34.0+2.3\nu).
\end{aligned}
\]

For Float64 input, the nonzero separations are
\[
10^{-2},\,3\cdot10^{-3},\,10^{-3},\,3\cdot10^{-4},\,10^{-4},\ldots,10^{-14}.
\]
For Float32 input, the grid is truncated at \(10^{-7}\).  In both cases an
additional exact-confluence point \(\varepsilon=0\) is plotted separately in
the right-hand zero panel of each figure, sharing the same vertical scale
as the logarithmic-distance panel.

The complex-direction experiment of
Section~\ref{subsec:complex-epsilon-experiment} uses the first three generic
complex cases of the lower and of the upper double-confluence families above, i.e.\ \(t=0,1,2\),
with \(L=0\).  Thus the complete fixed parameter tuples are obtained by
substituting the following indices into \eqref{eq:tube-lower-cases}
and \eqref{eq:tube-upper-cases}:
\[
\begin{array}{c|c|c|c}
\text{branch} & \text{family} & t & z\\ \hline
\text{lower} & 1 & 0 & 2.50\times10^{-5}e^{-0.09\mathrm i}\\
\text{lower} & 2 & 1 & 2.65\times10^{-5}e^{-0.06\mathrm i}\\
\text{lower} & 3 & 2 & 2.80\times10^{-5}e^{-0.03\mathrm i}\\
\text{upper} & 1 & 0 & 35.0e^{-0.075\mathrm i}\\
\text{upper} & 2 & 1 & 36.7e^{-0.050\mathrm i}\\
\text{upper} & 3 & 2 & 38.4e^{-0.025\mathrm i}
\end{array}
\]
The lower cases are \(G^{3,2}_{3,5}\), with
\(b_2=b_1+\varepsilon\), and use mpmath \(\texttt{series}=1\).  The upper
cases are \(G^{2,3}_{5,3}\), with \(a_2=a_1+\varepsilon\), and use mpmath
\(\texttt{series}=2\).  For all six families,
\[
 |\varepsilon|\in\{10^{-2},10^{-4},10^{-6},10^{-8},10^{-10}\},\qquad
 \arg\varepsilon=k\pi/4,\quad k=0,\ldots,7.
\]

\clearpage
\section{\texorpdfstring{Meijer \(G\)-families used in the higher-order experiments}{Meijer G-families used in the higher-order experiments}}
\label{app:higher-tube-families}

The higher-order tube plots in Figures~\ref{fig:tube-higher-r-L0}
and~\ref{fig:tube-higher-r-L3} use separate deterministic families from
Appendix~\ref{app:tube-families}.  They are designed to test isolated active
clusters of multiplicity \(r=3\) and \(r=4\), while avoiding the
coincident upper/lower parameters and small-order structures that would trigger
special-function reductions.

For the lower/small-\(z\) higher-order tube plots we use
\[
G^{4,2}_{5,8}\!\left(z_h\,\middle|\,
\begin{matrix}
a_1,a_2,a_3,a_4,a_5\\
b_1,b_2,b_3,b_4,b_5,b_6,b_7,b_8
\end{matrix}\right),
\]
with \(p<q\), active lower families \(b_1,\ldots,b_4\), and active upper
families \(a_1,a_2\).  For a tested cluster multiplicity \(r\in\{3,4\}\),
integer shift \(L\in\{0,3\}\), and residual separation \(\varepsilon\), the
cluster parameters are
\[
  b_j=\beta_h+(j-1)(L+\varepsilon),\qquad j=1,\ldots,r .
\]
The lower pole locations of the cluster are then
\[
  b_j+(r-j)L+n
  =
  \beta_h+(r-1)L+(j-1)\varepsilon+n,
  \qquad j=1,\ldots,r,
\]
so they coalesce as \(\varepsilon\to0\).  If \(r=3\), the fourth active
lower family is kept away from the cluster by setting
\[
  b_4=1.24+0.011h-\mathrm{i}(0.33+0.004(h\bmod 5)).
\]
For the generic complex cases \(h=0,\ldots,15\), the remaining parameters are
\[
\begin{aligned}
\beta_h &= 0.42+0.009h+\mathrm{i}(0.13+0.004(h\bmod 7)),\\
a_1 &= 0.18+0.010h+\mathrm{i}(0.29+0.005(h\bmod 5)),\\
a_2 &= 0.86+0.007h-\mathrm{i}(0.17+0.003(h\bmod 6)),\\
a_3 &= 1.37+0.008h+\mathrm{i}(0.21+0.004(h\bmod 8)),\\
a_4 &= -0.28+0.006h-\mathrm{i}(0.36+0.003(h\bmod 7)),\\
a_5 &= 1.84+0.012h+\mathrm{i}(0.15+0.002(h\bmod 6)),\\
b_5 &= -0.51+0.006h+\mathrm{i}(0.27+0.004(h\bmod 6)),\\
b_6 &= 1.09+0.010h-\mathrm{i}(0.22+0.003(h\bmod 5)),\\
b_7 &= 1.68+0.011h+\mathrm{i}(0.18+0.002(h\bmod 7)),\\
b_8 &= 2.21+0.009h-\mathrm{i}(0.25+0.003(h\bmod 8)),
\end{aligned}
\]
and
\[
  z_h=(2.2\times10^{-5}+1.3\times10^{-6}(h\bmod 10))
      \exp\!\left(\mathrm{i}\,0.028((h\bmod 7)-3)\right).
\]
Four all-real lower cases are obtained from the same formulas with all
imaginary parts set to zero and \(h=16,\ldots,19\).  Four imaginary-axis lower
cases use the same parameter formulas with \(h=20,\ldots,23\) and
\[
  z_h=\mathrm{i}\,(2.4\times10^{-5}+1.1\times10^{-6}(h\bmod 8)).
\]
The lower branch is compared with mpmath using \(\texttt{series}=1\).

For the upper/large-\(z\) higher-order tube plots we use
\[
G^{3,4}_{8,5}\!\left(z_h\,\middle|\,
\begin{matrix}
a_1,a_2,a_3,a_4,a_5,a_6,a_7,a_8\\
b_1,b_2,b_3,b_4,b_5
\end{matrix}\right),
\]
with \(p>q\), active upper families \(a_1,\ldots,a_4\), and active lower
families \(b_1,b_2,b_3\).  For \(r\in\{3,4\}\), \(L\in\{0,3\}\), and
\(\varepsilon\), the active upper cluster is
\[
  a_j=\alpha_h-(j-1)L+(j-1)\varepsilon,\qquad j=1,\ldots,r .
\]
The upper pole locations of the cluster are
\[
  a_j-1-(r-j)L-n
  =
  \alpha_h-1-(r-1)L+(j-1)\varepsilon-n,
  \qquad j=1,\ldots,r,
\]
and therefore coalesce as \(\varepsilon\to0\).  If \(r=3\), the fourth active
upper family is kept away from the cluster by setting
\[
  a_4=1.28+0.012h+\mathrm{i}(0.34+0.004(h\bmod 6)).
\]
For the generic complex cases \(h=0,\ldots,15\), the remaining parameters are
\[
\begin{aligned}
\alpha_h &= 0.58+0.008h+\mathrm{i}(0.16+0.004(h\bmod 7)),\\
a_5 &= -0.42+0.007h+\mathrm{i}(0.31+0.005(h\bmod 6)),\\
a_6 &= 1.75+0.010h-\mathrm{i}(0.22+0.003(h\bmod 5)),\\
a_7 &= 2.24+0.011h+\mathrm{i}(0.19+0.002(h\bmod 8)),\\
a_8 &= -0.86+0.006h-\mathrm{i}(0.27+0.004(h\bmod 7)),\\
b_1 &= 0.21+0.009h-\mathrm{i}(0.18+0.003(h\bmod 6)),\\
b_2 &= 0.83+0.008h+\mathrm{i}(0.25+0.004(h\bmod 7)),\\
b_3 &= 1.39+0.010h-\mathrm{i}(0.17+0.002(h\bmod 5)),\\
b_4 &= -0.37+0.006h+\mathrm{i}(0.30+0.004(h\bmod 8)),\\
b_5 &= 1.91+0.012h-\mathrm{i}(0.21+0.003(h\bmod 6)),
\end{aligned}
\]
and
\[
  z_h=(38.0+1.6(h\bmod 10))
      \exp\!\left(\mathrm{i}\,0.024((h\bmod 7)-3)\right).
\]
Four all-real upper cases are obtained by setting all imaginary parts to zero
for \(h=16,\ldots,19\).  Four imaginary-axis upper cases use the same parameter
formulas with \(h=20,\ldots,23\) and
\[
  z_h=\mathrm{i}\,(36.0+1.8(h\bmod 8)).
\]
The upper branch is compared with mpmath using \(\texttt{series}=2\).

The nonzero residual separations for these higher-order plots are
\[
10^{-2},\,3\cdot10^{-3},\,10^{-3},\,\ldots,\,3\cdot10^{-10},\,10^{-10},
\]
with a separate exact-confluence point \(\varepsilon=0\) where the standalone
higher Laurent evaluator is exact and the higher log-ratio jet is evaluated by
its continuous exact limit.

\bibliography{refs}

\end{document}